\documentclass[a4paper, 11pt]{article}
\usepackage[utf8]{inputenc}
\usepackage[T1]{fontenc}
\usepackage[english]{babel}
\usepackage{graphicx}
\usepackage{stmaryrd}
\usepackage{tikz}
\usetikzlibrary{arrows.meta,decorations.markings,decorations.pathreplacing}
\definecolor{uniformblue}{RGB}{45,75,155}
\definecolor{uniformred}{RGB}{180,48,62}
\definecolor{uniformgreen}{RGB}{35,125,86}
\tikzset{
surface/.style={draw=black!85,line width=.6pt,line cap=round,line join=round},
hidden/.style={dash pattern=on 4pt off 4pt},
handle/.style={surface,line width=.5pt},
gamma/.style={draw=uniformblue,line width=.7pt},
delta/.style={draw=uniformred,line width=.7pt},
seam/.style={draw=uniformgreen,line width=.65pt},
direction/.style={postaction={decorate},decoration={markings,mark=at position #1 with {\arrow{Stealth[length=2.1mm,width=1.5mm]}}}},
every node/.style={font=\normalsize,inner sep=2pt}}
\usepackage{tikz-cd} 
\usepackage[all]{xy}
\usepackage{comment}
\usepackage{bm}
\usepackage{amsmath,amsfonts,amssymb}
\usepackage[a4paper]{geometry}
\newcommand{\C}{\mathbb{C}}

\usepackage{amsthm}
\usepackage{float}
\usepackage{enumitem}
\usepackage{hyperref}
\usepackage{xcolor}
\hypersetup{
    colorlinks=true,
    linkcolor={blue},
    citecolor={blue},
    urlcolor={blue}}
\newtheorem{te}{Theorem}[section]

\newtheorem{prop}[te]{Proposition}

\newtheorem{co}[te]{Corollary}

\newtheorem{lemme}[te]{Lemma}

\theoremstyle{definition}

\newtheorem{de}[te]{Definition}

\theoremstyle{remark}
\newtheorem{rque}[te]{Remark}

\newlength{\plarg}
\usetikzlibrary{cd}
\newcommand{\norm}[1]{\lvert\lvert#1\rvert\rvert}

\newcommand{\address}[1]{%
  \par\medskip\noindent{\small\textsc{#1}}\par
}

\newcommand{\email}[1]{%
  \noindent{\small\textit{Email address: }
  \href{mailto:#1}{\texttt{#1}}}\par
}

\date{}
\begin{document}
\title{Totally elliptic and Mod-finite homomorphisms from surface groups to hyperbolic groups}

\author{Simon André and Thomas Le Fils}

\begin{minipage}{\linewidth}
\maketitle
\begin{abstract}
Let $S_{g,n}$ be an orientable connected hyperbolic surface of genus $g$ with $n$ boundary components, and let $G$ be a hyperbolic group in the sense of Gromov. A homomorphism $\rho : \pi_1(S_{g,n})\rightarrow G$ is said to be $\mathrm{Mod}$-finite if its conjugacy class has finite orbit under the action by precomposition of the mapping class group of $S_{g,n}$. We show that there exists an integer $g_0$, that only depends on $G$, such that if $g\geqslant g_0$ and $\rho : \pi_1(S_{g,n})\rightarrow G$ is $\mathrm{Mod}$-finite, then $\rho$ has finite image. We also prove that if $g\geqslant 2$, $\rho : \pi_1(S_{g,n})\rightarrow G$ is $\mathrm{Mod}$-finite if and only if it maps every simple closed curve to an element of finite order. This equivalence remains valid for surfaces of genus 1 provided that the image of $\rho$ is not finite-by-$D_{\infty}$. However, the equivalence does not hold for surfaces of genus 0. Finally, we describe several examples of $\mathrm{Mod}$-finite homomorphisms to hyperbolic groups for $g\in\lbrace 0,1,2\rbrace$. We also prove analogous results for the free group $F_n$, where $\mathrm{Mod}(S_{g_n})$ is replaced by $\mathrm{Out}(F_n)$ and the set of simple closed curves is replaced by the set of primitive elements.
\end{abstract}

\end{minipage}

\thispagestyle{empty}

\vspace{5mm}

\section{Introduction}

\subsection{Finite orbits}

Let $G,H$ be two groups. The group $\mathrm{Out}(H)$ acts on the character variety $\mathrm{Hom}(H,G)/G$ by precomposition. Given a homomorphism $\rho:H\rightarrow G$, we denote its image by $[\rho]$ in $\mathrm{Hom}(H,G)/G$. If $\Gamma$ is a subgroup of $\mathrm{Out}(H)$, we say that $\rho\in \mathrm{Hom}(H,G)$ is $\Gamma$-finite if the orbit of $[\rho]$ is finite under the action of $\Gamma$ (compare with Definition 1.1.1 in \cite{LL}). The main focus of our paper is on the cases where $G$ is a hyperbolic group in the sense of Gromov, $H=F_n$ or $\pi_1(S_{g,n})$, and $\Gamma=\mathrm{Out}(F_n)$ or $\mathrm{Mod}(S_{g,n})$, simply denoted by $\mathrm{Mod}_{g,n}$ (or $\mathrm{Mod}$).

When $G$ is the (projective) general linear group over $\mathbb{R}$ or $\mathbb{C}$, the study of $\mathrm{Mod}$-finite representations of $\pi_1(S_{g,n})$ has a long history and is connected to algebraic geometry, low dimensional topology and differential equations. 
For example, when $(g,n) = (0,4)$ and $G = \mathrm{SL}_2(\mathbb C)$ the $\mathrm{Mod}$-finite homomorphisms correspond to algebraic solutions to the Painlev\'e VI equations by \cite{Iwasaki08}.
The classification of these finite orbits attracted a lot of interest; it was conjectured by Boalch (see for instance \cite{Boalch10}) and was completed in \cite{LT}.
It was extended for $g\geqslant 1$ by \cite{BGMW}.
The classification of $\mathrm{Mod}$-finite homomorphism in $\mathrm {SL}_2(\C)$ in the case $g=0$ and $n\geqslant 5$ is more difficult and was obtained recently in \cite{LLL,BM}. We refer the reader to \cite{BM} for more context and references. In \cite{LL}, the authors prove that when $r$ is fixed, any $\mathrm{Mod}$-finite homomorphism to $\mathrm{GL}_r(\mathbb{C})$ has finite image if $g$ is sufficiently large. 
In this paper, we are interested in the case where $G$ is a hyperbolic group. Our first theorem is the analogue of the main theorem of \cite{LL} in this case.
\begin{te}\label{uniform}
Let $G$ be a hyperbolic group. There exists an integer $g_G$ such that if $g\geqslant g_G$ and $\rho : \pi_1(S_{g,n})\rightarrow G$ is a $\mathrm{Mod}$-finite homomorphism, then $\rho$ has finite image.
\end{te}

It is worth recalling that not all hyperbolic groups are linear (see for instance \cite{Kapo,Tsou,TT23}), so Theorem \ref{uniform} does not follow from \cite{LL}.

The same result holds for free groups (but the proof is much easier, see Section \ref{toy}).

\begin{te}\label{uniform2}
Let $G$ be a hyperbolic group. There exists an integer $n_G$ such that if $n\geqslant n_G$ and $\rho : F_n\rightarrow G$ is an $\mathrm{Out}(F_n)$-finite homomorphism, then $\rho$ has finite image.
\end{te}

Recall the following trichotomy for a subgroup $H$ of a hyperbolic group: either $H$ is finite, or $H$ is infinite and virtually cyclic, or $H$ contains a subgroup isomorphic to $F_2$. We say that $H$ is elementary in the first two cases, and non-elementary otherwise. In Section \ref{examples}, we collect several examples of a $\mathrm{Mod}$-finite homomorphism to a hyperbolic group whose image is non-elementary, which shows that Theorem \ref{uniform} may fail in a very strong sense for small values of $g$ (more precisely, the genus $g$ belongs to $\lbrace 0,1,2\rbrace$ in our examples; for $g\geqslant 3$, the existence of such homomorphisms seems to be an open problem).

It should be noted that the problem becomes very different if one considers the action of $\mathrm{Aut}(\Gamma)$ on $\mathrm{Hom}(\Gamma,G)$ be precomposition: Theorem 1.1 in \cite{BKMS} shows that, for any group $G$ and for $\Gamma=F_n$ with $n\geqslant 2$ or $\pi_1(S_{g,n})$ with $g\geqslant 2$, if the orbit of $\rho:\Gamma\rightarrow G$ is finite under $\mathrm{Aut}(\Gamma)$, then the image of $\rho$ is finite.

\subsection{Totally elliptic homomorphisms}

We then turn to a seemingly unrelated problem. Recall that it is well known that every finitely generated periodic subgroup of a hyperbolic group $G$ is finite. Equivalently, if $H$ is finitely generated, then any homomorphism $\rho:  H\rightarrow G$ whose image consists entirely of torsion elements has finite image. What happens if we only require $\rho$ to map the elements of a subset $X\subset H$ to torsion elements? More specifically, we consider the following two cases: $H=F_n$, with $X$ the set of primitive elements (i.e.\ elements that belong to a free basis), and $H=\pi_1(S_{g,n})$, with $X$ the set of essential simple closed curves (recall that a simple closed curve on a surface is said to be essential if it is not parallel to a boundary component). We introduce the following definition, which, in the case of surfaces, is a slight variant of \cite[Definition 1.1]{Maret}. 

\begin{de}Let $G$ be a group. A homomorphism $\rho : \pi_1(S)\rightarrow G$ is \emph{totally elliptic} if every element represented by an essential simple closed curve on $S$ is mapped to an element of $G$ of finite order. We say that $\rho$ is \emph{strongly totally elliptic} if, moreover, the images of the boundary generators have finite order.

Similarly, a homomorphism $\rho : F_n\rightarrow G$ is \emph{totally elliptic} if every primitive element is mapped to an element of $G$ of finite order. 
\end{de}

We prove the following results.

\begin{te}\label{te00}
Let $G$ be a hyperbolic group. Let $\rho : \pi_1(S)\rightarrow G$ be a homomorphism. The following assertions are equivalent:
\begin{enumerate}
    \item $\rho$ is strongly totally elliptic;
    \item $\rho$ is totally elliptic.
\end{enumerate}
\end{te}

\begin{rque}
The result does not hold if we only assume that $G$ is relatively hyperbolic, see Remark \ref{Rhyp}.\end{rque}

Recall that an infinite virtually cyclic group is either finite-by-$\mathbb{Z}$ or finite-by-$D_{\infty}$. 

\begin{te}\label{te1}
Suppose that $g\geqslant 1$. Let $G$ be a hyperbolic group. Let $\rho : \pi_1(S)\rightarrow G$ be a homomorphism. If $g=1$, suppose moreover that $\mathrm{Im}(\rho)$ is not finite-by-$D_{\infty}$. The following assertions are equivalent:
\begin{enumerate}
    \item $\rho$ is totally elliptic;
    \item $\rho$ is $\mathrm{Mod}$-finite.
\end{enumerate}
\end{te}

\begin{rque}\label{te1rk}
The implications $(1)\implies (2)$ holds without assuming that $g\geqslant 1$ and with no assumption on $\mathrm{Im}(\rho)$ (see Section \ref{1}). The implication $(2)\implies (1)$ does not hold if $g=1$ and $\mathrm{Im}(\rho)$ is finite-by-$D_{\infty}$ (see Lemma \ref{S11}) or if $g=0$ (see Lemmas \ref{S11}, \ref{2pisurtrois} and \ref{rho_i}) or 
\end{rque}

We also prove the following result, where $\mathrm{TE}(S,G)$ denotes the set of totally elliptic homomorphisms $\rho:\pi_1(S)\rightarrow G$, without any assumption on the genus of the surface $S$.

\begin{te}\label{TE_intro}
Let $G$ be a hyperbolic group. Then $\mathrm{TE}(S,G)/G$ is finite.\end{te}

Again, analogous results hold for free groups (with an additional result on proper free factors), and the proofs are easier (see Section \ref{toy}). A possible explanation for why the surface group case is more delicate than the free group case is that the number of simple closed curves of length at most $L$ grows polynomially in $L$, whereas the number of primitive conjugacy classes of length at most $L$ grows exponentially (see \cite{Riv,Mir}). Note also that the product of two distinct primitive elements from the same free basis is still primitive. There is no analogous property for simple closed curves.

\begin{te}\label{te2}
Let $G$ be a hyperbolic group. Let $n\geqslant 2$ be an integer. Let $\rho : F_n\rightarrow G$ be a homomorphism. If $n=2$, suppose moreover that $\mathrm{Im}(\rho)$ is not finite-by-$D_{\infty}$. The following equivalence holds: every proper free factor has finite image if and only if $\rho$ is totally elliptic if and only if $\rho$ is $\mathrm{Out}(F_n)$-finite. Moreover, the set $\mathrm{TE}(F_n,G)/G$ is finite.
\end{te}

\begin{rque}\label{rque_te2}
For $n=2$, the assumption that $\mathrm{Im}(\rho)$ is not finite-by-$D_{\infty}$ is needed to prove that an $\mathrm{Out}(F_2)$-finite homomorphism is totally elliptic (see Lemma \ref{exn=2}). However, the fact that a totally elliptic homomorphism is $\mathrm{Out}(F_2)$-finite holds without this assumption.\end{rque}

The following corollaries are immediate consequences of Theorems \ref{uniform} and \ref{te1}, and of Theorems \ref{uniform2} and \ref{te2}.

\begin{co}\label{interesting_co1}
Let $G$ be a hyperbolic group. For any integer $g\geqslant \max(2,g_G)$, where $g_G$ is given by Theorem \ref{uniform}, and any homomorphism $\rho: \pi_1(S_{g,n}) \rightarrow G$, the following assertions are equivalent:
\begin{enumerate}
    \item $\mathrm{Im}(\rho)$ is finite;
    \item $\rho$ is $\mathrm{Mod}$-finite;
    \item $\rho$ is totally elliptic.
\end{enumerate}
\end{co}

\begin{co}\label{interesting_co2}
Let $G$ be a hyperbolic group. For any integer $n\geqslant \max(3,n_G)$, where $n_G$ is given by Theorem \ref{uniform2}, and any homomorphism $\rho: F_n \rightarrow G$, the following assertions are equivalent:
\begin{enumerate}
    \item $\mathrm{Im}(\rho)$ is finite;
    \item $\rho$ is $\mathrm{Out}(F_n)$-finite;
    \item $\rho$ is totally elliptic;
    \item every proper free factor has finite image by $\rho$.
\end{enumerate}
\end{co}

It should be noted that Corollary \ref{interesting_co2} remains true when the target group $G$ is replaced by $\mathrm{GL}_r(\mathbb{C})$ (see Theorem \ref{linear}). The implication $(2)\implies (1)$ is true if $n>r^2$, which improves the bound given by \cite[Corollary 1.6.1]{LL} (see also \cite[Remark 1.6.2]{LL} asking whether the bound is sharp).

Moreover, as already mentioned, the implication $(2)\implies (3)$ in Corollary \ref{interesting_co1} remains true for $G=\mathrm{GL}_r(\mathbb{C})$ by \cite{LL}. However, we do not know if the equivalence $(2)\Longleftrightarrow (3)$ holds (for $g$ large enough).

\subsection{Examples}

Finally, we collect several interesting examples of $\mathrm{Mod}$-finite or (strongly) totally elliptic homomorphisms in genus $0,1,2$ where the target group is a hyperbolic group. By interesting, we mean that the image of $\rho$ is not virtually abelian, or equivalently that it contains a subgroup isomorphic to the free group on two generators, in which case we say that the homomorphism is non-elementary. Most of these examples arise from homomorphisms from $ \pi_1(S)$ to $\mathrm{Isom}(\mathbb{H}_{\mathbb{R}}^n)$ or $\mathrm{Isom}(\mathbb{H}_{\mathbb{C}}^n)$. In genus two, we prove the following result, which unifies several seemingly unrelated constructions (see Theorems \ref{irred} and \ref{unicité} and Section \ref{genus2} for details).

\begin{te}
Up to postcomposition by automorphisms of $\mathrm{PU}(1,4)$, there exists a unique representation $\rho:\pi_1(S_2)\to \mathrm{PU}(1,4)$ whose conjugacy class is fixed by $\mathrm{Mod}(S_2)$ and whose image is irreducible. Moreover, the image of $\rho$ is contained in a cocompact lattice in $\mathrm{PU}(1,4)$, which is hyperbolic in the sense of Gromov, and the image by $\rho$ of every simple closed curve is of order $5$. The same result holds if `irreducible' is replaced by `not virtually nilpotent', and the representation is the same in both cases.
\end{te}

We also prove the following result, which is of independent interest.

\begin{te}Let $n\leqslant 5$ be an integer. If the conjugacy class of $\rho:\pi_1(S_2)\to \mathrm{GL}_n(\mathbb{C})$ is fixed by $\mathrm{Mod}(S_2)$, then $\mathrm{Im}(\rho)$ is virtually unipotent, hence virtually nilpotent.
\end{te}

To our knowledge, the following questions remain open (where $K=\mathbb{R}$ or $\mathbb{C}$). Suppose that $g\geqslant 3$.
\begin{enumerate}
    \item Do there exist a hyperbolic group $G$ and a totally elliptic or $\mathrm{Mod}$-finite homomorphism $\rho:\pi_1(S_g)\rightarrow G$ whose image contains $F_2$? Equivalently, is there a hyperbolic group $G$ such that the optimal integer $g_G$ from Theorem \ref{uniform} is $\geqslant 4$?
    \item Does there exist a totally elliptic or $\mathrm{Mod}$-finite homomorphism $\rho:\pi_1(S_g)\rightarrow \mathrm{Isom}(\mathbb{H}_{\mathbb{C}}^n)$ whose image is contained in a lattice and contains $F_2$?
\end{enumerate}

\begin{rque}
The first question has positive answer when the target group $G$ is $\mathrm{GL}_r(\mathbb{C})$, where $r$ has to be taken large enough compared to the genus of $S$, see \cite{KS16}.
\end{rque}

\begin{rque}
Note that a lattice in $\mathrm{PU}(n,1)\simeq \mathrm{Isom}^{+}(\mathbb{H}_{\mathbb{C}}^n)$ is a relatively hyperbolic group with well-understood parabolic subgroups, and it follows that a positive answer to the second question implies a positive answer to the first question (this is a consequence of Dehn fillings). In fact, it seems that the second question is open even without the requirement that the image of $\rho$ is contained in a lattice.
\end{rque}

\begin{rque}
By \cite{BHMS}, the answer to Question 1 is Yes if enough hyperbolic groups are residually finite, see \ref{residually} for further details. Note that there exist non residually finite hyperbolic groups, see \cite{OpenAI2026}.
\end{rque}

Similar questions remain open for free groups. It should be noted that there exists a totally elliptic and $\mathrm{Out}(F_2)$-finite homomorphism $\rho:F_2\rightarrow G$ to a hyperbolic group $G$ such that $\mathrm{Im}(\rho)$ is non-elementary (see Section \ref{examplegenus1}). To the best of our knowledge, the following question remains open (this is the analogue of the first question above, but for free groups): for $n\geqslant 3$, does there exist a totally elliptic or $\mathrm{Out}(F_n)$-finite homomorphism to a hyperbolic group, with non-elementary image? Equivalently, is there a hyperbolic group $G$ such the optimal integer $n_G$ from Theorem \ref{uniform} is $\geqslant 3$?

For the first-named author, the motivation for studying totally elliptic morphisms arose from first-order logic. Indeed, when $G$ is a free group or a torsion-free hyperbolic group, a morphism $\rho$ from $\pi_1(S)$ to $G$ whose image is non-elementary and whose restriction to each boundary subgroup is injective has the following property (see for instance the appendix in \cite{GLS} for a detailed proof): there exists a sequence $(\sigma_n)_{n\in\mathbb{N}}\in\mathrm{Mod}(S)^{\mathbb{N}}$ such that $(\rho\circ \sigma_n)_{n\in\mathbb{N}}$ is discriminating (meaning that for any finite subset $F$ of $G$, one can find $n$ such that $\rho\circ \sigma_n$ is injective on $F$). This property plays a key role in the study of the first-order theory of $G$, notably in the work of Sela \cite{Sel01,Sel06,Sel09}). In the presence of torsion, however, the existence of totally elliptic morphisms presents a severe obstruction to such a phenomenon (where the boundary elements are replaced by conical points).

\subsection{Acknowledgments} We thank Marco Amelio, Samuel Bronstein, Mingkun Liu, Julien Marché, Arnaud Maret, Ramanujan Santharoubane and Maxime Wolff for interesting discussions.
TLF acknowledges support of the CNRS UMR 6625, and the French Agence Nationale de la Recherche through the project ANR-25-CE40-1360 IsoMoDyn.

\subsection{AI disclosure} AI tools were used to obtain a proof of the uniqueness of the representation in Theorem \ref{unicité} and a proof of Lemma \ref{lantern}, which is only used to prove the particular case of Theorem \ref{te00} when surfaces are of genus $0$. The proofs were written entirely by the authors.

\section{Preliminaries on trees, hyperbolic spaces and groups}

\subsection{Isometries of real trees}

Let $(T,d)$ be a real tree (that is, a geodesic metric space in which every triangle is a tripod). Let $G$ be a group acting on $T$ by isometries. Given $g\in G$, we define $\ell(g)=\inf_{x\in X}d(x,g(x))$, called the translation length of $g$. The following dichotomy holds: either $g$ fixes a point (we say that it is elliptic) or $\ell(g)>0$ (we say that it is hyperbolic or loxodromic), in which case there exists a unique embedded line $\mathrm{Axis}(g)\subset T$ on which $g$ acts as translation by $\ell(g)$. The following lemmas are well-known.

\begin{lemme}\label{axe1}
Let $g_1$ and $g_2$ be two elliptic isometries of a real tree $T$. The product $g_1g_2$ is hyperbolic if and only if $\mathrm{Fix}(g_1)\cap\mathrm{Fix}(g_2)=\varnothing$. Moreover, if $g_1g_2$ is hyperbolic, then $g_i$ fixes a unique point $x_i\in \mathrm{Axis}(g_1g_2)$ for $i\in\lbrace 1,2\rbrace$, and $\ell(g_1g_2)=2d(x_1,x_2)$. 
\end{lemme}

\begin{rque}
Therefore, if $g_1$ is elliptic, $g_2$ is hyperbolic and $g_1$ does not fix a point of $\mathrm{Axis}(g_2)$, then $g_1g_2$ is hyperbolic.
\end{rque}

\begin{lemme}[Serre]\label{serre}
Let $G=\langle s_1,\ldots,s_n\rangle$ be a finitely generated group acting on a real tree $T$ by isometries. If every generator $s_i$ is elliptic, and for every pair of generators $s_i,s_j$, their product is also elliptic, then the entire group $G$ is elliptic.
\end{lemme}

\begin{rque}
This lemma is a generalisation of the first part of the previous lemma.
\end{rque}

We will also need the following lemma, which gives necessary conditions for a product of hyperbolic isometries to be elliptic. This lemma is a slight variant of \cite[Lemma 3.3]{Conder22} (see also \cite[Proposition 3.2]{Conder22} and \cite[Proposition 3.5]{Conder20}).

\begin{lemme}\label{axe2}
Let $g_1$ and $g_2$ be two loxodromic isometries of a real tree $(T,d)$, with
respective axes $\gamma_1,\gamma_2$. If $g_1g_2$ is elliptic, then $\gamma_1$ and $\gamma_2$ intersect with opposite orientations along a path of length $\Delta \geqslant \min(\ell(g_1), \ell(g_2))$. Suppose that $\gamma_1\cap \gamma_2$ is compact, and write $\gamma_1\cap\gamma_2=[p, q]$. Then $g_1$ and $g_2^{-1}$ translate $p$ towards $q$, and one of the following holds:
\begin{itemize}
\item $\ell(g_1)=\ell(g_2)$ and $g_1g_2$ fixes $q$;
\item $\Delta = \min(\ell(g_1), \ell(g_2))$, and $g_1g_2$ fixes a vertex $x$ which is at distance $\frac{1}{2}\vert \ell(g_1) - \ell(g_2)\vert$ from $q$, and which is located on $\gamma_1$ if $\ell(g_2)\leqslant \ell(g_1)$ or on $\gamma_2$ if $\ell(g_1)\leqslant \ell(g_2)$.
\end{itemize}
Moreover, in the first case, $\mathrm{Fix}(g_1g_2)\cap (\gamma_1\cup \gamma_2)=[p',q]$ where $p'\in [p,q]$ and $d(p,p')=\ell(g_1)$, and in the second case $\mathrm{Fix}(g_1g_2)\cap (\gamma_1\cup \gamma_2)=\lbrace x\rbrace$.
\end{lemme}

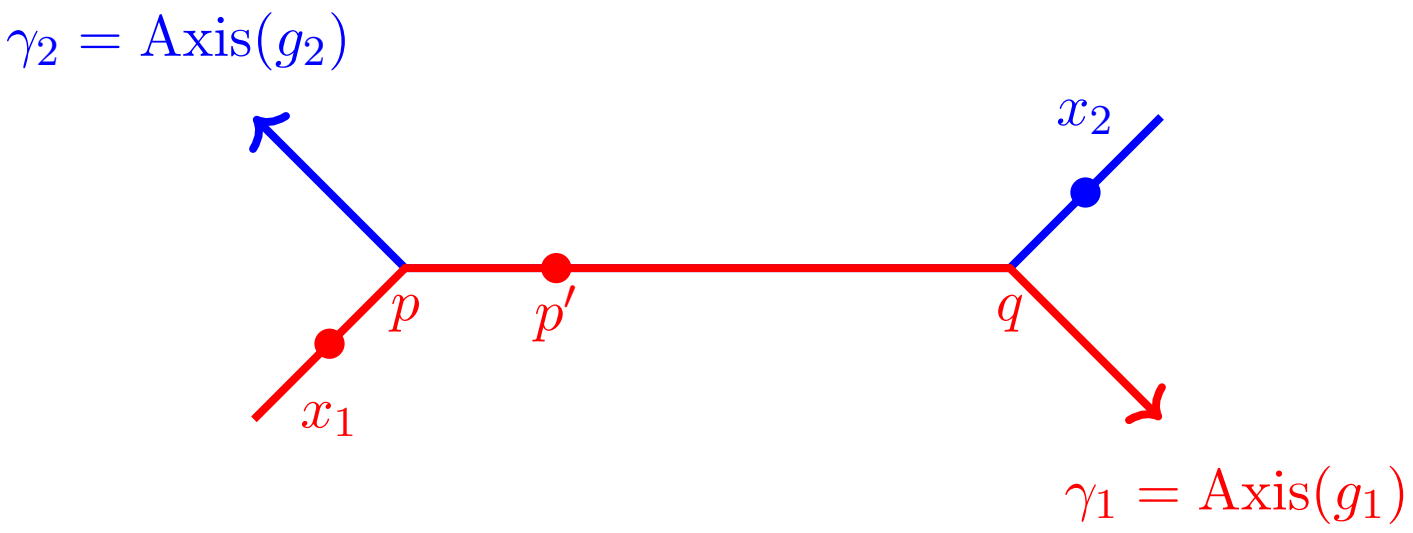
\begin{figure}[h!]
  \centering
    \begin{tikzpicture}
\draw[blue,<-, line width=1.5pt] (-4,1)--(-3,0) -- (1,0) -- (2,1);
\draw[red,->,line width=1.5pt] (-4,-1)--(-3,0) -- (1,0) -- (2,-1);
\node[text=red] at (-3,-0.3) {$p$};
\fill[red] (-2,0) circle (0.1cm);
\node[text=red] at (-2,-0.3) {$p'$};
\node[text=red] at (1,-0.3) {$q$};
\fill[blue] (1.5,0.5) circle (0.1cm);
\fill[red] (-3.5,-0.5) circle (0.1cm);
\node[text=red] at (-3.5,-1) {$x_1$};
\node[text=blue] at (1.5,1) {$x_2$};
\node[text=blue] at (-4.5,1.5) {$\gamma_2=\mathrm{Axis}(g_2)$};
\node[text=red] at (2.5,-1.5) {$\gamma_1=\mathrm{Axis}(g_1)$};
\end{tikzpicture}
  \caption{If $\ell(g_1)=\ell(g_2)$ then $d(p,q)\geqslant \ell(g_1)$ and $g_1g_2$ fixes $[p',q]$, where $d(p,p')=\ell(g_1)$. If $\ell(g_1)<\ell(g_2)$ then $d(p,q)=\ell(g_1)$ and $g_1g_2$ fixes the point $x_2$, which is at distance $\frac{1}{2}(\ell(g_2) - \ell(g_1))$ from $q$. If $\ell(g_1)>\ell(g_2)$ then $d(p,q)=\ell(g_2)$ and $g_1g_2$ fixes the point $x_1$, which is at distance $\frac{1}{2}(\ell(g_1) - \ell(g_2))$ from $p$.}
  \label{lemme_conder}
\end{figure}

\begin{proof}Conder states the lemma for simplicial trees, but the proof works for real trees. The fact that $x$ is located on $\gamma_1$ if $\ell(g_2)\leqslant \ell(g_1)$ or on $\gamma_2$ if $\ell(g_1)\leqslant \ell(g_2)$ does not appear explicitely in the statement of \cite[Lemma 3.3]{Conder22}, but follows from the proof given in \cite{Conder22} (see also \cite[Figure A.6]{Conder22}). The only other part of the result that is not contained in \cite[Lemma 3.3]{Conder22} is the description of $\mathrm{Fix}(g_1g_2)\cap (\gamma_1\cup \gamma_2)$, which we can easily see on a picture.\end{proof}

\subsection{Limit of homomorphisms to a hyperbolic group}\label{wellknownlemma}

The following method was developed by Bestvina, Paulin, and others. Let $H$ be a finitely generated group and let $G$ be a hyperbolic group. Let $(\rho_n: H\rightarrow G)_{n\in\mathbb{N}}$ be a sequence of morphisms such that $\rho_n$ and $\rho_m$ are non-conjugate if $n\neq m$. Let $S_H$ be a finite generating set for $H$. For every morphism $\rho : Q\rightarrow G$, define $\ell(\rho)=\min_{g\in G}\max_{s\in S_H}\norm{\mathrm{ad}(g)\circ \rho(s)}$ (where the norm is defined with respect to a fixed finite generating set $S_G$ for $G$). Note that the sequence $(\ell(\rho_n))_{n\in\mathbb{N}}$ goes to infinity, otherwise there exists $R\geqslant 0$ and a sequence $(g_n)_{n\in\mathbb{N}}$ of elements of $G$ such that, for every $n$, $\mathrm{ad}(g_n)\circ \rho_n(S_H)$ is contained in the ball $B_R$ centred at $1$ of radius $R$. But $B_R$ is finite and $\mathrm{ad}(g_n)\circ \rho_n$ is entirely determined by the images of the elements of $S_H$, so there are $n\neq m$ such that $\mathrm{ad}(g_n)\circ \rho_n=\mathrm{ad}(g_m)\circ \rho_m$, which is a contradiction. 

After replacing each $\rho_n$ with $\mathrm{ad}(g_n)\circ \rho_n$ for some $g_n\in G$, we can assume without loss of generality that the minimum in the definition of $\ell(\rho_n)$ is reached for $g=1$. Let $(X,d)$ denote the Cayley graph of $G$ for $S_G$ and let $\omega$ be a nonprincipal ultrafilter. The $\omega$-limit of the sequence of based metric spaces $(X,x_n,d_n)$ with $x_n=1$ and $d_n=d/\ell(\rho_n)$ is a real tree, denoted by $(T,d_{\omega})$, on which $H$ acts by isometries (the action is by isometries because $G$ acts on $(X,d)$ by isometries). See, for instance, Remark 3.26 and Lemma 3.27 in Perin's PhD thesis for details (see \cite{Pau88,Pau91,Per08}). 

Note that the action of $H$ on $T$ is non-trivial. Suppose towards a contradiction that $G$ fixes a point $p=(y_n)_{n\in\mathbb{N}}$ in $T$. Then every $s\in S_H$ fixes $p$, so $d_n(y_n,\rho_n(s)y_n)$ goes to $0$ (with respect to $\omega$). Hence, for $s\in S_H$ and for every $\varepsilon> 0$ we have $\norm{\mathrm{ad}(y_n^{-1})\circ\rho_n(s)}\leqslant \varepsilon \norm{\rho_n(s)}$ for every $n$ large enough (after extracting a subsequence given by $\omega$). This is a contradiction, since we are assuming that the minimum in the definition of $\ell(\rho_n)$ is reached for $g=1$. We will need the following facts.

\begin{lemme}
The action of $H$ on $T$ is non-trivial.
\end{lemme}

\begin{proof}
Suppose towards a contradiction that $G$ fixes a point $p=(y_n)_{n\in\mathbb{N}}$ in $T$. Then every $s\in S_H$ fixes $p$, so $d_n(y_n,\rho_n(s)y_n)$ goes to $0$ (with respect to $\omega$). Hence, for $s\in S_H$ and for every $\varepsilon> 0$ we have $\norm{\mathrm{ad}(y_n^{-1})\circ\rho_n(s)}\leqslant \varepsilon \norm{\rho_n(s)}$ for every $n$ large enough (after extracting a subsequence given by $\omega$). This is a contradiction, since we are assuming that the minimum in the definition of $\ell(\rho_n)$ is reached for $g=1$. Therefore, we get a non-trivial action of $H$ on a real tree $T$ by isometries.\end{proof}

\begin{lemme}
Let $a,b\in H$. Suppose that they act loxodromically on $T$, and let $L_a,L_b$ be their axes. Then $L_a\cap L_b$ is compact or $L_a=L_b$.  
\end{lemme}

\begin{proof}
Suppose that $L_a\cap L_b$ is unbounded. Fix $\varepsilon>0$ and choose $p,q\in L_a\cap L_b$ with $\max(\ell(a),\ell(b))<\varepsilon d_{\omega}(p,q)$. Let $(p_n)_{n\in\mathbb{N}}$ and $(q_n)_{n\in\mathbb{N}}$ be two sequences of points of $X$ converging to $p,q$ in $T$. Then $d(p_n,q_n)$ goes to infinity, $d(q_n,\rho_n(a)q_n),d(p_n,\rho_n(a)p_n)<2\varepsilon d(p_n,q_n)$ and $d(q_n,\rho_n(b)q_n),d(p_n,\rho_n(b)p_n)<2\varepsilon d(p_n,q_n)$. By Proposition 2.21 in \cite{RW14}, it follows that the group $\langle\rho_n(a),\rho_n(b)\rangle$ is finite-by-$\mathbb{Z}$ for $n$ large enough, therefore $\rho_n(a)$ and $\rho_n(b)$ share the same quasi-axis. Hence, the elements $\rho_n(a^{K!})$ and $\rho_n(b^{K!})$ commute, where $K$ denotes the maximal order of a finite subgroup of $G$. It follows that $a^{K!}$ and $b^{K!}$ are two commuting isometries of $T$, and we can conclude that $L_a=L_b$.
\end{proof}

\subsection{Quasiconvex subsets}

Given a subset $Y$ of a geodesic metric space $X$ and a constant $\lambda\geqslant 0$, we denote by $Y^{+\lambda}$ the $\lambda$-neighbourhood of $Y$. We say that $Y$ is $\lambda$-quasiconvex if, for every $x,y\in Y$, there exists (at least one) geodesic segment joining $x$ to $y$ that is included in $Y^{+\lambda}$.

\begin{lemme}[\cite{CDP90} Chapter 10, Proposition 1.2]\label{04}Let $X$ be a $\delta$-hyperbolic space. Let $\alpha>0$. Let $Y$ be an $\alpha$-quasiconvex subset of $X$. For every $A\geqslant\alpha$, the $A$-neighbourhood of $Y$ is $2\delta$-quasiconvex.
\end{lemme}

It is well known that any family of convex subsets of a tree with nonempty pairwise intersection must have a nonempty intersection. The following is an extension of this result to hyperbolic groups.

\begin{lemme}[Proposition 3.8 in \cite{CS} (see also Theorem 6.1 in \cite{BF})]\label{01}
Let $X$ be a $\delta$-hyperbolic space and let $(C_i)_{i\in I}$ be a family of $\lambda$-quasiconvex subsets of $X$ such that $C_i\cap C_j$ is nonempty for all $i,j\in I$. Then $\cap_{i\in I}C_i^{+(119\delta+15\lambda)}$ is nonempty.
\end{lemme}

\begin{lemme}[\cite{Cou13}, Definition 2.23, Proposition 2.24, Definition 2.30, Proposition 2.31 (see also \cite{Cou14})]\label{02}Let $G$ be a $\delta$-hyperbolic group. For any $g\in G$ (possibly of finite order), define the translation length $\ell(g)=\inf_{x\in X}d(x,gx)$ and the axis \[A_g=\lbrace x\in X \ \vert \ d(x,gx)\leqslant \max(\ell(g),8\delta)\rbrace.\]The axis is non-empty and $14\delta$ quasi-convex. Moreover, if $g$ has finite order then $\ell(g)\leqslant 10\delta$.
\end{lemme}

The following lemma is well known and can be proved using techniques from \cite{Cou13}.

\begin{lemme}\label{03}
Let $G$ be a hyperbolic group. There exists a constant $C$ such that for all $g,g'\in G$, if $d\left(A_{g},A_{g'}\right)>C$ then $gg'$ is of infinite order.
\end{lemme}

The following lemma may be viewed as a generalisation of Serre's lemma \ref{serre}.

\begin{lemme}\label{conjugate}
Let $G$ be a hyperbolic group. Fix a constant $L$. There exists an integer $R=R(L)$ such that any set $F\subset G$ such that for every $g\in F$, $\ell(g)\leqslant L$, and for every $g,g'\in F$, $gg'$ or $gg'^{-1}$ is of finite order, is conjugate into $B_R$ (the ball of radius $R$ centred at $1$). 
\end{lemme}

\begin{co}\label{corollaire conjugate}
Let $G$ be a hyperbolic group. There exists an integer $R$ such any set $F\subset G$ such that for every $g,g'\in F$, $g$ is of finite order and $gg'$ or $gg'^{-1}$ is of finite order, is conjugate into $B_R$ (the ball of radius $R$ centred at $1$). 
\end{co}

\begin{rque}\label{periodic}
This result immediately implies that every periodic subgroup of $G$ is finite, as is well known.
\end{rque}

\begin{proof}[Proof of Corollary \ref{corollaire conjugate}]
This is an immediate consequence of Lemma \ref{conjugate} since, for every $g\in G$ of finite order, $\ell(g)\leqslant 10\delta$ by Lemma \ref{02}. See also Proposition 3.2 in \cite{Koubi}.
\end{proof}

\begin{proof}[Proof of Lemma \ref{conjugate}]Take for $X$ the Cayley graph of $G$ for any finite generating set. This is a $\delta$-hyperbolic metric space for some $\delta\geqslant 0$. Write $F=\lbrace g_i\rbrace_{i\in I}$. By Lemma \ref{02}, the sets $A_{g_i}$ are $14\delta$-quasiconvex. Let $C$ be the constant given by Lemma \ref{03}, and define $\lambda=\max(C/2,14\delta)$. Observe that $A_{g}=A_{g^{-1}}$ for any $g\in G$. For every $i,j$, the intersection $A_{g_i}^{+\lambda}\cap A_{g_j}^{+\lambda}$ is nonempty since $\lambda\geqslant C/2$. By Lemma \ref{04}, each $A_i=A_{g_i}^{+\lambda}$ is $2\delta$-quasiconvex, and by Lemma \ref{01} the intersection $\cap_{i\in I}A_i^{+149\delta}$ is nonempty. Fix a point $x$ in this intersection. Since the action of $G$ on $X$ is cocompact, there is a constant $r$ such that $\cup_{g\in G}B_r=X$, where $B_r$ denotes the ball of radius $r$ centred at $1$, so we can assume, after acting by an element of $G$ if necessary, that $x$ belongs to $B_r$. It follows that for every $i\in I$, there is a point $x_i\in A_i$ such that $d(x,x_i)\leqslant 149\delta$, and there is a point $y_i\in A_{g_i}$ such that $d(x_i,y_i)\leqslant \lambda$. By definition of $A_{g_i}$, $d(y_i,gy_i)\leqslant \max(\ell(g_i),8\delta)\leqslant \max(L,8\delta)$, so $d(x_i,gx_i)\leqslant d(x_i,y_i)+d(y_i,gy_i)+d(gy_i,gx_i)=2d(x_i,y_i)+d(y_i,gy_i)\leqslant 2\lambda+\max(L,8\delta)$. Hence, $d(x,gx)\leqslant d(x,x_i)+d(x_i,gx_i)+d(gx_i,gx)=2d(x,x_i)+d(x_i,gx_i)\leqslant 298\delta+2\lambda+\max(L,8\delta)$. Therefore, $d(1,g)\leqslant 2d(1,x)+d(x,gx)=2r+\leqslant 298\delta+2\lambda+\max(L,8\delta)$, so we can take $R=2r+298\delta+2\lambda+\max(L,8\delta)$.\end{proof}

\begin{lemme}\label{finite_subgroup}
Let $G$ be a group. Let $F\subset G$ be a set. For $k\geqslant 1$, let $F^k$ denote the subset of $G$ composed of elements that can be written as a product of at most $k$ elements of $F$, with the convention that the empty product is equal to the trivial element. Suppose that there exists a finite set $A\subset G$ such that $F^{\vert A\vert +1}\subset A$. Then $\langle F\rangle=F^{\vert A\vert}$. In particular, $\langle F\rangle$ is contained in $A$ and it is finite.
\end{lemme}

\begin{proof}Define $C=\vert A\vert$. If $g$ belongs to $F^{C+1}$ with $g\neq 1$, write $g=g_1\cdots g_{C+1}$ and define $h_i=g_1\cdots g_i$ for $1\leqslant i\leqslant C+1$. It follows from our assumption that each $h_i$ belongs to $A$, which is of cardinality $C$, so there exists $i<j$ such that $h_i=h_j$. So, $g_{i+1}\cdots g_j$ is trivial, thus $g$ belongs to $F^{C+1+i-j}\subset F^C$. Hence, $F^{C+1}=F^C$. Then, by induction we obtain that for all integers $n\geqslant C$, $F^n=F^C$. It follows that $F^C$ is stable by multiplication. In particular, for every $g\in F^C$, the powers of $g$ belong to $A$, which is finite. Therefore, there exist two integers $i<j$ such that $g^i=g^j$, so $g^{j-i-1}=g^{-1}$, which shows that $F^C$ is stable by inversion. Hence, $\langle F\rangle$ is equal to $F^C$, and it follows that $\langle F\rangle$ is contained in $A$.\end{proof}

\begin{co}\label{conjugate2}
Let $G$ be a hyperbolic group. Let $R$ be the constant given by Lemma \ref{conjugate} and let $C$ be the cardinality of $B_R$. Let $F\subset G$ be such that $F^{2C+2}$ is composed of elements of finite order. Then $\langle F \rangle=F^C$ and, after conjugation, $\langle F\rangle$ is contained in $B_R$. 
\end{co}

\begin{rque}
If we already know that $F$ is contained in $B_R$, the conjugation is not needed.
\end{rque}

\begin{proof}
By Lemma \ref{conjugate} and our assumption that $F^{2C+2}$ is composed of elements of finite order, $F^{C+1}$ is contained in $B_R$ (after conjugation). From Lemma \ref{finite_subgroup}, it follows that $\langle F\rangle$ is equal to $F^C$ and therefore that $\langle F\rangle$ is contained in $B_R$.\end{proof}

\subsection{Baumslag's lemma}

Let $G$ be a hyperbolic group. Every element $g\in G$ of infinite order is contained in a unique maximal virtually cyclic subgroup of $G$, denoted by $M(g)$. We will need the following result, known as Baumslag's (big powers) lemma. We refer the reader to \cite[Proposition 2.19]{And18} (this result was first proved by Baumslag in the case of free groups, see \cite[Proposition 1]{Bau62} or \cite[Lemma 7]{Bau67}). 

\begin{lemme}\label{baumslag}
Let $G$ be a hyperbolic group. Let $g$ be an element of infinite order. Let $h_0,\ldots,h_k\in G$. Suppose that, for every $1\leqslant i\leqslant k$, $h_i\notin M(g)$. Then there is an integer $N$ such that, for every $n_1,\ldots,n_k\in\mathbb{Z}$ such that $\vert n_1\vert,\ldots,\vert n_k\vert \geqslant N$, the element $h_0g_1^{n_1}h_1\cdots g_k^{n_k}h_k$ is non-trivial. 
\end{lemme}

\section{The free group: a toy model}\label{toy}

For presentation purposes, we begin by studying the case of free groups, which is easier than the case of surface groups. We denote by $F_n$ the free group of rank $n$, and we fix a free generating set $\lbrace a_1,\ldots,a_n\rbrace$. Recall that an element of the free group $F_n$ is said to be primitive if it belongs to a free generating set. We denote by $\mathcal{P}_n\subset F_n$ the set of primitive elements. We say that a homomorphism $\rho:F_n\rightarrow G$ is $\mathrm{Out}(F_n)$-finite if the orbit of its conjugacy class is finite under the action of $\mathrm{Out}(F_n)$, and we say that $\rho$ is totally elliptic if $\rho(\mathcal{P}_n)$ is composed of elements of finite order. 

\subsection{Infinite virtually cyclic image}\label{sectionVZ}

\begin{lemme}\label{vZc0}
Let $n\geqslant 2$ and $\rho:F_n\rightarrow F\rtimes\mathbb{Z}$ be a homomorphism, with $F$ finite. If $\mathrm{Im}(\rho)$ is infinite then $\rho$ is not $\mathrm{Out}(F_n)$-finite. 
\end{lemme}

\begin{proof}
Without loss of generality, suppose that $\rho(a_1)$ is of infinite order. For $i\neq j$, let $\tau_{i,j}$ be the automorphism of $F_n$ defined via the formula $\tau_{i,j}(a_k)=a_k$ if $k\neq i$ and $\tau_{i,j}(a_i)=a_ja_i$ (such an automorphism is called a transvection and is the analogue in $\mathrm{Out}(F_n)$ of a Dehn twist). For $m\in \mathbb{N}$, $\rho\circ \tau^m_{2,1}(a_2)=\rho(a_1^ma_2)$. Therefore, for $m\neq m'$, $\rho\circ \tau^m_{2,1}(a_2)$ and $\rho\circ \tau^{m'}_{2,1}(a_2)$ are not conjugate.
\end{proof}

Then, we deal with the case where the image of $\rho$ is finite-by-$D_{\infty}$. The following easy lemma shows that the extra assumption for $n=2$ is required in Theorem \ref{te2}, and Lemma \ref{ngeq3} shows that the situation is radically different for $n\geqslant 3$.

\begin{lemme}\label{exn=2}
The homomorphism $\rho:F_2=\langle a_1,a_2\rangle\rightarrow D_{\infty}=\langle i_1,i_2 \ \vert \ i_1^2=i_2^2=1\rangle$ such that $\rho(a_1)=i_1$ and $\rho(a_2)=i_2$ is $\mathrm{Out}(F_2)$-finite but not totally elliptic since $\rho(a_1a_2)$ has infinite order. 
\end{lemme}

\begin{proof}
Recall that $\mathrm{Aut}(F_2)$ is generated by $\tau_1:(a_1,a_2)\mapsto (a_1,a_2a_1)$ and $\tau_2:(a_1,a_2)\mapsto(a_2,a_1)$ and $\tau_3:(a_1,a_2)\mapsto(a_1^{-1},a_2)$. The orbit of $[\rho]$ has cardinality 6. Here is a complete list of representatives of the orbits, where $\rho_1=\rho$ and $t=i_1i_2$:
\begin{enumerate}
    \item $\rho_1 : (a_1,a_2)\mapsto (i_1,i_2)$;
    \item $\rho_2 : (a_1,a_2)\mapsto (i_1,t)$;
    \item $\rho_3 : (a_1,a_2)\mapsto (i_2,i_1)$;
    \item $\rho_4 : (a_1,a_2)\mapsto (i_2,t)$;
    \item $\rho_5 : (a_1,a_2)\mapsto (t,i_1)$;
    \item $\rho_6 : (a_1,a_2)\mapsto (t,i_2)$.
\end{enumerate}
Indeed, it is not hard to verify that for $k\in\lbrace 1,\ldots,6\rbrace$ and $i\in\lbrace 1,2,3\rbrace$, the homomorphisms $\rho_k\circ \tau_i$ belong to this list (after composing with an inner automorphism if necessary). 
\end{proof}

\begin{lemme}\label{ngeq3}
Fix $n\geqslant 3$. Let $D$ be an infinite virtually cyclic group of dihedral type. Let $\rho : F_n\rightarrow D$ be an epimorphism. Then $\rho$ is not $\mathrm{Out}(F_n)$-finite.
\end{lemme}

\begin{rque}
Note also that $\rho$ is not totally elliptic.
\end{rque}

\begin{proof}
There exists an epimorphism $\pi : D\rightarrow D_{\infty}$ whose kernel is finite. Note that $\rho$ is $\mathrm{Out}(F_n)$-finite if and only if $\pi\circ \rho$ is $\mathrm{Out}(F_n)$-finite. So, after replacing $\rho$ by $\pi\circ \rho$, we may assume that $D=D_{\infty}$. For $j\in\lbrace 1,\ldots,n\rbrace$, let $A_j$ denote the subgroup of $F_n$ generated by $\lbrace a_k \ \vert \ k\neq j\rbrace$. Let $t$ denote the translation $i_1i_2$. We claim that there exist an integer $j\in\lbrace1,\ldots,n\rbrace$ and a strictly increasing sequence $(r_m)_{m\in\mathbb{N}}$ of integers such the translation $t^{r_m}$ belongs to $\rho(a_jA_j)$ for every $m\in\mathbb{N}$. Before proving the claim, let us explain how the conclusion of the lemma follows. For $m\in\mathbb{N}$, let $g_m\in A_j$ such that $\rho(a_jg_j)=t^{r_m}$. Note that $a_jg_j$ is primitive, so there exists $\sigma_m\in\mathrm{Aut}(F_n)$ such that $\sigma_m(a_1)=a_jg_j$, so $\rho\circ \sigma_m(a_1)=t^{r_m}$. Therefore, $\rho\circ \sigma_m$ and $\rho\circ \sigma_{m'}$ are not conjugate if $m\neq m'$.  

It remains to prove the claim. First, note that $\rho(A_j)$ is infinite for some $j\in\lbrace 1,\ldots,n\rbrace$. Indeed, if $\rho(A_1)$ is finite, then it is of order 2 (it cannot be trivial, otherwise $\mathrm{Im}(\rho)=\langle \rho(a_1)\rangle$ would be trivial or of order 2), so there exists $k>1$ such that $\rho(a_k)$ is of order 2, and $\rho(a_k)\neq \rho(a_1)$ (otherwise $\mathrm{Im}(\rho)$ would be of order 2), thus $\rho(a_1a_k)$ is of infinite order. Therefore, $\rho(A_{j})$ is infinite for $j\notin \lbrace 1,k\rbrace$ (here we use the assumption that $n\geqslant 3$ to ensure the existence of such a $j$). Let $t$ denote the translation $i_1i_2$. Since $T=\langle t\rangle$ is of index 2 in $D$, the intersection $D\cap \rho(A_{j})$ is infinite and contains $t^m$ for some $m\geqslant 1$. We distinguish several cases.
\begin{enumerate}
    \item If $\rho(a_{j})$ belongs to $T$ then the translation length of $\rho(a_{j}t^{rm})$ goes to infinity as $r$ goes to infinity.
    \item If $\rho(a_{j})$ is an involution and $\rho(A_{j})$ contains an involution $i$, then the translation length of $\rho(a_{j}it^{rm})$ goes to infinity as $r$ goes to infinity.
    \item If $\rho(a_{j})$ is an involution, $\rho(A_{j})\subset T$ and there exist $k,\ell$ with $\vert\lbrace j,k,\ell\rbrace\vert=3$ such that $\rho(a_k) \neq 1$ and $\rho(a_{\ell})\neq 1$, then the first point works with $k$ instead of $j$ (note that $\rho(A_k)$ is infinite since it contains $\rho(a_{\ell})$.
    \item Finally, if $\rho(a_{j})$ is an involution, $\rho(A_{j})\subset T$ and there exists $k\neq j$ such that $\rho(a_{\ell})=1$ for every $\ell\neq k,j$, then the first point works with $\ell$ instead of $j$ (note that $\rho(A_{\ell})$ is infinite since it contains $\rho(a_{k})$).
\end{enumerate} 
\end{proof}

\subsection{Proof of Theorem \ref{te2}}

Theorem \ref{te2} follows from Propositions \ref{te2.1}, \ref{te2.2} and \ref{te2.3}.

\begin{prop}\label{te2.1}
Let $G$ be a hyperbolic group and $\rho:F_n\rightarrow G$ be an $\mathrm{Out}(F_n)$-finite homomorphism. If $n=2$, suppose moreover that $\mathrm{Im}(\rho)$ is not finite-by-$D_{\infty}$. Then $\rho$ is totally elliptic.
\end{prop}

\begin{proof}
Suppose that there exists a primitive element $x\in F_n$ such that $\rho(x)$ has infinite order, and prove that the orbit of $[\rho]$ is infinite. After changing the generating set if necessary, we may assume that $x=a_1$. 

Recall that, for $i\neq j$, $\tau_{i,j}$ denotes the automorphism of $F_n$ such that $\tau_{i,j}(a_k)=a_k$ if $k\neq i$ and $\tau_{i,j}(a_i)=a_ja_i$.

First, suppose that $\mathrm{Im}(\rho)$ is non-elementary. Then there exists an integer $2\leqslant i\leqslant n$ such that $\rho(a_i)$ does not belong to $M(\rho(a_1))$. Define $\rho_n=\rho\circ \tau_{1,i}^{n}$. We will construct a sequence of integers $(k_n)_{n\in\mathbb{N}}$ such that the morphisms $\rho_{k_n}$ are pairwise non-conjugate. Suppose that $k_1,\ldots,k_n$ have already been defined, and let us find $k_{n+1}$. Suppose that, for every $m\in\mathbb{N}$, $\rho_m$ is conjugate to one of the morphisms $\rho_{k_1},\ldots,\rho_{k_n}$. Then, for every $m\in\mathbb{N}$, there exist $1\leqslant \ell_m\leqslant n$ and $g_{m}\in G$ such that \[\rho_m=\mathrm{ad}(g_{m})\circ \rho_{k_{\ell_m}}.\]
Applying this equality to $a_1$ shows that $g_m$ centralises $\rho(a_1)$, and applying it to $a_i$ gives $\rho(a_i)^{-1}\rho(a_1)^{-m}g_m\rho(a_1)^{k_{\ell_m}}\rho(a_i)g_m^{-1}=1$. But there exist an element $r\in G$ of infinite order and a finite subgroup $H$ of $G$ such that $C_G(\rho(a_1))=\langle H,r\rangle\simeq H\rtimes \langle r\rangle$, therefore, after extracting a subsequence, we can write $k_{\ell_m}=k$, $g_m=hr^{t_m}$ and $\rho(a_1)^{-m}g_m\rho(a_1)^{k_{\ell_m}}=h'r^{s(k-m)-t_m}$ for some $h,h'\in H$ and $t_m\in\mathbb{Z}$. Hence, the previous equality can be rewritten as follows, with $g_1=\rho(a_i)^{-1}h'$ and $g_2=\rho(a_i)h^{-1}$: \[g_1r^{s(k-m)+t_m}g_2r^{-t_m}=1.\]Note that $g_1$ and $g_2$ do not belong to $M(r)=M(\rho(a_1))$ since $h,h'$ belong to $M(\rho(a_1))$ and $\rho(a_i)$ does not belong to $M(\rho(a_1))$. Note also that $s(k-m)+t_m$ and $t_m$ cannot both remain bounded as $m \to \infty$. We distinguish three cases.

\begin{enumerate}
\item Suppose that $s(k-m)+t_m$ and $t_m$ tend to infinity as $m$ tends to infinity. Then we obtain a contradiction by Baumslag's lemma \ref{baumslag} by taking $m$ sufficiently large.
\item Suppose that $s(k-m)+t_m$ tends to infinity and that $t_m$ remains bounded as $m$ tends to infinity. Observe that $g_2r^{-t_m}$ does not belong to $M(\rho(a_1))$, and conclude as in the first case.
\item Suppose that $s(k-m)+t_m$ remains bounded and that $t_m$ tends to infinity as $m$ tends to infinity. If $g_1r^{s(k-m)+t_m}g_2$ does not belong to $M(\rho(a_1))$, then we obtain a contradiction by Baumslag's lemma \ref{baumslag} by taking $m$ sufficiently large. If $g_1r^{s(k-m)+t_m}g_2$ belongs to $M(\rho(a_1))$ then $h'r^{s(k-m)+t_m}$ belongs to $M(\rho(a_1))\cap M(\rho(a_i)\rho(a_1)\rho(a_i)^{-1})$, which is a finite group since $\rho(a_i)$ does not belong to $M(\rho(a_1))$, so $s(k-m)+t_m=0$ and $g_1r^{s(k-m)+t_m}g_2=\rho(a_i)^{-1}h'\rho(a_i)h^{-1}$ belongs to $H$, and we obtain a contradiction by Baumslag's lemma \ref{baumslag} by taking $m$ sufficiently large.
\end{enumerate}
Conclusion: the orbit of $[\rho]$ under the action of $\langle \tau_{1,i}\rangle$ is infinite.

Then, suppose that $\mathrm{Im}(\rho)$ is elementary. If the image of $\rho$ is finite, then there is nothing to do, so let us assume that the image of $\rho$ is virtually cyclic infinite. Note that $\mathrm{Im}(\rho)$ is not of dihedral type: for $n=2$ this is by assumption, and for $n\geqslant 3$ this is by Lemma \ref{ngeq3}. Thus the result follows from Lemma \ref{vZc0}.\end{proof}

\begin{prop}\label{te2.2}
Let $G$ be a hyperbolic group. The set $\mathrm{TE}(F_n,G)/G$ is finite. Therefore, if a homomorphism $\rho:F_n\rightarrow G$ is totally elliptic, then it is $\mathrm{Out}(F_n)$-finite.
\end{prop}

\begin{proof}Suppose towards a contradiction that $\mathrm{TE}(F_n,G)/G$ is infinite. Then there exists a sequence $(\rho_n)_{n\in\mathbb{N}}$ of pairwise non-conjugate totally elliptic homomorphisms. By \ref{wellknownlemma}, the sequence $(X,d/\ell(\rho_n))_{n\in\mathbb{N}}$ gives rise to a non-trivial action of $F_n$ on a real tree $T$. Since the action is non-trivial, by Serre's lemma \ref{serre} there exist $i,j$ such that $a_i$ and $a_j$ do not fix a common point, and by Lemma \ref{axe1} the product $a_ia_j$ is loxodromic. It follows that $\rho_n(a_ia_j)$ has infinite order for $n$ large enough, but $a_ia_j$ is primitive, which contradicts the assumption that $\rho_n$ is totally elliptic. 

Finally, if $\rho:F_n\to G$ is not $\mathrm{Out}(F_n)$-finite, then there exists a sequence $(\sigma_n)_{n\in\mathbb{N}}$ of automorphisms of $F_n$ such that the homomorphisms $\rho_n=\rho\circ \sigma_n$ are pairwise non-conjugate, which contradicts the previous paragraph.
\end{proof}

\begin{prop}\label{te2.3}
Let $G$ be a hyperbolic group. A homomorphism $\rho:F_n\rightarrow G$ with $n\geqslant 2$ is totally elliptic if and only if the image of every proper free factor is finite.
\end{prop}

\begin{proof}Note that every primitive element generates a proper free factor, so the implication $\Longleftarrow$ is obvious. Conversely, suppose that $\rho$ is totally elliptic. Let $H$ be a proper free factor and write $F_n=\langle a_1,a_2,\ldots,a_n\rangle$ with $H\subset K=\langle a_2,\ldots,a_n\rangle$. Suppose towards a contradiction that $\rho(K)$ is infinite. Then, for every $k\in K$ of infinite order and every $\ell\in\mathbb{N}$, the element $a_1k^{\ell}$ is primitive, so $\rho(a_1k^{\ell})$ is of finite order, therefore $\rho(a_1)$ belongs to $M(\rho(k))$ by Baumslag's lemma \ref{baumslag}. By \cite{Ol93}, the maximal finite subgroup of $G$ normalised by $\rho(K)$, denoted by $E(\rho(K))$, is equal to the intersection of $M(\rho(k))$ for all $k\in K$ such that $\rho(k)$ is of infinite order. Hence $\rho(a_1)$ belongs to $E(\rho(K))$. The same argument shows that $\rho(a_1k)$ belongs to $E(\rho(K))$ for every $k\in K$. It follows that $\rho(K)\subset E(\rho(K))$, contradicting the assumption that $\rho(K)$ is infinite. Therefore, $\rho(K)$ is finite, and thus $\rho(H)$ is finite.
\end{proof}

\subsection{Proof of Theorem \ref{uniform2}: $\mathrm{Out}(F_n)$-finite homomorphisms have finite image for $n$ sufficiently large}

\begin{proof}[Proof of Theorem \ref{uniform2}]
Let $G$ be a hyperbolic group. Let $C$ denote the cardinality of the ball $B_R$ defined in Lemma \ref{conjugate}. Let $\rho:F_n\rightarrow G$ be an $\mathrm{Out}(F_n)$-finite homomorphism. We will prove that if $n>C$, then $\mathrm{Im}(\rho)$ is finite. 

Note that for every $i\neq j$, the product $a_ia_j$ is primitive. By Proposition \ref{te2.1}, $\rho$ is totally elliptic, so $\rho(a_i),\rho(a_j),\rho(a_ia_j)$ are of finite order. Therefore, by Lemma \ref{conjugate}, we may assume (after conjugating) that $\rho(\lbrace a_1,\ldots,a_n\rbrace)$ is contained in $B_R$. 

Hence, if $n>C=\vert B_R\vert$, by the pigeonhole principle there exist $i\neq j$ such that $\rho(a_i)=\rho(a_j)$. Note that $a_i^{-1}a_j$ is primitive, so $\rho$ kills a primitive element and we conclude by means of Proposition \ref{te2.3} that $\mathrm{Im}(\rho)$ is finite (we could also use Lemma \ref{easier} below, which is more general and applies here since $G$ is hyperbolic, see Remark \ref{periodic}).\end{proof}

\begin{lemme}\label{easier}
Let $G$ be a group such that every periodic subgroup of $G$ is finite. Let $\rho:F_n\rightarrow G$ be a totally elliptic homomorphism. If $\rho$ kills a primitive element, then $\mathrm{Im}(\rho)$ is finite.  
\end{lemme}

\begin{proof}
Let $x\in F_n$ be a primitive element such that $\rho(x)=1$. Let $\sigma$ be an automorphism of $F_n$ such that $\sigma(a_1)=x$. Note that $\rho$ and $\rho\circ \sigma$ have the same image. So, after replacing $\rho$ by $\rho\circ \sigma$, we can assume without loss of generality that $\rho(a_1)=1$. To prove that $\mathrm{Im}(\rho)$ is finite, it suffices to prove that $\rho(\langle a_2,\ldots,a_n\rangle)$ is finite. Now, observe that for every element $g\in\langle a_2,\ldots,a_n\rangle$, the element $a_1g$ is primitive (as $\lbrace a_1g,a_2,\ldots,a_n\rbrace$ is a free generating set of $F_n$). The homomorphism $\rho$ being totally elliptic, it follows that $\rho(g)=\rho(a_1g)$ is of finite order. Therefore, $\varphi(\langle a_2,\ldots,a_n\rangle)$ is a periodic group, so it is finite by assumption.
\end{proof}

\subsection{Linearity}

The following result shows that Corollary \ref{interesting_co2} remains true when the target group $G$ is replaced by $\mathrm{GL}_r(\mathbb{C})$. The proof of $(3)\implies (1)$ is crucially based on \cite{CDM}. The proof of $(2)\implies (1)$ follows from \cite[Corollary 1.6.1]{LL}, but we will give a direct elementary argument that improves the bound: we obtain the finiteness of $\mathrm{Im}(\rho)$ if $n>r^2$, while \cite[Corollary 1.6.1]{LL} yields the same result if $n>2(r^2-1)$, which answers the question posed in \cite[Remark 1.6.2]{LL} asking whether the bound is sharp.

\begin{te}\label{linear}Let $r\geqslant 1$ be an integer. There exists an integer $n_r$ such that the following equivalence holds, for any integer $n\geqslant n_r$ and any homomorphism $\rho: F_n \rightarrow \mathrm{GL}_r(\mathbb{C})$:
\begin{enumerate}
    \item $\mathrm{Im}(\rho)$ is finite;
    \item $\rho$ is $\mathrm{Out}(F_n)$-finite;
    \item $\rho$ is totally elliptic.
\end{enumerate}
More precisely, the implication $(2)\implies (1)$ works for $n>r^2$, and an explicit (non-optimal) bound for $(3)\implies (1)$ appears in \cite{CDM}.
\end{te}

\begin{rque}
Since $D_{\infty}$ embeds into $\mathrm{GL}_r(\mathbb{C})$ for any $r\geqslant 2$, Lemma \ref{exn=2} shows that $(2)\implies (3)$ does not hold for $n=2$ and $r\geqslant 2$. More generally, Remark 10.2.7 in \cite{LL} gives a recipe to construct, for any $n$, an $\mathrm{Out}(F_n)$-finite homomorphism $\rho:F_n\rightarrow\mathrm{GL}_{n+1}(\mathbb{Z})$ that maps the generators $a_1,\ldots,a_n$ to unipotent matrices of infinite order (in fact, $[\rho]$ is fixed under the action $\mathrm{Out}(F_n)$), so the optimal bound for $(2)\implies (3)$ must be strictly larger than $r+1$.  
\end{rque}

\begin{rque}
Examples of totally elliptic homomorphisms $\rho:F_n\rightarrow\mathrm{GL}_{r}(\mathbb{C})$ were constructed by Zelmanov in \cite{Zelmanov} (see the example on page 240 in \cite{Zelmanov}; see also \cite[Example 6.1]{gelander}) and by Malestein-Putman in \cite[Theorem G]{MP} (with integral matrices). Here is a slight modification of the construction of Zelmanov, which is easy to describe. Start with a homomorphism $\varphi : F_n\to \mathrm{GL}_r(\mathbb C)$ (for some integer $r\geqslant 2$) whose image is finite and such that $\varphi(x)$ acts freely on $\mathbb{C}^r\setminus \lbrace 0\rbrace$ for every primitive element $x\in F_n$ (i.e. $1$ is not an eigenvalue of $\varphi(x)$). For $n=2$ there is an easy example: take $Q_8\subset \mathrm{GL}_2(\mathbb C)$ and take for $\varphi:F_2\to Q_8$ any epimorphism, then $\varphi(x)$ acts freely on $\mathbb{C}^2\setminus \lbrace 0\rbrace$ for every $x\in F_2\setminus\ker(\varphi)$ (not only if $x$ is primitive). When $n\geqslant 3$, it is more difficult to produce examples, and we refer the reader to the proof of Theorem D in \cite{MP} for details. Then, define $\rho : F_n=\langle x_1,\ldots ,x_n\rangle \to \mathrm{AGL}_r(\mathbb C)=\mathbb{C}^r\rtimes \mathrm{GL}_r(\mathbb C)$ by sending $x_i$ to $(v_i,\varphi(x_i))$ for some $v_i\in\mathbb C^r$. Recall that $\mathrm{AGL}_r(\mathbb C)$ acts on $\mathbb C^r$ by $(v,g)\cdot w = v+g(w)$. Thus, if $\mathrm{id}-g$ is invertible, then $(v,g)$ has a unique fixed point, namely $(\mathrm{id}-g)^{-1}(v)$. Therefore, for a suitable choice of $v_1,\ldots,v_n$ (for instance, $v_1=0$ and $v_i\neq 0$ for some $i\geqslant 2$), the image of $\rho$ is not elliptic in $\mathbb{C}^r$, hence is infinite. Moreover, $\mathrm{Im}(\rho)/(\lbrace 0\rbrace\times \mathrm{Im}(\varphi))$ is contained in $\mathbb{C}^r$, so $\mathrm{Im}(\rho)$ is virtually abelian. Finally, note that $(v,g)^k=(v+g(v)+\ldots+g^{k-1}(v),g^k)$ for every integer $k\geqslant 1$. Thus, for every primitive element $x\in F_n$, there exists $v\in \mathbb{C}^r$ such that the following holds, where $k$ denotes the order of $\varphi(x)$: $\rho(x)^k=(v+\varphi(x)(v)+\ldots +\varphi(x)^{k-1}(v),\varphi(x)^k)=(0,\mathrm{id})$ since $v+\varphi(x)(v)+\ldots +\varphi(x)^{k-1}(v)$ is fixed by $\varphi(x)$, which acts freely on $\mathbb{C}^r\setminus\lbrace 0\rbrace$. 

Moreover, the construction in \cite{MP} is quite flexible and it seems that it produces totally elliptic homomorphisms $\rho:F_n\rightarrow\mathrm{GL}_{r}(\mathbb{Z})$ that are $\mathrm{Out}(F_n)$-finite or $\mathrm{Out}(F_n)$-infinite depending on choices made along the construction. 
\end{rque}

\begin{rque}
For $n\geqslant 3$, Zelmanov has conjectured that the image of every totally elliptic homomorphism $\rho:F_n\rightarrow \mathrm{GL}_{r}(\mathbb{C})$ is virtually solvable (see \cite[Conjecture 6.2]{gelander}). Note that the condition $n\geqslant 3$ is needed in Zelmanov's conjecture, as shown by Section \ref{examplegenus1} (more precisely, the morphism $\rho:F_2\to \mathrm{PGL}_3(\mathbb{C})\subset \mathrm{GL}_9(\mathbb{C})$ sending the generators of $F_2$ to the matrices $A,B$ that appear in the proof of Theorem \ref{exemple en genre 1} provides a counterexample when $n=2$). Theorem \ref{linear} gives a positive answer to Zelmanov's conjecture when $n$ is sufficiently large compared to $r$. See \cite{AG} for recent developments concerning Zelmanov's conjecture.
\end{rque}

\begin{proof}
The implications $(1)\implies (2)$ and $(1)\implies (3)$ are obvious. Let us prove $(3)\implies (1)$. Lemma 6.4 in \cite{CDM} asserts that there exists an integer $n'_r$ (depending only on $r$) such that if $n\geqslant n'_r$ and $\rho:F_n\rightarrow \mathrm{GL}_r(\mathbb{C})$ is a homomorphism, then $\rho(\mathcal{P}_n)$ is Zariski dense in the Zariski closure of $\Gamma=\mathrm{Im}(\rho)$ (note that the lemma is stated for the special linear group, but $\mathrm{GL}_r(\mathbb{C)}$ embeds into $\mathrm{SL}_{r+1}(\mathbb{C)}$). Since $\mathrm{Im}(\rho)$ is finitely generated, it has a torsion-free subgroup $\Gamma_0$ by Selberg's lemma. Let $N$ denote the index of $\Gamma_0$ in $\Gamma$. If $\rho$ is totally elliptic then $\rho(x^{N!})=1$ for every $x\in\mathcal{P}_n$. Therefore $\rho(\mathcal{P}_n)$ is contained in the set $E=\lbrace M\in \mathrm{GL}_r(\mathbb{C}) \ \vert \ M^{N!}=I_r\rbrace$, which is Zariski closed. Lemma 6.4 in \cite{CDM} implies that $\mathrm{Im}(\rho)$ is contained in $E$. Thus $\mathrm{Im}(\rho)$ is a linear group of bounded exponent, so it is finite by a well-known result of Burnside. It remains to prove $(2)\implies (1)$. We will give an elementary argument that does not rely on any deep result. Suppose that $\rho$ is $\mathrm{Out}(F_n)$-finite. Let $x\in F_n$ be a primitive element. We will prove that $\rho(x)$ is of finite order. There exists an automorphism $\sigma$ of $F_n$ such that $\sigma(a_1)=x$, so after replacing $\rho$ by $\rho\circ \sigma$ (which is still $\mathrm{Out}(F_n)$-finite), we may assume that $x=a_1$. Recall that for $i\neq 1$, the transvection $\tau_{i,1}$ is the automorphism of $F_n$ such that $\tau_{i,1}(a_k)=a_k$ if $k\neq i$ and $\tau_{i,1}(a_i)=a_1a_i$. Consider the subset $E$ of $\mathrm{GL}_r(\mathbb{C})^{n-1}$ defined as follows: 
\begin{align*} 
E &=\lbrace \rho\circ\tau_{2,1}^{k_2}\circ \cdots\circ \tau_{n,1}^{k_n}(a_1,\ldots,a_n) \ \vert \ (k_2,\ldots,k_n)\in\mathbb{Z}^{n-1}\rbrace \\
& = \lbrace (\rho(a_1),\rho(a_1^{k_2}a_2),\ldots,\rho(a_1^{k_n}a_n)) \ \vert \ (k_2,\ldots,k_n)\in\mathbb{Z}^{n-1}\rbrace \\
 & = \lbrace \rho(a_1)\rbrace\times \langle \rho(a_1)\rangle\lbrace \rho(a_2)\rbrace\times \cdots\times \langle \rho(a_1)\rangle\lbrace \rho(a_n)\rbrace.
\end{align*}
Let $\rho_1,\ldots,\rho_s$ be representatives of the orbits of $[\rho]$ under the action of $\mathrm{Out}(F_n)$. For each $(g_1,\ldots,g_n)\in E$, there exist an integer $1\leqslant i\leqslant s$ and an element $g\in\mathrm{GL}_r(\mathbb{C})$ such that $(g_1,\ldots,g_n)=\mathrm{ad}(g)\circ \rho_i(a_1,\ldots,a_n)$. So we have $E\subset \cup_{i=1}^s\mathrm{GL}_r(\mathbb{C})\cdot \rho_i(a_1,\ldots,a_n)$, where $\mathrm{GL}_r(\mathbb{C})$ acts by conjugation. Taking the Zarski closures of these sets, we obtain $(n-1)\dim(\mathrm{Cl}(\langle \rho(a_1)\rangle))\leqslant r^2$. In fact, we can even bound the dimension by $r^2-1$ by removing the dimension of the centraliser in $\mathrm{GL}_r(\mathbb{C})$ of $\rho_i(a_1,\ldots,a_n)$, which is at least 1. Therefore, if $n-1>r^2-1$, i.e. if $n>r^2$, then $\dim(\mathrm{Cl}(\langle \rho(a_1)\rangle))=0$, so $\langle \rho(a_1)\rangle$ is finite. Conclusion: we can take $n_r=\max(n'_r,r^2-1)$.\end{proof}

\section{$\mathrm{Mod}$-finite homomorphisms in genus at least one are totally elliptic}\label{3}

\subsection{Infinite virtually cyclic image}

This Subsection is the analogue of \ref{sectionVZ} but for surface groups. We begin with the case where the image is finite-by-$\mathbb{Z}$.

\begin{lemme}\label{vZc}
Let $\rho:\pi_1(S_{g,n})\rightarrow F\rtimes\mathbb{Z}$ be a homomorphism, with $F$ finite. If $\rho$ is $\mathrm{Mod}$-finite then $\mathrm{Im}(\rho)$ is finite. 
\end{lemme}

\begin{proof}
Fix the standard geometric presentation for $\pi_1(S,x)$: \[\langle a_1,b_1,\ldots,a_g,b_g,c_1,\ldots,c_n \ \vert \ [a_1,b_1]\cdots [a_g,b_g]c_1\cdots c_b=1\rangle.\]
If $\rho(\lbrace a_1,b_1,\ldots,a_g,b_g\rbrace)$ is contained in $F$, then there is $1\leqslant j\leqslant n$ such that $\rho(c_j)$ has infinite order, so $\rho(a_1c_j)$ has infinite order. Moreover, note that $a_1c_j$ is a non-separating simple closed curve. Therefore, there is a non-separating simple closed curve $x$ such that $\rho(x)$ has infinite order. We can assume that $x=a_1$. For $m\in \mathbb{N}$, $\rho\circ \tau^m_{a_1}(b_1)=\rho(b_1a_1^m)$. Therefore, for $m\neq m'$, $\rho\circ \tau^m_{a_1}(b_1)$ and $\rho\circ \tau^{m'}_{a_1}(b_1)$ are not conjugate.\end{proof}

Then, we deal with the case where the image of $\rho$ is finite-by-$D_{\infty}$. We will show that in genuses $0$ and $1$, there exist such homomorphisms that are $\mathrm{Mod}$-finite but not totally elliptic (for any number $n$ of boundary components). This cannot happen for $g\geqslant 2$, because of the following lemma, which is proved by embedding $D_{\infty}$ into $\mathrm{SL}_2(\mathbb{C})$. 

\begin{lemme}[see Lemma 3.3 in \cite{BGMW}]\label{dihedral_fini}Let $\rho:\pi_1(S_{g,n})\rightarrow D_{\infty}$ be a homomorphism. Suppose that $g\geqslant 2$. If $\rho$ is $\mathrm{Mod}$-finite, then $\mathrm{Im}(\rho)$ is finite.
\end{lemme}

Then, we deal with genuses $0$ and $1$. 

\begin{lemme}\label{S11}Let $g\in\lbrace 0,1\rbrace$ and $n\geqslant 0$, with $2g+n\geqslant 3$. There exists a homomorphism $\rho:\pi_1(S_{g,n})\rightarrow D_{\infty}$ that is $\mathrm{Mod}$-finite but not totally elliptic.
\end{lemme}

\begin{proof}First, suppose that $g=0$. Consider the homomorphism \[\rho:\pi_1(S_{0,3})=\langle a_1,a_2,a_3,a_4 \ \vert \ a_1a_2a_3=1 \rangle\rightarrow D_{\infty}=\langle i_1,i_2 \ \vert \ i_1^2=i_2^2=1\rangle\] such that $\rho(a_1)=i_1$, $\rho(a_2)=i_2$, $\rho(a_3)=(i_1i_2)^{-1}$. The modular group of $\pi_1(S_{0,3})$ is finite, so $\rho$ is trivially $\mathrm{Mod}$-finite, but it is not totally elliptic since $\rho(a_1a_2)$ has infinite order. Then, the case where $n\geqslant 4$ follows from Lemma \ref{pullback}. Then, suppose that $g=1$. Consider the homomorphism $\rho:\pi_1(S_{1,1})=\langle a_1,a_2,c \ \vert \ [a_1,a_2]=c \rangle\rightarrow D_{\infty}=\langle i_1,i_2 \ \vert \ i_1^2=i_2^2=1\rangle$ such that $\rho(a_1)=i_1$, $\rho(a_2)=i_2$ and $\rho(c)=(i_1i_2)^2$. Recall that $\mathrm{Mod}(S_{1,1})$ is generated by $\tau_1:(a_1,a_2)\mapsto (a_1,a_2a_1)$ and $\tau_2:(a_1,a_2)\mapsto(a_1a_2,a_2)$. The orbit of $[\rho]$ has cardinality 6 (one can check that it is the same as in Lemma \ref{exn=2}), but $\rho$ is not totally elliptic since $\rho(a_1a_2)$ has infinite order. Then, the case where $n\geqslant 2$ is an immediate consequence of Lemma \ref{pullback} below.
\end{proof}

\begin{lemme}\label{finiteorbit}
Let $G,H$ be two groups. Let $\Gamma\subset \Gamma'\subset \mathrm{Out}(H)$ with $[\Gamma':\Gamma]<\infty$. If a homomorphism $\rho:H\rightarrow G$ is $\Gamma$-finite, then it is $\Gamma'$-finite.
\end{lemme}

\begin{proof}
Let $\rho_1,\ldots,\rho_k:H\rightarrow G$ be representatives of the $\Gamma$-orbit of $[\rho]$, and let $\gamma'_1,\ldots,\gamma'_{\ell}\in \Gamma'$ be such that $\Gamma'=\cup_{i=1}^{\ell}\Gamma\gamma'_i$. Then $\rho_j\circ \gamma'_i$ for $1\leqslant j\leqslant k$ and $1\leqslant i\leqslant \ell$ are representatives of the $\Gamma'$-orbit of $[\rho]$. 
\end{proof}

\begin{lemme}\label{pullback}
Let $G$ be a group. Let $\varphi:\pi_1(S_{g,n})\rightarrow\pi_1(S_{g,n-1})$ be the epimorphism obtained by killing one of the boundary generators. If $\rho : \pi_1(S_{g,n-1})\rightarrow G$ is $\mathrm{Mod}$-finite then $\rho\circ \varphi : \pi_1(S_{g,n})\rightarrow G$ is $\mathrm{Mod}$-finite. Moreover, if $\rho$ is not totally elliptic, then $\rho\circ \varphi$ is not totally elliptic. 
\end{lemme}

\begin{proof}Let $\rho_1,\ldots,\rho_k:\pi_1(S_{g,n-1})\rightarrow G$ be representatives of the $\mathrm{Mod}(\pi_1(S_{g,n-1}))$-orbit of $[\rho]$. Let $b$ be the boundary generator of $\pi_1(S_{g,n})$ killed by $\varphi$, and let $\Gamma$ be the stabiliser of the conjugacy class of $b$ in $\mathrm{Mod}(S_{g,n})$. Note that each $\gamma\in \Gamma$ induces $\bar{\gamma}\in \mathrm{Mod}(S_{g,n-1})$, and we have $\varphi\circ \gamma=\bar{\gamma}\circ \varphi$, so $(\rho\circ \varphi)\circ \gamma=\rho\circ \bar{\gamma}\circ \varphi=\mathrm{ad}(g)\circ (\rho_i\circ \varphi)$, so $\rho_1\circ \varphi,\ldots,\rho_k\circ \varphi$ are representatives of the $\Gamma$-orbit of $[\rho\circ \varphi]$. Then, note that $\Gamma$ is a finite-index subgroup of $\mathrm{Mod}(S_{g,n})$. From Lemma \ref{finiteorbit}, it follows that the $\mathrm{Mod}(S_{g,n})$-orbit of $[\rho\circ \varphi : \pi_1(S_{g,n})\rightarrow G]$ is finite. Finally, the fact that $\rho\circ \varphi$ is not totally elliptic if $\rho$ is not totally elliptic follows from the definition of $\varphi$. 
\end{proof}

\subsection{Genus at least 3}

In this subsection, we prove that every $\mathrm{Mod}$-finite homomorphism in genus at least three with non-elementary image is totally elliptic. The general case is treated in the next subsection by different methods. The techniques introduced here, however, will be used again in Subsection~\ref{final}.

\subsubsection{Preliminaries}

\begin{lemme}
Let $G$ be a group. Suppose that for every element $g\in G$ of infinite order, the centraliser of $g$ in $G$ is virtually cyclic. Let $k\geqslant 1$ be an integer. For every $g\in G'=G^k\rtimes \mathfrak S_k$ of infinite order, $C_{G'}(g)$ maps onto $\mathbb{Z}$.
\end{lemme}

\begin{proof}
Note that $g^{k!}=((g_1,\ldots,g_k),\mathrm{id})\in  G^k\rtimes \mathfrak S_k$. Since $g$ is of infinite order, there exists an integer $1\leqslant j\leqslant g$ such that $g_j$ has infinite order. Without loss of generality, suppose that $j=1$. The centraliser $C$ of $((g_1,\ldots,g_k),\mathrm{id})$ in $G^k\rtimes \mathfrak S_k$ is the set $\lbrace ((h_1,\ldots,h_k),\sigma)\in G^k\rtimes \mathfrak S_k \ \vert \ h_{\ell}^{-1}g_{\ell}h_{\ell}=g_{{\sigma}^{-1}(\ell)} \text{ for every } 1\leqslant \ell \leqslant k\rbrace$. So, the kernel of the natural map $C\rightarrow S_k$ is $\prod_{i=1}^kC_G(g_i)$, and hence $\prod_{i=1}^kC_G(g_i)$ is of finite index in $C$. Since $g_1$ is of infinite order, there is a homomorphism $C_G(g_1)\rightarrow \mathbb{Z}$ mapping $g_1$ to a nonzero integer. Therefore, there is a homomorphism $\chi : \prod_{i=1}^kC_G(g_i)\rightarrow \mathbb{Z}$ such that $\chi(\Psi(\tau_i^{k!}))\neq 0$. Let $s$ be the index of $\prod_{i=1}^kC_G(g_i)$ in $C$. Note that the homomorphism $\chi' : C\rightarrow \mathbb{Z}$ defined in Lemma \ref{lem:extension} satisfies $\chi'(\Psi(\tau_i^{k!}))=s\chi(\Psi(\tau_i^{k!}))$ since $\prod_{i=1}^kC_G(g_i)$ is normal in $C$. In particular, $\chi'(\Psi(\tau_i^{k!}))\neq 0$, and thus $\chi'(\Psi(\tau_i))=\chi'(\Psi(\tau_i^{k!}))/{k!}\neq 0$.
\end{proof}

\begin{prop}\label{bridson0}
Let $G$ be a group such that, for every element $g\in G$ of infinite order, the centraliser of $g$ in $G$ is virtually cyclic. Suppose that $S$ is of genus at least $3$. Let $k\geqslant 1$ be an integer. Let $\Psi:\mathrm{Mod}(S)\rightarrow G'=G^k\rtimes \mathfrak S_k$ be a homomorphism. If $T$ is the Dehn twist about any simple closed curve $c\in S$, then $\Psi(T)$ is of finite order.
\end{prop}

\begin{proof}
Suppose that $g=\Psi(T_c)$ has infinite order. By the previous lemma, there is an epimorphism $\pi : C_{G'}(g)\twoheadrightarrow \mathbb{Z}$ such that $\pi(g)\neq 0$. This gives a homomorphism $\pi\circ \Psi_{\vert C_{\mathrm{Mod}(S)}(T)}: C_{\mathrm{Mod}(S)}(T)\rightarrow \mathbb{Z}$ and thus a homomorphism $\varphi : \mathrm{Ab}(C_{\mathrm{Mod}(S)}(T))\rightarrow \mathbb{Z}$ such that $\varphi(T)\neq 0$, which contradicts Proposition 2.4 in \cite{Bridson} according to which the abelianisation of the centraliser of $T$ in $\mathrm{Mod}(S)$ is finite.\end{proof}

\begin{prop}\label{bridson}
Let $G$ be a group such that, for every element $g\in G$ of infinite order, the centraliser of $g$ in $G$ is virtually cyclic. Suppose that $S$ is of genus at least $3$. Let $k\geqslant 1$ be an integer. Let $\Psi:\mathrm{Mod}(S,x)\rightarrow G'=G^k\rtimes \mathfrak S_k$ be a homomorphism. If $T$ is the Dehn twist about any simple closed curve $c$ disjoint from $x$, then $\Psi(T)$ is of finite order.
\end{prop}

\begin{proof}
The group $\mathrm{Mod}(S,x)$ can be viewed as $\mathrm{Mod}(S\setminus\{x\})$, and Proposition 2.4 in \cite{Bridson} allows punctures, so the proof of the previous proposition remains valid.
\end{proof}

\begin{prop}\label{conclusion}
Let $G$ be a group such that, for every element $g\in G$ of infinite order, the centraliser of $g$ in $G$ is virtually cyclic. Suppose that $S$ is of genus at least $3$. Let $k\geqslant 1$ be an integer. Let $\Psi:\mathrm{Mod}(S,x)\rightarrow G'=G^k\rtimes \mathfrak S_k$ be a homomorphism. Let $\mathrm{Push}:\pi_1(S,x)\rightarrow \mathrm{Mod}(S,x)$ be the point-pushing inclusion. For every $c\in \pi_1(S,x)$, $\Psi\circ \mathrm{Push}(c)$ is of finite order.
\end{prop}

\begin{proof}
Let $c_+$ and $c_-$ be two curves obtained by pushing the two sides of $c$ slightly away from $x$. Then the point-pushing map satisfies $\mathrm{Push}(c)=T_{c_+}T_{c_-}^{-1}$. The two curves $c_+$ and $c_-$ are disjoint, hence the two twists commute. By the previous proposition, $\Psi(T_{c_+})$ and $\Psi(T_{c_-})$ are of finite order, and they commute. It follows that $\Psi\circ \mathrm{Push}(c)$ is of finite order.
\end{proof}

\subsubsection{Induced homomorphism and proof of the main result}\label{induced}

Let $G$ and $H$ be two groups. Let $K\subset H$ be a subgroup of index $n$, and let $f : K\rightarrow G$ be a homomorphism. Let $h_1, \ldots, h_n$ be representatives of the cosets of $H/K$. That is, we decompose $H$ as the disjoint union $H=\cup_{i=1}^nh_iK$. Without loss of generality, assume that $h_1$ is trivial. For every $h\in H$ and $1\leqslant i\leqslant n$, there exist unique $1\leqslant\sigma^{-1}_h(i)\leqslant n$ and $k_i(h)\in K$ such that $h_{i} h = k_i (h)h_{\sigma_h^{-1}(i)}$. Note in particular that $k_i(h)=h_ihh_i^{-1}$ if $K$ is a normal subgroup of $H$. Let $\varphi\colon \mathfrak S_n\to \mathrm{Aut}(G^n)$ be defined by $\varphi(\sigma)\colon \left (g_1, \ldots, g_n\right )\mapsto \left (g_{\sigma^{-1}(1)}, \ldots, g_{\sigma^{-1}(n)}\right )$. Let us define $\Psi: H\to G^n\rtimes_{\varphi} \mathfrak S_n$ by $\Psi\colon h\mapsto \left ((f(k_1(h)), \ldots, f \left (k_n(h))\right ), \sigma_h
\right )$.

\begin{lemme}
The map $\Psi$ is a homomorphism.
\end{lemme}

\begin{proof}
Let $h,h'\in H$. Note that $k_i(hh')=k_i(h)k_{\sigma_h^{-1}(i)}(h')$. It follows that $\Psi(h)\Psi(h')=\Psi(hh')$.
\end{proof}

\begin{te}\label{ingenusgeq3}
 Let $G$ be a hyperbolic group and $\rho:\pi_1(S_{g,n})\rightarrow G$ be a $\mathrm{Mod}$-finite homomorphism. If $g\geqslant 3$ then $\rho$ is totally elliptic.
\end{te}

\begin{proof}
Write $S$ for $S_{g,n}$. Let $\rho : \pi_1(S)\rightarrow G$ be a $\mathrm{Mod}$-finite homomorphism. Suppose towards a contradiction that $\mathrm{Im}(\rho)$ is infinite.

By Lemma \ref{vZc}, $\mathrm{Im}(\rho)$ cannot be finite-by-$\mathbb{Z}$. It follows that $\mathrm{Im}(\rho)$ is either non-elementary or finite-by-$D_{\infty}$. In any case, $C_G(\mathrm{Im}(\rho))$ is finite.

By assumption, $[\rho]$ has finite orbit under the action of $\mathrm{Mod}(S)$, so $[\rho]$ also has finite orbit under the action of $\mathrm{Mod}(S,x)$ (simply because $\mathrm{Mod}(S,x)$ acts on $\mathrm{Hom}(\pi_1(S,x),G)/G$ via the natural homomorphism $\mathrm{Mod}(S,x)\rightarrow \mathrm{Mod}(S)$). Let $\Gamma$ be the stabiliser of $[\rho]$ in $\mathrm{Mod}(S,x)$. For every $\gamma\in \mathrm{Mod}(S,x)$, there exists an element $g_{\gamma}\in G$ such that $\rho\circ \gamma=\mathrm{ad}(g_{\gamma})\circ \rho$. We would like to define a homomorphism $\psi: \Gamma\rightarrow G$ by $\psi(\gamma)=g_{\gamma}$, but the element $g_{\gamma}$ is not unique in general, and thus $\psi$ is not well-defined. To overcome this problem, first define $H=N_G(\mathrm{Im}(\rho))$ and let $\rho_H:\pi_1(S)\rightarrow H$ be the corestriction of $\rho$ to $H$. Then, note that $C_G(\mathrm{Im}(\rho))$ is normal in $H$, define $G'=H/C_G(\mathrm{Im}(\rho))$, let $\pi:H\rightarrow G'$ be the natural epimorphism and define $\theta=\pi\circ \rho_H$. Note that the element $g_{\gamma}$ belongs to $H$, and that if $\rho\circ \gamma=\mathrm{ad}(g_{\gamma})\circ \rho=\mathrm{ad}(g_{\gamma'})\circ \rho$ then $g_{\gamma}^{-1}g_{\gamma'}$ belongs to $C_G(\mathrm{Im}(\rho))$. Hence, the element $\pi(g_{\gamma})$ is the unique element of $G'$ such that $\theta\circ \gamma=\mathrm{ad}(\pi(g_{\gamma}))\circ \theta$, so we can define a homomorphism $\psi: \Gamma\rightarrow G'$ by $\psi(\gamma)=\pi(g_{\gamma})$. See Lemma 2.2.2 in \cite{LL} for a similar argument in the context of linear groups.

Set $[\mathrm{Mod}(S,x):\Gamma]=k$. Let $\bar{\psi}:\mathrm{Mod}(S,x)\rightarrow G^k\rtimes \mathfrak S_k$ be the homomorphism induced by $\psi$ (see \ref{induced}). By Proposition \ref{conclusion}, for every $c\in \pi_1(S,x)$, $\bar{\Psi}\circ \mathrm{Push}(c)$ is of finite order (note that Proposition \ref{conclusion} applies because, since $N_G(\mathrm{Im}(\rho))$ is contained in a hyperbolic group and since $C_G(\mathrm{Im}(\rho))$ is finite, the centraliser of every element of $G'$ of infinite order is virtually cyclic). But note that $\Psi\circ \mathrm{Push}=\theta$ and that $\mathrm{Push}(\pi_1(S))$ is normal in $\mathrm{Mod}(S,x)$, so for any $c\in\pi_1(S)$, the first component of $\bar{\Psi}(\mathrm{Push}(c))$ is $\Psi(\mathrm{Push}(c))=\theta(c)$. Therefore, $\theta(c)$ is of finite order. Finally, recall that $\theta=\pi\circ \rho_H$, so $\pi(\rho(c))$ is of finite order. But $\ker(\pi)=C_G(\mathrm{Im}(\rho))$ is finite, thus $\rho(c)$ is of finite order.\end{proof}

\subsection{Genus at least 1}

We will prove that every $\mathrm{Mod}$-finite homomorphism in genus at least one with non-elementary image is totally elliptic. This is the combination of Propositions \ref{lemme1.0} and \ref{th:simple_finite_order}. 

\subsubsection{Non-separating curves}

We treat non-separating simple closed curves as we treated primitive elements in the case of free groups. Note that there is no assumption about the genus of the surface $S$ in the following result. 

\begin{prop}\label{lemme1.0}
Let $G$ be a hyperbolic group. Let $S$ be a surface of finite type. Fix $x\in S$. Let $\rho\colon \pi_1(S, x)\to G$ be a homomorphism whose image is non-elementary and whose conjugacy class has finite orbit under the action of $\mathrm{Mod}(S)$. For every $\gamma\in \pi_1(S)$ freely homotopic to a non-separating simple closed curve, $\rho(\gamma)$ has finite order.
\end{prop}

\begin{proof}Suppose that there exists a non-separating simple closed curve $c$ such that $\rho(c)$ has infinite order, and let us prove that the orbit of $[\rho]$ is infinite. Let $\tau_c$ be the Dehn twist around $c$ and let $b$ be a simple closed curve transverse to $c$ such that $\rho(\langle b,c\rangle)$ is non-elementary (such a curve $b$ exists because $\pi_1(S)$ is generated by $c$ together with a set of simple closed curves that are transverse to $c$). We obtain infinitely many classes $[\rho\circ\tau_c^n]$ exactly as in the proof of Proposition \ref{te2.1}, using Baumslag's lemma \ref{baumslag}.\end{proof}

\subsubsection{Separating curves}

\begin{prop}\label{th:simple_finite_order}
Let $G$ be a hyperbolic group. Let $S$ be a surface of finite type, of genus $g\geqslant 1$. Fix $x\in S$. Let $\rho\colon \pi_1(S, x)\to G$ be a homomorphism whose image is non-elementary and whose conjugacy class has finite orbit under the action of $\mathrm{Mod}(S)$. For every $\gamma\in \pi_1(S)$ freely homotopic to a separating simple closed curve, $\rho(\gamma)$ has finite order.
\end{prop}
\begin{rque}
The only property of hyperbolic groups we will use, is that the centraliser $C$ of an infinite order element inserts into a short exact sequence 
\[1\to K\to C\to \mathbb Z\to 1\]
where $K$ is a finite group.    
\end{rque}

Let $\Gamma$ be the finite index subgroup of $\mathrm{Mod}(S, x)$ of elements stabilising the conjugacy class of $\rho$.
Fix $n\geqslant 1$ such that $f^n\in \Gamma$ for every $f\in \mathrm{Mod}(S, x)$.
For every $f\in \Gamma$, there exists $\Phi(f)\in G$ such that $\rho\circ f = \Phi(f)\rho \Phi(f)^{-1}$.
We would like to define $\Phi\colon \Gamma\to G$ by  $f\mapsto \Phi(f)$.
However, this is not possible in general, since $\Phi(f)$ is only defined up to multiplication with an element of $C_G\left (\rho\left ( \pi_1 S\right )\right )$.
We get round this problem by projecting $\Phi(f)$ in the quotient $L = M / C_G\left (\rho(\pi_1 S)\right )$, where 
\[M = \bigcup_{f\in \Gamma} \{g\in G\mid \rho\circ f = g\rho g^{-1}\}.\]
The following observations allow us to do so.   
\begin{lemme}
    The set $M$ of $g\in G$ such that there exists $f\in \Gamma$ so that $\rho\circ f = g\rho g^{-1}$ is a subgroup of $G$.
    Moreover $\rho\left (  \pi_1 S\right )\leqslant M$ and $C_G\left (\rho(\pi_1 S)\right )\unlhd M$
\end{lemme}
\begin{proof}
    We leave it to the reader to check that $M$ forms a group.
    If $f = \mathrm{push}(\alpha)$, $\alpha\in \pi_1(S, x)$, then $\rho\circ f = \alpha \rho \alpha^{-1}$, thus $\rho\left (  \pi_1 S\right )\leqslant M$.
    By definition $C_G\left (\rho(\pi_1 S)\right )$ is a subgroup of $M$.
    If $h\in C_G\left (\rho(\pi_1 S)\right )$ and $g\in M$, then there exists $f\in \Gamma$ such that $\rho \circ f = g\rho g^{-1}$. We have $g^{-1}hg\in C_G\left (\rho \left (\pi_ 1S\right ) \right )$ since for every $\alpha\in \pi_1(S)$,
    \begin{align*}
        \left (g^{-1}hg\right )\rho(\alpha) &= g^{-1}h\rho \left ( f(\alpha)\right ) g \\
        &= g^{-1}\rho\left ( f(\alpha)\right ) h g\\
        &= \rho\left (\alpha\right ) \left (g^{-1} h g\right ).\qedhere
    \end{align*}
\end{proof}

Let $\rho'\colon \pi_1(S)\to M$ be the composition $\pi\circ \rho$, where $\pi\colon M\to L$ is the projection.
Since $\rho$ is nonelementary, $C_G\left (\rho (\pi_1 S)\right )$ is finite.
Observe that for $\alpha\in \pi_1(S)$, the order of $\rho'(\alpha)$ is finite if and only if the one of $\rho(\alpha)$ is.
We have 
\[\rho' = \Phi\circ \mathrm{push}.\]
Moreover $L$ has the property that centralisers of infinite order elements are finite-by-$\mathbb Z$.
\begin{lemme}
    Let $l\in L$ be an element of infinite order.
    There exists a finite group $K$ and an exact sequence 
    \[1\to K \to C_{L}(l)\to \mathbb Z\to 1.\]
\end{lemme}
\begin{proof}
    Let $m\in M$ be such that $\pi(m) = l$.
    Since $C_G(m)$ is virtually cyclic, so is $C_M(m)$.
    Note that
\[\pi^{-1}\left (C_L(l)\right ) = \{y\in M\mid [y,m] \in C_G\left (\rho(\pi_1 S)\right )\}.\]
    Let  $F\colon \pi^{-1}\left (C_L(l)\right )\to C_G\left (\rho (\pi_1 S)\right )$ be defined by $F(y)= [y,m]$.
    Recall that since $\rho$ is nonelementary, $C_G\left (\rho (\pi_1 S)\right )$ is finite.
    The kernel of $F$ is in $C_M(m)$ is thus virtually cyclic.
    Therefore $C_L(l) = \pi\left (\pi^{-1} \left (C_L(l)\right )\right )$ is virtually cyclic.
    As a virtually cyclic group, $C_L(x)$ satisfies the following dichotomy. There exists a finite group $K$ such that either
    \begin{enumerate}
        \item there exists a short exact sequence 
        \[1\to K\to C_L(x)\xrightarrow{\varphi} \mathbb Z\to 1\]
        \item there exists a short exact sequence 
        \[1\to K\to C_L(x)\xrightarrow{\varphi} D_{\infty}\to 1\]
        where $D_\infty$ is the infinite dihedral group, $D_\infty = \left (\mathbb Z/ 2\mathbb Z\right )*\left (\mathbb Z/ 2\mathbb Z\right )$.    \end{enumerate}
 We cannot be in the second case. Indeed, since $x\in Z\left (C_L(x)\right )$, we would have that $\varphi(x)\in Z(D_\infty) =\{1\}$. But then $x$ would belong to $K$ and have finite order.
\end{proof}
In the rest of the proof of \ref{th:simple_finite_order}, we will only need to consider $\rho'$ and not $\rho$, therefore for simplicity we write $\rho$ instead of $\rho'$.

If $\alpha\in \pi_1(S, x)$ is freely homotopic to a separating simple closed curve, then there exists $\gamma_1, \gamma_2\subset S\setminus \{x\}$ separating simple closed curves such that $\rho(\alpha) = \Phi(T_{\gamma_1} T_{\gamma_2}^{-1})$, and $T_{\gamma_1}$ and $T_{\gamma_2}$ commute. Therefore if $\rho(\alpha)$ has infinite order, there must exist $\gamma\subset S\setminus \{x\}$ separating and simple such that $\Phi(T_\gamma^n)$ has infinite order.
Assume for contradiction that it is the case. There exists a finite group $K$ and an exact sequence
\[1\to K\to C\left (\Phi(T_\gamma^n)\right )\xrightarrow{\varphi} \mathbb Z\to 1.\]

By abuse of notation we sometimes identify a simple closed curve $c\subset S$ with an element of $\pi_1(S)$ freely homotopic to it. We can then consider $\rho(c)$, that is only well-defined up to conjugacy and inverse. The orders of $\rho(c)$ and $\Phi(T_c^n)$ are related as follows.
\begin{lemme}
    Let $c \subset S\setminus \{x\}$ be a simple closed curve such that $\rho(c)$ has finite order.
    The image of $T_c^n$ by $\Phi$ has finite order.
\end{lemme}
\begin{proof}
    Suppose that $m\geqslant 1$ is such that $\rho(c)^m =1_L$. We may assume that $n$ divides $m$.
    Suppose first that $c$ is separating and write $S  = S_1\cup S_2$ with $x\in S_1$.
    The curve $c$ splits $\pi_1(S)$ as an amalgamated product \[\pi_1(S) = \pi_1(S_1)*_{c} \pi_1(S_2).\]
    The twist $T_c^m$ acts trivially on $\pi_1(S_1)$ and by conjugacy by $c^m$ on $\pi_1(S_2)$.
    Hence $\rho\circ T_c^m = \rho$. Therefore by definition of $\Phi$, we get $\Phi(T_c^m) = 1_L$.
    Similarly if $c$ is nonseparating, then $c$ presents $\pi_1(S)$ as a HNN extension, and if $\rho(c)^m = 1_L$, then $\rho\circ T_c^m = \rho$.
\end{proof}
\begin{co}\label{cor:finite_order_simple_curves}
    The image of $\gamma$ by $\rho$ has infinite order.
    For every nonseparating simple closed curve $c$, $\Phi(T_c^n)$ has finite order.
\end{co}
The curve $\gamma$ splits $S$ into two subsurfaces $S_1, S_2$, with $x\in S_1$.
Let us observe that $S_1$ must have genus zero.
\begin{lemme}\label{lem:S1_genus_zero}
    The genus of $S_1$ is zero.
\end{lemme}
\begin{proof}
    Suppose for contradiction that the genus of $S_1$ is at least one.
    Since $T_\gamma$ is central in $\mathrm{Mod}(S_1, x)$, the restriction of $\Phi$ to $\mathrm{Mod}(S_1, x)\cap \Gamma$ takes values in $C\left(\Phi(T_\gamma^n)\right )$.
    Let $\chi\colon \pi_1(S_1, x)\to \mathbb Z$ be defined by \[\chi = \varphi\circ \Phi\circ \mathrm{push} = \varphi\circ \rho.\]
    For every $\alpha\in \pi_1(S_1, x)$, the order of $\rho(\alpha)$ is finite if and only if $\chi(\alpha) = 0$.    
    But there exists a nonseparating simple curve $\alpha$ such that  $\alpha\gamma$ is simple and nonseparating.
    This contradicts \ref{cor:finite_order_simple_curves}, since then
    \[\chi(\alpha) + \chi(\gamma) = \chi(\alpha\gamma) = 0.\qedhere\]
\end{proof}
To conclude the proof of \ref{th:simple_finite_order}, we show that we can assume that the genus of $S_1$ is at least one, replacing $\gamma$ by another curve $\delta$ if necessary.
\begin{lemme}\label{lem:another_curve}
    If the genus of $S_1$ is zero, then there exists a separating curve $\delta\subset S\setminus \{x\}$ that splits $S$ as $S = S'_1\cup S'_2$ and such that
    \begin{enumerate}
        \item $x\in S'_1$,
        \item the genus of $S_1'$ is at least one,
        \item The order of $\Phi(T_\delta^{n})$ is infinite.
    \end{enumerate}
\end{lemme}
The centrality of $T_\gamma^n$ in the mapping class group of a subsurface $F$ of $S_2$ will allow us to find such a $\delta$.
In order to use relations in $\mathrm{Mod}(F)$, we will need the following, allowing us to go from $\chi = \varphi \circ \Phi$ defined on $\mathrm{Mod}(F)\cap \Gamma$ to $\chi'$ defined on $\mathrm{Mod}(F)$.
\begin{lemme}\label{lem:extension}
    Let $\Gamma$ be a finite index subgroup of a group $H$, and $\chi\colon \Gamma\to \mathbb Z$ be a homomorphism. There exists $\chi'\colon H\to \mathbb Z$ such that for $x\in \Gamma$,
    \begin{enumerate}
        \item If $x$ is central in $H$ then \[\chi'(x) = 0\Longleftrightarrow \chi(x) = 0.\]
        \item If each conjugate $y$ of $x$ belongs to $\Gamma$ and satisfies $\chi(y)=0$, then $\chi'(x) = 0$.
    \end{enumerate}
\end{lemme}
Let us first assume that \ref{lem:extension} holds, and prove \ref{lem:another_curve}.
\begin{proof}
    The genus of $S_2$ is at least one.
    Let $\delta\subset S_2$ be a separating simple curve such that $\delta$ splits $S_2$ as $S_2 = F_1\cup F_2$, with $F_1$ a genus one surface with exactly two boundary components, $\gamma$ and $\delta$. 
    Since $T_\gamma$ is central in $\mathrm{Mod}(F_1)$, the restriction of $\Phi$ to $\mathrm{Mod}(F_1)\cap \Gamma$ takes values in the centraliser of $\Phi(T_\gamma^n)$.
    Let $\chi\colon \mathrm{Mod}(F_1)\cap \Gamma\to \mathbb Z$ be defined by $\chi = \varphi\circ \Phi$, and $\chi'\colon \mathrm{Mod}(F_1)\to \mathbb Z$ as in \ref{lem:extension}.
    The star relation, see for example \cite[Section 5.2.3]{FarbMargalit} shows that there exists nonseparating simple closed curves $c_1, c_2, b\subset F_1$ such that 
    \begin{equation}\label{eq:star_rel}
            \left (T_{c_1}^2 T_{c_2}T_b\right )^3 = T_\gamma T_\delta
    \end{equation}
    For every nonseparating simple closed curve $c$, the order of $\Phi(T_c^n)$ is finite thus $\chi(T_c^n) = 0$. 
    It is also the case for all its conjugates.
    Indeed if $y =f T_c^n f^{-1}$, then $y = T_{f(c)}^n$ is in $\mathrm{Mod}(F_1)\cap \Gamma$ and satisfies $\chi(y) = 0$.
    Therefore by \ref{lem:extension}, $\chi'(T_c^n) = 0$ and $\chi'(T_c) =\frac{1}{n}\chi'(T_c^n) =  0$.
    Therefore \ref{eq:star_rel} gives
    \[\chi'\left (T_\gamma\right ) + \chi'\left (T_\delta\right ) = 0.\]
    Since $\Phi(T_\gamma^n)$ has infinite order, $\chi(T_\gamma^n)\neq 0$. 
    The twist $T_\gamma^n$ is central in $\mathrm{Mod}(F_1)$, thus $\chi'(T_\gamma^n)$ does not vanish by \ref{lem:extension}. Therefore $\chi'(T_\gamma^n) = -\chi'(T_\delta^n)$ is not zero.
    Since $T_\delta^n$ is central in $\mathrm{Mod}(F_1)$, $\chi\left  (T_\delta^n\right ) \neq 0$ by \ref{lem:extension}.
    Therefore $\Phi(T_\delta^n)$ has infinite order.    
\end{proof}
Finally, we prove \ref{lem:extension}.
\begin{proof}
    Let $g_1, \ldots, g_m$ be representatives of $H / \Gamma$. For each $h\in H$ and $1\leqslant i\leqslant m$, there exists a unique $1\leqslant \sigma_h(i)\leqslant m$ such that $g_i hg_{\sigma_h(i)}^{-1}\in \Gamma$. Set
    \[\chi'(h) = \sum_{i = 1}^m \chi(g_i hg_{\sigma_{h(i)}}^{-1}).\]
    The map $\chi'$ is a homomorphism. Indeed if $h,h'\in H$, then \[g_i hh'g_{\sigma_{hh'}(i)}^{-1} = \left (g_ihg_{\sigma_h(i)}^{-1}\right )\left (g_{\sigma_h(i)} h' g_{\sigma_{hh'}(i)}^{-1}\right ).\]
    Since both $g_i hh'g_{\sigma_{hh'}(i)}^{-1}$ and $g_ihg_{\sigma_h(i)}^{-1}$ belong to $\Gamma$, so does $g_{\sigma_h(i)} h' g_{\sigma_{hh}'(i)}^{-1}$ and $\sigma_{hh'}(i) = \sigma_{h'}\circ\sigma_h(i)$.
    It follows that 
    \begin{align*}
        \chi'(hh') &= \sum_i \chi\left ( g_i hh'g_{\sigma_{hh'}(i)}^{-1}\right )\\
        &= \sum _i\chi\left (g_ihg_{\sigma_h(i)}^{-1}\right ) + \sum_i \left (g_{\sigma_h(i)} h' g_{\sigma_{h'}\left (\sigma_h(i)\right )}^{-1}\right )\\
        &= \chi'(h) + \chi'(h').
    \end{align*}
If $x\in \Gamma$ is central, then $\sigma_{x} = \mathrm{id}$ and $\chi'(x) = m\chi(x)$.
If every conjugate $y$ of $x$ belongs to $\Gamma$, then $\sigma_x = \mathrm{id}$ and setting $y_i = g_ixg_i^{-1}$, we have $\chi'(x) = \sum_i \chi(y_i)$.
\end{proof}

\section{Totally elliptic homomorphisms are $\mathrm{Mod}$-finite and the set $\mathrm{TE}(S,G)/G$ is finite}\label{1}

In this section we make no assumption on the genus of the surface $S$.

\begin{te}\label{coro_wellknown}
Let $G$ be a hyperbolic group and let $\rho: \pi_1(S)\rightarrow G$ be a homomorphism. If $\rho$ is totally elliptic, then it is $\mathrm{Mod}$-finite.
\end{te}

\begin{proof}Consider the standard generating set $E=\lbrace a_1,b_1,\ldots,a_g,b_g,c_1,\ldots,c_n\rbrace$ of $\pi(S)$. We make the following preliminary observation: for every $\sigma\in \mathrm{Mod}(S)$ and $1\leqslant i\leqslant n$, $\sigma(c_i)$ is conjugate to $c_i$, thus $\rho(\sigma(c_i))$ and $\rho(c_i)$ have the same translation length. Then, note that the set $E$ has the property that, for all $c,c'\in E$, one of $cc'$, $cc'^{-1}$ is a simple closed curve, so $\rho\circ \sigma(cc')$ or $\rho\circ\sigma(cc'^{-1})$ is of finite order since $\rho$ is totally elliptic by assumption. Therefore, by Lemma \ref{conjugate}, the image of $E$ by $\rho\circ \sigma$ is contained in the ball $B_R$ (after conjugation) and the constant $R$ does not depend on $\sigma\in \mathrm{Mod}(S)$ by the preliminary observation. Let $C$ denote the cardinality of $B_R$. Since the morphism $\rho\circ \sigma$ is entirely determined by the images of the elements of $E$, the size of the orbit of $[\rho]$ is bounded by $C^{2g+n}$. In fact, for $n\geqslant 1$, it is bounded by $C^{2g+n-1}$ since the generator $c_n$ is not needed.\end{proof}

Then, we will prove that the set $\mathrm{TE}(S,G)/G$ is finite and give another proof of Theorem \ref{coro_wellknown}. These results will follow from the following lemma.

\begin{lemme}\label{découpage0}
Suppose that $\pi_1(S)$ acts non-trivially (i.e.\ without a global fixed point) on a real tree $T$. Suppose moreover that the following condition holds: if $\gamma_1,\gamma_2\in \pi_1(S)$ act loxodromically on $T$, then their axes are equal or have compact intersection. Then there exists a (non boundary-parallel) simple closed curve $c\in \pi_1(S)$ acting loxodromically on $T$. Moreover, if $S$ is of genus $\geqslant 1$, then there exists such a curve $c$ which is non-separating.\end{lemme}

\begin{te}\label{pinching}
Let $G$ be a hyperbolic group. The set $\mathrm{TE}(S,G)/G$ is finite.  
\end{te}

\begin{proof}[Proof of Theorem \ref{pinching}]
 Suppose towards a contradiction that there exists a sequence $(\rho_n:\pi_1(S)\rightarrow G)_{n\in\mathbb{N}}$ of totally elliptic homomorphisms that are pairwise non-conjugate. By Subsection \ref{wellknownlemma}, we obtain a non-trivial action of $\pi_1(S)$ on a real tree $T$ by isometries that satisfies the assumptions of Lemma \ref{découpage0}. According to this lemma, we can find an essential simple closed curve $c$ acting loxodromically on $T$. If follows that the translation length of $\rho_n(c)$ in $G$ goes to infinity. In particular, $\rho_n(c)$ has infinite order for $n$ large enough, which contradicts the assumption that $\rho_n$ is a totally elliptic morphism. Hence $\mathrm{TE}(S,G)/G$ is finite.\end{proof}

\begin{proof}[Second proof of Theorem \ref{coro_wellknown}]
If the orbit of $[\rho]$ is infinite, then there exists a sequence $(\sigma_n)_{n\in\mathbb{N}}$ of modular automorphisms of $\pi_1(S)$ such that the morphisms $\rho_n=\rho\circ \sigma_n$ are pairwise non-conjugate. But the homomorphisms $\rho_n$ belong to $\mathrm{TE}(\pi_1(S),G)$ since $\sigma(\mathcal{C})=\mathcal{C}$ for every $\sigma\in\mathrm{Mod}(S)$, which contradicts Theorem \ref{pinching}.\end{proof}

It remains to prove Lemma \ref{découpage0}. We will prove the result by induction on the complexity $C(S_{g,n})=3g+n$, with the following base cases (corresponding to $C(S)=4$):
\begin{itemize}
\item $g=1$ and $n=1$ (see Lemma \ref{découpage3}),
\item $g=0$ and $n=4$ (see Lemma \ref{découpage4}). 
\end{itemize}

Let us assume that the base cases were already proved, and let us prove that there exists a simple closed curve $c$ on $S$ that acts loxodromically on $T$ (for the moment, if $g\geqslant 1$, we are not concerned with finding a \emph{non-separating} simple closed curve; we will prove the existence of such a curve later). Suppose that $C(S)\geqslant 5$. In particular, $S$ is not a torus with $n=1$, therefore there exists a separating simple closed curve $c$ on $S$. If $c$ acts loxodromically on the tree $T$, we are done. So, let us suppose that $c$ is elliptic and write $\pi_1(S)=\pi_1(S_1)\ast_{\langle c\rangle} \pi_1(S_2)$. 

\emph{First case:} if both $\pi_1(S_1)$ and $\pi_1(S_2)$ are elliptic, let $s_1,\ldots,s_{\ell}$ denote a generating set of $\pi_1(S_1)$ and let $s_{\ell+1},\ldots,s_n$ denote a generating set of $\pi_1(S_2)$ such that $s_is_j$ is a simple closed curve for every $i\leqslant \ell$ and $j>\ell$ (it is not difficult to see that such generating sets exist). By Serre's lemma \ref{serre}, since $\pi_1(S)$ acts non-trivially on $T$, there exist two integers $i\leqslant \ell$ and $j>\ell$ such that $s_is_j$ is loxodromic, and we are done.

\emph{Second case:} suppose that $\pi_1(S_1)$ or $\pi_1(S_2)$, say $\pi_1(S_1)$, is not elliptic in $T$. If $S_1$ is not a sphere with three boundary components, we conclude by induction (because one can see that $c(S_1)=c(S)-(c(S_2)-2)$ and $c(S_2)\geqslant 3$, so $c(S_1)<c(S)$). If $S_1$ is a sphere with three boundary components, then $S_2$ is not a sphere with three boundary components (since $C(S)\geqslant 5$) and thus one can find a subsurface $S'_1\subset S$ that contains the surface $S_1$ and such that $c(S'_1)<c(S)$, and we conclude by induction ($S'_1$ can be obtained by cutting a handle if $g\geqslant 1$, so that $c(S'_1)=3(g-1)+n+2=c(S)-1<c(S)$ or by removing a (generalised) pair of pants if $g=0$, so that $c(S'_1)=c(S)-2<c(S)$, where by a generalised pair of pants we mean a sphere with three boundary components).

Finally, once we have found a simple closed curve $c$ acting loxodromically on $T$, it is not difficult to find such a curve that is non-separating when $g\geqslant 1$. Indeed, if $c$ is non-separating, there is noting to do, and if $c$ is separating we can simply conclude by induction.

Finally, we prove the two base cases.

\begin{lemme}\label{découpage3}
If $g=1$ and $n=1$, then there exists an essential non-separating simple closed curve $c$ on $S$ such that $c$ acts hyperbolically on $T$.
\end{lemme}

\begin{proof}Write $\pi_1(S)=\langle \alpha,\beta, b \ \vert \ [\alpha,\beta]=b\rangle$ where $\alpha,\beta$ are non-separating simple closed curves. If $\alpha$ or $\beta$ is loxodromic in $T$, we are done. If they are both elliptic then $\alpha\beta$ is loxodromic (otherwise $\pi_1(S)$ would be elliptic by Serre's lemma). Hence, we can take $c\in\lbrace \alpha,\beta,\alpha\beta\rbrace$.\end{proof}

\begin{lemme}\label{découpage4}
If $g=0$ and $n=4$, then there exists an essential simple closed curve $\gamma$ on $S$ such that $\gamma$ acts hyperbolically on $T$.\end{lemme}

\begin{figure}[H]\centering\includegraphics[scale=1]{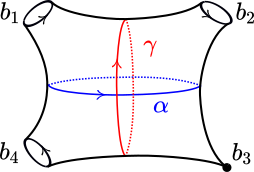}\caption{$b_1,b_2,b_3,b_4$ et $\alpha,\gamma$.}\label{cas_du_coussin}\end{figure}

\begin{proof}
The surface fundamental group of $S$ admits the following presentation: \[\langle b_1,b_2,b_3,b_4 \ \vert \ b_1b_2b_3b_4=1\rangle.\] We define the essential simple closed curves $\alpha=b_1b_2$, $\beta=b_1b_3$, $\gamma=b_4b_1$ and $\delta=b_2b_4$. Note that if $b_1,b_2,b_3,b_4$ are elliptic in $T$ then $\alpha$ or $\beta$ or $\gamma$ or $\delta$ is loxodromic by Serre's lemma, so let us suppose that at least one of the $b_i$ is loxodromic. We may suppose without loss of generality that $b_1$ is loxodromic in $T$. We distinguish different cases depending on whether $b_2,b_3,b_4$ are loxodromic or elliptic in $T$. There are exactly four cases that we need to consider (possibly after conjugating and renaming the generators $b_2,b_3,b_4$).

\medskip

\textbf{Case 1:} suppose that $b_2,b_3,b_4$ are elliptic in $T$. If $\alpha$ is elliptic then $\langle \alpha,b_3,b_4\rangle$ is elliptic in $T$ by Lemma \ref{axe1} (because $\alpha^{-1}=b_3b_4$, and $b_3,b_4$ are elliptic in $T$). But $b_1=\alpha b_2^{-1}$, so $\alpha$ fixes a unique point $x\in\mathrm{Axis}(b_1)$ and $b_2$ fixes a unique point $y\in\mathrm{Axis}(b_1)$, with $x\neq y$. Similarly, if $\gamma$ is elliptic then $\langle \gamma,b_2,b_3\rangle$ is elliptic, and $\gamma$ fixes a unique point $x'\in\mathrm{Axis}(b_1)$ and $b_4$ fixes a unique point $y'\in\mathrm{Axis}(b_1)$, with $x'\neq y'$. Since $\langle \alpha,b_3,b_4\rangle$ and $\langle \gamma,b_2,b_3\rangle$ are elliptic, we have $x=y'$ and $x'=y$. Then, note that $b_3$ fixes the path $[x,y]$ pointwise. If $\beta$ is elliptic (where $\beta=b_1b_3$) then $b_3$ fixes a unique point of $\mathrm{Axis}(b_1)$, which contradicts the fact that $x\neq y$. Conclusion: at least one of the elements $\alpha,\beta,\gamma$ is hyperbolic in $T$.

\smallskip

\textbf{Case 2:} suppose that $b_2$ is hyperbolic and that $b_3$ and $b_4$ are elliptic in $T$. First, suppose that $b_1$ and $b_2$ don't have the same axis. Suppose that $\alpha$ and $\gamma$ are elliptic. We will prove that $\gamma^{-1} b_3\gamma b_4$ is hyperbolic, i.e.\ that $\gamma^{-1} b_3\gamma$ and $b_4$ do not have a common fixed point. Note that $\gamma^{-1} b_3\gamma b_4$ is an essential simple closed curve as it is the image of $\alpha^{-1}=b_3b_4$ by the Dehn twist $\tau_{\gamma^{-1}}$ that is the identity on $\langle b_1,b_4\rangle$ and the conjugation by $\gamma^{-1}$ on $\langle b_2,b_3\rangle$.

By Lemma \ref{axe2}, $\alpha$ being elliptic, the axes of $b_1$ and $b_2$ intersect with opposite orientations along a path $[p, q]$ of length $\Delta \geqslant \min(\ell(b_1), \ell(b_2))$ (where $b_1$ and $b_2^{-1}$ translate $p$ towards $q$).

Since $\gamma$ is elliptic, $b_4$ fixes a unique point $x_1$ of $\mathrm{Axis}(b_1)$, and $\gamma$ fixes a unique point $y_1\neq x_1$ of $\mathrm{Axis}(b_1)$. Similarly, $b_3$ fixes a unique point $x_2$ of $\mathrm{Axis}(b_2)$, and $\gamma$ fixes a unique point $y_2\neq x_2$ of $\mathrm{Axis}(b_2)$. Note, in addition, that $\langle \alpha,b_3,b_4\rangle$ is elliptic, as $\alpha^{-1}=b_3b_4$ and $b_3,b_4,\alpha$ are elliptic.

In the first of the two cases of Lemma \ref{axe2}, $\ell(b_1)=\ell(b_2)$ and $\alpha$ fixes $q$; moreover, $\mathrm{Fix}(\alpha)\cap (\mathrm{Axis}(b_1)\cup \mathrm{Axis}(b_2))=[p',q]\subset \mathrm{Axis}(b_1)\cap \mathrm{Axis}(b_2)$ where $p'\in [p,q]$ and $d(p,p')=\ell(b_1)$. It follows that $\langle \alpha,b_3,b_4\rangle$ fixes the point $x_1$, which coincides with $x_2$ and belongs to the segment $[p',q]$. 

Note that the point $\gamma^{-1}(x_1)$ belongs to $[p,q]$: indeed, $\gamma^{-1}(x_1)=\gamma^{-1}b_4(x_1)=b_1^{-1}(x_1)$ (since $\gamma=b_4b_1$), and $b_1^{-1}$ translates the segment $[p',q]$, which contains $x_1$, to a segment $[p,q']$ for some point $q'\in [p,q]$. Moreover, observe that $\gamma^{-1}(x_1)$ is fixed by $\gamma^{-1} b_3\gamma$. Now, suppose towards a contradiction that $\gamma^{-1} b_3\gamma$ and $b_4$ have a common fixed point. Then they have a common fixed point in the segment $[\gamma^{-1}(x_1),x_1]$. But $x_1$ is the only point of the axis of $b_1$ fixed by $b_4$, hence $\gamma^{-1} b_3\gamma$ and $b_4$ fix $x_1$. Therefore $b_3$ fixes $\gamma(x_1)$, so $b_3\gamma(x_1)=\gamma(x_1)$, but $b_3\gamma=b_2^{-1}$, and thus $b_2^{-1}(x_1)=\gamma(x_1)$, which shows that $\gamma(x_1)$ belongs to the axis of $b_2$. It follows from the uniqueness of the point of the axis of $b_2$ fixed by $b_3$ that $\gamma(x_1)=x_1$ and that $b_3\gamma(x_1)=b_2^{-1}(x_1)=x_1$, which is a contradiction. Therefore $\tau_{\gamma^{-1}}(\alpha^{-1})$ is hyperbolic.

If the first of the two cases of Lemma \ref{axe2} does not hold, then we may suppose that $\ell(b_1) < \ell(b_2)$ (after interchanging the roles of $b_1$ and $b_2$, if necessary), and that $\alpha$ fixes a unique vertex $x\neq q$ on the axis of $b_2$. But $\langle \alpha,b_3,b_4\rangle$ is elliptic, $b_4$ fixes a unique point of $\mathrm{Axis}(b_1)$ and $b_3$ fixes a unique point of $\mathrm{Axis}(b_2)$: this is a contradiction.

Last, suppose that $b_1$ and $b_2$ have the same axis. If $\alpha$ and $\gamma$ are elliptic, then we can prove that $\tau_{\gamma^{-1}}(\alpha^{-1})$ is hyperbolic exactly in the same manner as above. 

\smallskip

\textbf{Case 3:} we suppose that $b_2$ and $b_3$ are hyperbolic in $T$, and that $b_4$ is elliptic in $T$. Recall that $\alpha=b_1b_2$, $\beta=b_1b_3$, $\gamma=b_4b_1$ and $\delta=b_2b_4$. Suppose that $\alpha,\beta,\gamma,\delta$ are all elliptic in $T$, and let us prove that $\alpha b_4\alpha^{-1}b_1$ cannot be elliptic. Note that $\alpha b_4\alpha^{-1}b_1$ is an essential simple closed curve as it is the image of $\gamma$ by the Dehn twist $\tau_{\alpha}$ that is the identity on 
$\langle b_1,b_2\rangle$ and the conjugation by $\alpha$ on $\langle b_3,b_4\rangle$.

By Lemma \ref{axe2}, the element $\alpha=b_1b_2$ being elliptic, the axes of $b_1$ and $b_2$ intersect with opposite orientations along a path $[p, q]$ of length $\Delta \geqslant \min(b_1, b_2)$ (where
$b_1$ and $b_2^{-1}$ translate $p$ towards $q$). Similarly, the axes of $b_1$ and $b_3$ intersect with opposite orientations (because $b_1b_3$ is elliptic), and the axes of $b_2$ and $b_3$ also intersect with opposite orientations (because $b_2b_3$ is elliptic, as $\gamma^{-1}=b_2b_3$). Therefore, note that the axes of $b_1,b_2$ and $b_3$ must be pairwise distinct. Hence, we are in the situation illustrated on Figure \ref{3axes} below. Note in particular that the intersection of the axes of $b_1$, $b_2$ and $b_3$ is the point $q$.

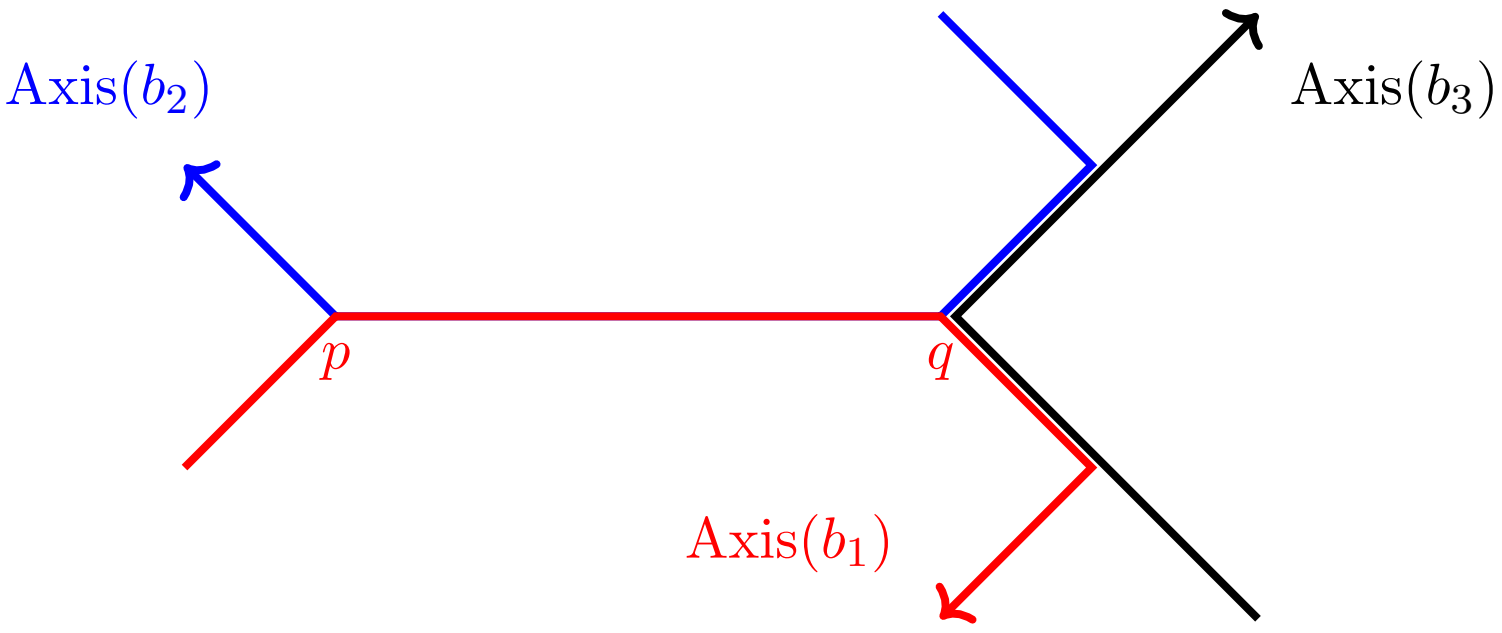
\begin{figure}[h!]
  \centering
    \begin{tikzpicture}
\draw[blue,<-, line width=1.5pt] (-4,1)--(-3,0) -- (1,0) -- (2,1) -- (1,2);
\draw[red,->,line width=1.5pt] (-4,-1)--(-3,0) -- (1,0) -- (2,-1) -- (1,-2);
\draw[black,->,line width=1.5pt] (3.1,-2)-- (1.1,0) -- (3.1,2);
\node[text=red] at (-3,-0.3) {$p$};
\node[text=red] at (1,-0.3) {$q$};
\node[text=blue] at (-4.5,1.5) {$\mathrm{Axis}(b_2)$};
\node[text=red] at (0,-1.5) {$\mathrm{Axis}(b_1)$};
\node[text=black] at (4,1.5) {$\mathrm{Axis}(b_3)$};
\end{tikzpicture}
  \caption{The axes of $b_1$, $b_2$ and $b_3$ intersect at $q$.}
  \label{3axes}
\end{figure}

Moreover, since $\alpha$ is elliptic, $b_4$ fixes a unique point of the axis of $b_3$ by Lemma \ref{axe1} (because $b_4\alpha=b_3^{-1}$). Note also that $b_4$ fixes a unique point of the axis of $b_1$ and a unique point of the axis of $b_2$. Therefore, $b_4$ fixes the intersection of the axes of $b_1$, $b_2$ and $b_3$, that is $q$. It follows that $\alpha$ cannot fix $q$, as $b_4\alpha)$ is hyperbolic. Hence, the first case of Lemma \ref{axe2} does not hold, and thus we may suppose that $\ell(b_1) < \ell(b_2)$ (after interchanging the roles of $b_1$ and $b_2$, if necessary), and that $\alpha$ fixes a unique vertex $x\neq q$ on the axis of $b_2$. 

We are ready to prove that $\alpha b_4\alpha^{-1}$ does not fix a point of the axis of $b_1$, and therefore that $\alpha b_4\alpha^{-1}b_1$ is hyperbolic by Lemma \ref{axe1}, i.e.\ that $\tau_{\alpha}(\gamma)$ is hyperbolic. So let us suppose, towards a contradiction, that $\alpha b_4\alpha^{-1}$ fixes a point $z$ on the axis of $b_1$. 

Recall that $b_4$ fixes $q$, thus $\alpha b_4\alpha^{-1}$ fixes $\alpha(q)$. Therefore $\alpha b_4\alpha^{-1}$ fixes the segment $[z,\alpha(q)]$. One easily sees that this segment is the concatenation of the segments $[z,q]$, $[q,x]$ and $[x,\alpha(q)]$ (because $d(x,q)=d(x,\alpha(q))$ and $\alpha(q)\neq q$). In particular, the segment $[z,\alpha(q)]$ contains the point $q$, and thus $q$ is fixed by $\alpha b_4\alpha^{-1}$, and $\alpha^{-1}(q)$ is fixed by $b_4$. But $\alpha^{-1}(q)$ belongs to the axis of $b_3$ (as $q$ belongs to the axis of $b_3$ and $b_3(q)=\alpha^{-1}b_4^{-1}(q)=\alpha^{-1}(q)$), and $b_4$ fixes a unique point of the axis of $b_3$, therefore $\alpha^{-1}(q)=q$, which contradicts the fact that the point $x$, which is distinct from $q$, is the unique point of the axis of $b_2$ fixed by $\alpha$.

Conclusion: at least one of the elements $\alpha,\beta,\gamma,\delta,\tau_{\alpha}(\gamma)$ is hyperbolic in $T$.

\smallskip

\textbf{Case 4:} suppose that $b_2,b_3,b_4$ are hyperbolic in $T$. Suppose that $\alpha$, $\beta$, $\gamma$, $\delta$ are all elliptic in $T$. Then by Lemma \ref{axe2}, for every $i,j\in\lbrace 1,2,3,4\rbrace$, with $i\neq j$, the axes of $b_i$ and $b_j$ intersect with opposite orientations. We easily see on a picture that this is not possible. Conclusion: at least one of the elements $\alpha,\beta,\gamma,\delta$ is hyperbolic in $T$.\end{proof}

\section{Totally elliptic homomorphisms are strongly totally elliptic}\label{TEFTE}

\begin{te}\label{TE_implique_FTE}
Let $G$ be a hyperbolic group and let $\rho: \pi_1(S_{g,n})\rightarrow G$ be a homomorphism. If $\rho$ is totally elliptic, then it is strongly totally elliptic.\end{te}

\begin{proof}
The theorem is a consequence of Lemma \ref{lemmeD2} (when $g\geqslant 1$) and Corollary \ref{lemmeD3} (when $g=0$), which will be proved below.
\end{proof}

Note that we obtain, as a corollary, a new proof of Theorem \ref{pinching} according to which the set $\mathrm{TE}(S,G)/G$ is finite.

\begin{proof}[Second proof of Theorem \ref{pinching}]
By Theorem \ref{TE_implique_FTE}, every totally elliptic homomorphism is strongly totally elliptic, so maps the boundary elements of $\pi_1(S)$ to elements of finite order in $G$. Hence, the proof of Theorem \ref{coro_wellknown} shows that $\vert \mathrm{TE}(Q,G)/G\vert\leqslant C^{2g}$ if $n=0$ and $\vert \mathrm{TE}(Q,G)/G\vert\leqslant C^{2g+n-1}$ if $n\geqslant 1$, with $C=\vert B_R\vert$.
\end{proof}

\subsection{Genus at least one}

\begin{lemme}\label{lemmeD1}
Let $G$ be a hyperbolic group and let $\rho: \pi_1(S_{g,n})\rightarrow D_{\infty}$ be a homomorphism. If $\rho$ is totally elliptic then $\mathrm{Im}(\rho)$ is finite. 
\end{lemme}

\begin{proof}
The group $D_{\infty}$ acts naturally on a line $L$. By Lemma \ref{découpage0}, $\mathrm{Im}(\rho)$ is elliptic in $L$, therefore, it is of order at most 2.
\end{proof}

\begin{lemme}\label{lemmeD2}
Let $G$ be a hyperbolic group and let $\rho: \pi_1(S_{g,n})\rightarrow G$ be a homomorphism, with $g\geqslant 1$. If $\rho$ is totally elliptic, then it is strongly totally elliptic.\end{lemme}

\begin{proof}
Let $\rho: \pi_1(S_{g,n})\rightarrow G$ be a totally elliptic homomorphism. The result is obvious if $\mathrm{Im}(\rho)$ is finite, so let us assume that $\mathrm{Im}(\rho)$ is infinite. From Lemma \ref{lemmeD1}, it follows that $\mathrm{Im}(\rho)$ is not finite-by-$D_{\infty}$. Fix the standard presentation for $\pi_1(S_{g,k})$ (we will use it for $k\in\lbrace n,n+1\rbrace$): \[\langle a_1,b_1,\ldots,a_g,b_g,c_1,\ldots,c_k \ \vert \ [a_1,b_1]\cdots [a_g,b_g]c_1\cdots c_k=1\rangle.\]
By Theorem \ref{coro_wellknown}, since $\rho$ is totally elliptic, $\rho$ is $\mathrm{Mod}$-finite. Let $\varphi:\pi_1(S_{g,n+1})\rightarrow\pi_1(S_{g,n})$ be the epimorphism obtained by killing $c_{n+1}$. By Lemma \ref{pullback}, $\rho\circ \varphi : \pi_1(S_{g,n+1})\rightarrow G$ is $\mathrm{Mod}$-finite. Since $g\geqslant 1$ and since the image of $\rho\circ \varphi$ is not finite-by-$D_{\infty}$, Theorem \ref{te1} tells us that $\rho\circ \varphi$ is totally elliptic. Finally, note that for $1\leqslant i\leqslant n$, the product $c_ic_{n+1}$ is still a simple closed curve, and it is not parallel to a boundary component, so $\rho\circ \varphi(c_ic_{n+1})=\rho(\varphi(c_i))$ has finite order. Therefore, $\rho$ is strongly totally elliptic.\end{proof}

\subsection{Genus zero}\label{final}

It remains to deal with surfaces of genus $0$. This case is more delicate because we cannot use Section \ref{3}, which is only valid for surfaces of genus at least one. Recall that a simple closed curve is said to be essential if it is neither null-homotopic nor peripheral.

\begin{lemme}\label{lantern}
Let $G$ be a hyperbolic group. Let $\rho:\pi_1(S_{0,4})\rightarrow G$ be a $\mathrm{Mod}$-finite homomorphism. Fix the standard presentation $\langle c_1,c_2,c_3,c_4 \ \vert \ c_4c_3c_2c_1=1\rangle$ for $\pi_1(S_{0,4})$. Suppose that there exists $1\leqslant i\leqslant 4$ such that $\rho(c_i)$ has infinite order. Then there is an essential simple closed curve $c$ such that $\rho(c)$ has infinite order and is commensurable with $\rho(c_i)$, meaning that $M(\rho(c))$ is conjugate to $M(\rho(c_i))$. 
\end{lemme}

Before proving the lemma, we deduce the following corollary.

\begin{co}\label{lemmeD3}
Let $G$ be a hyperbolic group. Let $\rho:\pi_1(S_{0,n})\rightarrow G$ be a homomorphism. If $\rho$ is totally elliptic then $\rho$ is strongly totally elliptic.
\end{co}

\begin{proof}
Fix the standard presentation $\pi_1(S_{0,n})=\langle c_1,c_2,c_3,c_4 \ \vert \ c_1\cdots c_n=1\rangle$. Define $H=\pi_1(S_{0,n})$, $c'_4=c_4\cdots c_n$ and $K=\langle c_1,c_2,c_3,c'_4 \ \vert \ c_1c_2c_3c'_4=1\rangle$. Note that $\rho_{\vert K}$ is totally elliptic since every essential simple closed curve in $K$ is an essential simple closed curve in $H$. It follows that $\rho_{\vert K}$ is $\mathrm{Mod}$-finite (see Section \ref{1}). Therefore, by Lemma \ref{lantern}, $\rho(c_1),\rho(c_2),\rho(c_3)$ are of finite order. Since the $c_i$ play symmetrical roles in $H$, we deduce that $\rho(c_i)$ has finite order for every $1\leqslant i\leqslant n$.\end{proof}

\begin{lemme}
Identify the sphere with $\mathbb{R}^2\cup\lbrace\infty\rbrace$. Let $p_0,p_1,p_2,p_3$ be the vertices of a strictly convex quadrilateral, labelled in clockwise order, and put $p_4=\infty$. For each non-empty $A\subset \lbrace 0,1,2,3\rbrace$, let $D_A\subset \mathbb{R}^2$ be a sufficiently small convex neighbourhood of the convex hull of $\lbrace p_i \ \vert \ i\in A\rbrace$. Choose these neighbourhoods so that $\overline{D_B}\subset D_A$ if $B\subsetneq A$, and neighbourhoods of disjoint convex hulls are disjoint. Define $T_A$ as the positive Dehn twist about the boundary of $D_A$ (clockwise order), and define $\tau_{ij}=T_{\lbrace i,j\rbrace}$ for $0\leqslant i< j\leqslant 3$, and $\tau_{i4}=T_{{\lbrace 0,1,2,3\rbrace}\setminus \lbrace i\rbrace}$ for $0\leqslant i\leqslant 3$. The following three lantern relations hold (where we compose our twists from right to left):
\begin{enumerate}
    \item $\tau_{01}=\tau_{23}\tau_{24}\tau_{34}$,
    \item $\tau_{23}=\tau_{01}\tau_{04}\tau_{14}$,
    \item $\tau_{04}=\tau_{23}\tau_{13}\tau_{12}$.
\end{enumerate}
In each of the three lantern identities, the twist on the left commutes with every factor on the right. Moreover, $[\tau_{23},\tau_{14}]
=[\tau_{24},\tau_{13}]
=[\tau_{34},\tau_{12}]=1$.
\end{lemme}

\begin{proof}Suppose that $A,B,C$ are non-empty, pairwise disjoint, and that the elements of $A$, then those of $B$, then those of $C$, form consecutive blocks in the clockwise cyclic order. The lantern relation of \cite{Mar} gives $T_A T_B T_CT_{A\cup B\cup C}= T_{B\cup C}T_{A\cup C}T_{A\cup B}$. Note that $T_{\lbrace i\rbrace}$ is trivial for $0\leqslant i\leqslant 3$, and that $T_{\lbrace 0,1,2,3\rbrace}$ is trivial. We obtain the relations as follows:
\begin{enumerate}
    \item take $A=\lbrace 0,1\rbrace$, $B=\lbrace 2\rbrace$, $C=\lbrace 3\rbrace$;
    \item take $A=\lbrace 0\rbrace$, $B=\lbrace 1\rbrace$, $C=\lbrace 2,3\rbrace$, which gives $\tau_{23}=\tau_{04}\tau_{14}\tau_{01}$, then conjugate by $\tau_{01}$, which commutes with $\tau_{23}$;
    \item take $A=\lbrace 1\rbrace$, $B=\lbrace 2\rbrace$, $C=\lbrace 3\rbrace$.
\end{enumerate}
\end{proof}

Recall that if $g$ is an element of infinite order in a hyperbolic group $G$, we denote by $M(g)$ the maximal virtually cyclic subgroup of $G$ containing $g$. This group coincides with the global stabiliser of the pair of points $\mathcal{P}$ in the boundary at infinity of $G$. We denote by $M_0(g)$ the pointwise stabiliser of $\mathcal{P}$. Note that $M_0(g)$ is of index at most 2 in $M(g)$ (depending on whether there exists an element in $G$ swapping the two points of $\mathcal{P}$), and that $M_0(g)$ is always finite-by-$\mathbb{Z}$ (whereas, if there is an element swapping the elements of $\mathcal{P}$, $M(g)$ is finite-by-$D_{\infty}$).

Before proving Lemma \ref{lantern}, we prove a particular case of this lemma.

\begin{lemme}\label{lantern0}
Let $G$ be a hyperbolic group. Let $\rho:\pi_1(S_{0,4})\rightarrow G$ be a homomorphism. Suppose that $[\rho]$ is fixed under the action of $\mathrm{Mod}(S_{0,4})$. Fix the standard presentation $\langle c_1,c_2,c_3,c_4 \ \vert \ c_4c_3c_2c_1=1\rangle$ for $\pi_1(S_{0,4})$. Suppose that there exists $1\leqslant i\leqslant 4$ such that $\rho(c_i)$ has infinite order. Then there is an essential simple closed curve $c$ such that $\rho(c)$ has infinite order and is commensurable with $\rho(c_i)$, meaning that $M(\rho(c))$ is conjugate to $M(\rho(c_i))$. 
\end{lemme}

\begin{proof}We may assume that $\rho(c_1)$ is of infinite order. Suppose towards a contradiction that there does not exist any essential simple closed curve $c$ such that $\rho(c)$ is of infinite order and commensurable to $\rho(c_1)$.

By assumption, $[\rho]$ is fixed under the action of $\mathrm{Mod}(S_{0,4})$, so it is still fixed under the action of $\mathrm{Mod}(S_{0,4},x)$. We could define $\Psi:\mathrm{Mod}(S_{0,4},x)\rightarrow N_G(\mathrm{Im}(\rho))/C_G(\mathrm{Im}(\rho))$ as in the proof of Theorem \ref{ingenusgeq3}. Here, however, it is more convenient to construct an extension $\Psi:\mathrm{Mod}(S_{0,4},x)\rightarrow G$ of $\rho$ directly. Since $\mathrm{Mod}(S_{0,4})$ is isomorphic to $F_2$, the Birman exact sequence provides a short exact sequence\[1\rightarrow \pi_1(S_{0,4},x)\overset{\mathrm{Push}}{\longrightarrow} \mathrm{Mod}(S_{0,4},x)\rightarrow F_2\rightarrow 1.\]Note that the sequence splits since $F_2$ is a free group. Let $f_1,f_2$ be a free generating set of $F_2$. Let $\gamma_1,\gamma_2$ be preimages of $f_1,f_2$ in $\mathrm{Mod}(S_{0,4},x)$. This defines a section $s: F_2\rightarrow \mathrm{Mod}(S_{0,4},x)$. Since $\gamma_i$ fixes $[\rho]$, there exists $g_i\in G$ such that $\rho\circ \gamma_i=\mathrm{ad}(g_i)\circ \rho$. The map $f_i\mapsto g_i$ extends to a homomorphism $\theta : F_2\rightarrow G$ since $F_2$ is free. For every $f\in F_2$, we have $\rho\circ s(f)=\mathrm{ad}(\theta(f))\circ \rho$. Finally, observe that every element $\gamma\in \mathrm{Mod}(S_{0,4},x)$ can be written in a unique way as $\gamma=\mathrm{Push(\alpha)}s(f)$ with $\alpha\in \pi_1(S_{0,4},x)$ and $f\in F_2$, and define $\Psi(\gamma)=\rho(\alpha)\theta(f)$. We easily check that this is a well-defined homomorphism, and by definition we have $\Psi\circ \mathrm{Push}=\rho$.

We take for $p_0$ the basepoint $x$ and for $p_i$ the puncture associated with $c_i$, and we keep the same notation as in the previous lemma. Moreover, we fix the orientation on $c_1,c_2,c_3$ so that pushing $p_0$ along $p_i$ gives the positive twist $\tau_{0i}$. We obtain $\mathrm{Push}(c_i)=\tau_{0i}$. 

Define $a=\Psi(\tau_{23})$, $b=\Psi(\tau_{24})$, $c=\Psi(\tau_{34})$, $a'=\Psi(\tau_{14})$, $b'=\Psi(\tau_{13})$, $c'=\Psi(\tau_{12})$ and $g=\rho(c_1)=\Psi(\tau_{01})$, $g'=\rho(c_4)=\Psi(\tau_{04})$. Applying $\Psi$ to the lantern relations from the previous lemma, we obtain the following three equalities:

\begin{enumerate}
    \item $g=abc$,
    \item $a=gg'a'$,
    \item $g'=ab'c'$.
\end{enumerate}

By assumption, $g=\rho(c_1)$ has infinite order. Consider the simple closed curve $\alpha=c_2c_1$, $\beta=c_3c_1$ and $\gamma=(c_3c_2)^{-1}$. We will prove that one of the elements $\rho(\alpha),\rho(\beta),\rho(\gamma)$ is commensurable with $g$. Suppose towards a contradiction that this is not the case. Define $M=M_0(g)$. This group being finite-by-$\mathbb{Z}$, there exists a homomorphism $\chi:M\rightarrow\mathbb{Z}$ with $\chi(g)\neq 0$. 

Note that the lantern relation gives $T_{012}=T_{12}T_{02}T_{01}$, $T_{013}=T_{13}T_{03}T_{01}$ and $T_{023}=T_{23}T_{03}T_{02}$, i.e.\ $\tau_{34}=\tau_{12}\mathrm{Push}(c_2c_1)$, $\tau_{24}=\tau_{13}\mathrm{Push}(c_3c_1)$ and $\tau_{14}=\tau_{23}\mathrm{Push}(c_3c_2)$. We obtain $\mathrm{Push}(\alpha)=\tau_{12}^{-1}\tau_{34}$, $\mathrm{Push}(\beta)=\tau_{13}^{-1}\tau_{24}$ and $\mathrm{Push}(\gamma)=\tau_{23}^{-1}\tau_{14}$. Therefore, we have:

\begin{enumerate}
    \item $\rho(\alpha)=\Psi(\mathrm{Push}(\alpha))=c'^{-1}c$,
    \item $\rho(\beta)=\Psi(\mathrm{Push}(\beta))=b'^{-1}b$,
    \item $\rho(\gamma)=\Psi(\mathrm{Push}(\gamma))=a'^{-1}a$.
\end{enumerate}

Observe that $a,b,c$ commute with $g$, so they belong to $M$ and thus $\chi(g)=\chi(a)+\chi(b)+\chi(c)$. At least one of the numbers $\chi(a),\chi(b),\chi(c)$ is nonzero. After renumbering the boundary components, we can assume without loss of generality that $\chi(a)\neq 0$. 

As observed above, $\rho(\gamma)=a'^{-1}a$. Note that $a'$ commutes with $a$, so $a'$ belongs to $M_0(a)=M$, thus $a'a^{-1}$ belongs to $M$. Since every element of $M$ of infinite order is commensurable with $g$, and since $\rho(\gamma)=a'^{-1}a$ is not commensurable with $g$ by assumption, $a'^{-1}a$ must be of finite order, so $\chi(a'^{-1}a)=0$ and $\chi(a')=\chi(a)$. 

The second lantern relation gives $a=gg'a'$, and $a,a',g$ belong to $M$, so $g'$ belongs to $M$. The relation implies $\chi(a)=\chi(g)+\chi(g')+\chi(a')$, so $\chi(g)=-\chi(g')$. In particular, $g'$ has infinite order. 

Now, note that $b',c'$ commute with $g'$, hence belong to $M_0(g')=M$. Recall that $\rho(\beta)=b'^{-1}b$ and $\rho(\alpha)=c'^{-1}c$. Therefore $b'^{-1}b$ and $c'^{-1}c$ are not commensurable to $g$, so $\chi(b'^{-1}b)=0$ and $\chi(c'^{-1}c)=0$, i.e.\ $\chi(b)=\chi(b')$ and $\chi(c)=\chi(c')$.

Finally, note that $a,b',c'$ centralise $g'$, so the third equality gives \[\chi(g')=\chi(a)+\chi(b')+\chi(c')=\chi(a)+\chi(b)+\chi(c)=\chi(g),\] which contradicts the fact that $\chi(g')=-\chi(g)$ and $\chi(g)\neq 0$.\end{proof}

Finally, we prove Lemma \ref{lantern}. The strategy is essentially the same as in the proof of Lemma \ref{lantern0}, but we must deal with some additional technical difficulties.

\begin{proof}[Proof of Lemma \ref{lantern}]
We may assume that $\rho(c_1)$ is of infinite order. Suppose towards a contradiction that there does not exist any essential simple closed curve $c$ such that $\rho(c)$ is of infinite order and commensurable to $\rho(c_1)$. By assumption, the orbit of $[\rho]$ under the action of $\mathrm{Mod}(S_{0,4})$ is finite. Note that the orbit is still finite under the action of $\mathrm{Mod}(S_{0,4},x)$. Let $\Gamma$ be the stabiliser of $[\rho]$ in $\mathrm{Mod}(S_{0,4},x)$. As in the proof of the previous lemma, we will construct an extension $\Psi:\Gamma\rightarrow G$ of $\rho$. Since $\Gamma$ is of finite index in $\mathrm{Mod}(S_{0,4},x)$ and since $\mathrm{Mod}(S_{0,4})$ is isomorphic to $F_2$, the Birman exact sequence provides a short exact sequence\[1\rightarrow \pi_1(S_{0,4},x)\overset{\mathrm{Push}}{\longrightarrow} \Gamma\rightarrow F_k\rightarrow 1\] for some integer $k$. Note that the sequence splits since $F_k$ is a free group. Let $f_1,\ldots,f_k$ be a free generating set of $F_k$. For each $1\leqslant i\leqslant k$, let $\gamma_i$ be a preimage of $f_i$ in $\Gamma$. This defines a section $s: F_k\rightarrow \Gamma$. Since $\gamma_i$ fixes $[\rho]$, there exists $g_i\in G$ such that $\rho\circ \gamma_i=\mathrm{ad}(g_i)\circ \rho$. The map $f_i\mapsto g_i$ extends to a homomorphism $\theta : F_k\rightarrow G$ since $F_k$ is free. For every $f\in F_k$, we have $\rho\circ s(f)=\mathrm{ad}(\theta(f))\circ \rho$. Finally, observe that every element $\gamma\in \Gamma$ can be written in a unique way as $\gamma=\mathrm{Push(\alpha)}s(f)$ with $\alpha\in \pi_1(S_{0,4},x)$ and $f\in F_k$, and define $\Psi(\gamma)=\rho(\alpha)\theta(f)$. We easily check that this is a well-defined homomorphism, and by definition we have $\Psi\circ \mathrm{Push}=\rho$.

Then, let $n$ be the index of $\Gamma$ in $\mathrm{Mod}(S_{0,4},x)$, consider the induced homomorphism $\bar{\Psi}:\mathrm{Mod}(S_{0,4},x)\rightarrow G^n\rtimes \mathfrak{S}_n$ and define $\bar{\rho}=\bar{\Psi}\circ \mathrm{Push}$ (see \ref{induced} for the definition of the induced homomorphism and the proof of Theorem \ref{ingenusgeq3} for a similar argument).

We will use the following notation: for $x\in G$ of infinite order, we denote by $\chi_x:C_G(x)\rightarrow \mathbb{R}$ a homomorphism such that $\chi_x(x)=1$, and for $t=((t_1,\ldots,t_1),\mathrm{id})\in G^n\rtimes S_n$ all of whose coordinates are equal and of infinite order in $G$, we define $\bar{\chi}_t:C_{G^n\rtimes S_n}(t)\rightarrow \mathbb{R}$ by \[\bar{\chi}_t(X)=\frac{1}{n!n}\sum_{i=1}^n\chi_{t_1}((X^{n!})_i)).\]

Take $X=((x_1,\ldots,x_n),\sigma)$ and $X'=((x'_1,\ldots,x'_n),\sigma')$, and note that
\begin{align*}
n\bar{\chi}_{t}(XX')&=n\bar{\chi}_{t}(((x_1x'_{\sigma(1)},\ldots,x_nx'_{\sigma(n)}),\sigma\sigma'))\\
&= \sum_{i=1}^n\chi_{t_1}(x_ix'_{\sigma(i)})\\
&=\sum_{i=1}^n(\chi_{t_1}(x_i)+\chi_{t_1}(x'_{\sigma(i)}))\\
&=\sum_{i=1}^n\chi_{t_1}(x_i)+\sum_{i=1}^n\chi_{t_1}(x'_{i})\\
&=n\bar{\chi}_{t}(X)+n\bar{\chi}_{t}(X').
\end{align*}

Hence, $\bar{\chi}_t$ is a well-defined homomorphism. Note also that $\bar{\chi}_t(t)=1$. 

Then, for $t=((t_1,\ldots,t_n),\mathrm{id})\in G^n\rtimes S_n$ all of whose coordinates are conjugate and of infinite order in $G$, we choose $s=((1,s_2,\ldots,s_n),\mathrm{id})\in G^n\rtimes S_n$ such that $sts^{-1}=((t_1,\ldots,t_1),\mathrm{id})$ and we define $\bar{\chi}_t=\bar{\chi}_{sts^{-1}}\circ \mathrm{ad}(s)$. 

Write $\mathrm{Mod}(S_{0,4},x)=\cup_{i=1}^n\Gamma\sigma_i$. The subgroup $N=\mathrm{Push}(\pi_1(S_{0,4}))$ is normal in $\mathrm{Mod}(S_{0,4},x)$. More precisely, for a curve $\delta\in\pi_1(S_{0,4})$, $\mathrm{Push}(\delta)=\mathrm{ad}(\delta)$. We have:
\begin{align*}
\bar{\rho}(\delta)&=\bar{\Psi}(\mathrm{Push}(\delta)) \\
&=((\Psi(\sigma_1\mathrm{Push}(\delta)\sigma_1^{-1}),\ldots,\Psi(\sigma_n\mathrm{Push}(\delta)\sigma_n^{-1})),\mathrm{id}) \\
&=((\rho(\sigma_1(\delta)),\ldots,\rho(\sigma_n(\delta))),\mathrm{id}).
\end{align*}

If, moreover, $\delta$ is one of the boundary curves of $\pi_1(S_{0,4})$, then $\sigma_i(\delta)$ is conjugate to $\delta$ for every $1\leqslant i\leqslant n$. 

As in the proof of the previous lemma, define $a=\bar{\Psi}(\tau_{23})$, $b=\bar{\Psi}(\tau_{24})$, $c=\bar{\Psi}(\tau_{34})$, $a'=\bar{\Psi}(\tau_{14})$, $b'=\bar{\Psi}(\tau_{13})$, $c'=\bar{\Psi}(\tau_{12})$ and $g=\bar{\rho}(c_1)=\bar{\Psi}(\tau_{01})$, $g'=\bar{\rho}(c_4)=\bar{\Psi}(\tau_{04})$. Again, the following relations hold:
\begin{enumerate}
    \item $g=abc$,
    \item $a=gg'a'$,
    \item $g'=ab'c'$.
\end{enumerate}
Write $g=((g_1,\ldots,g_n),\mathrm{id})$. The previous paragraph shows that $g_i$ is conjugate to $\rho(c_1)$ for every $1\leqslant i\leqslant n$. Moreover, by assumption, $\rho(c_1)$ is of infinite order. It follows that the homomorphism $\bar{\chi}_g$ is well-defined. Note that $a,b,c$ commute with $g$. Applying $\bar{\chi}_g$ to the first equality yields $1=\bar{\chi}_g(g)=\bar{\chi}_g(a)+\bar{\chi}_g(b)+\bar{\chi}_g(c)$. Without loss of generality, after renumbering the punctures if necessary, we can assume that $\bar{\chi}_g(a)\neq 0$. It follows that $a$ has infinite order. Therefore, writing $A=a^{n!}$, there exists an integer $1\leqslant i\leqslant n$ such that $A_i$ has infinite order. We may assume that $i=1$. 

Define $u=a'^{-1}a$. Note that $a$ and $a'$ commute, so $u^{n!}=a^{n!}(a'^{-1})^{n!}$, so $(u^{n!})_1$ belongs to $M_0(A_1)=M_0(g_1)$. Now, observe that $u=\bar{\rho}(\gamma)$, where $\gamma$ is an essential simple closed curve defined in the proof of Lemma \ref{lantern0}. In particular, $u$ has no component in $S_n$, so $(u^{n!})_1=(u_1)^{n!}$, and $u_1=\rho(\sigma_1(\gamma))$ is the image of an essential simple closed curve. Therefore, if $u_1$ is of infinite order, then $u_1=\rho(\sigma_1(\gamma))$ is commensurable with $g_1$, which contradicts our assumption. Hence $u_1$ has finite order. 

Since $a$ commutes with $g,g',u$, which have no component in $S_n$, $A_1$ commutes with $g_1,g'_1,u_1$. Since $g$ and $g'$ have no component in $S_n$, the equality $u=gg'$ gives $u_1=(gg')_1=g_1g'_1$. Applying $\chi_{A_1}$ to this equality yields $\chi_{A_i}(u_1)=0=\chi_{A_1}(g_1)+\chi_{A_1}(g'_1)$, thus $\chi_{A_1}(g'_1)=-\chi_{A_1}(g_1)\neq 0$, so $g'_1$ is of infinite order. 

Then, recall that for any $1\leqslant j\leqslant n$, $g'_j$ is conjugate to $g'_1$. Hence, the homomorphism $\bar{\chi}_{g'}$ is well-defined. We will prove that $\bar{\chi}_g(a)=-\bar{\chi}_{g'}(a)$, $\bar{\chi}_g(b)=-\bar{\chi}_{g'}(b')$ and $\bar{\chi}_g(c)=-\bar{\chi}_{g'}(c')$. We will obtain a contradiction as follows: \begin{align*}
1&=\bar{\chi}_g(g) \\
&=\bar{\chi}_{g}(a)+\bar{\chi}_g(b)+\bar{\chi}_g(c) \\
&=-(\bar{\chi}_{g'}(a)+\bar{\chi}_{g'}(b')+\bar{\chi}_{g'}(c')) \\
&=-\bar{\chi}_{g'}(g') \\
&=-1. 
\end{align*}

Recall that $a$ commutes with $g$ and $g'$. If $A_i$ is of finite order, then $\chi_{g_i}(A_i)=0$ and $\chi_{g'_i}(A_i)=0$. If $A_i$ is of infinite order then $u_i$ is of finite order (see above), and we have $\chi_{A_i}(u_i)=0=\chi_{A_i}(g_i)+\chi_{A_i}(g'_i)$, so $\chi_{A_i}(g_i)=-\chi_{A_i}(g'_i)$. Then, observe that there exist $p,q\in\mathbb{Z}^*$ such that $A_i^p=g_i^q$, so $\chi_{A_i}(g_i)=p/q$ and $\chi_{g_i}(A_i)=q/p$, thus $\chi_{A_i}(g_i)\chi_{g_i}(A_i)=1$. Similarly, $\chi_{A_i}(g'_i)\chi_{g'_i}(A_i)=1$. Therefore, $\chi_{g_i}(A_i)=-\chi_{g'_i}(A_i)$. It follows that $\bar{\chi}_g(a)=-\bar{\chi}_{g'}(a)$. 

Note that $b$ commutes with $g$ and that $b'$ commutes with $g'$. If $B_i=(b^{n!})_i$ and $B'_i=(b'^{n!})_i$ are of finite order, then $\chi_{g_i}(B_i)=0$ and $\chi_{g'_i}(B'_i)=0$. If $B_i$ or $B'_i$ is of infinite order, define $v=b'^{-1}b$ and note that $v_i$ is of finite order (again because $\rho(c_1)$ is not commensurable with the image of an essential simple closed curve), so $B_i$ and $B'_i$ have a common power. Indeed, since $[b,b']=1$ we have $v^{n!}=b^{n!}(b'^{-1})^{n!}$, and since $b^{n!}$ and $b'^{n!}$ have no component in $S_n$, we have $(v^{n!})_i=(b^{n!}b'^{-n!})_i=(b^{n!})_i(b'^{-n!})_i$; moreover, there exists $k\geqslant 1$ such that $v_i^k=1$, so $B_i^k=B_i'^k$. It follows that $M_0(g_i)=M_0(g'_i)$. As above, we also deduce that $u_i$ has finite order, so $\chi_{B_i^k}(g_i)=-\chi_{B_i^k}(g'_i)$. But $\chi_{g_i}(B_i^k)\chi_{B_i^k}(g_i)=1$ and $\chi_{B_i^k}(g'_i)\chi_{g'_i}(B_i^k)=1$, so $\chi_{g_i}(B_i^k)=-\chi_{g'_i}(B_i^k)=-\chi_{g'_i}(B_i'^k)$, therefore $\chi_{g_i}(B_i)=-\chi_{g'_i}(B_i')$. It follows that $\bar{\chi}_g(b)=-\bar{\chi}_{g'}(b')$, and similarly $\bar{\chi}_g(c)=-\bar{\chi}_{g'}(c')$, which concludes the proof.\end{proof}

\section{$\mathrm{Mod}$-finite homomorphisms have finite image in sufficiently large genus}

In this section, we prove Theorem \ref{uniform}. This theorem states that for a fixed hyperbolic group $G$, $\mathrm{Mod}$-finite homomorphisms $\rho: \pi_1(S_{g,n})\rightarrow G$ with infinite image do not exist in sufficiently large genus. More precisely, we can take $g_G=3C+2$ in Theorem \ref{uniform}, where $C$ denotes the cardinality of the ball $B_R$, which was defined in Lemma \ref{conjugate}.

\subsubsection{Fixed points under the action of the mapping class group}\label{image trivial}

First, we prove a particular case of Theorem \ref{uniform} for which the proof is much shorter and the conclusion is stronger, namely the image of the homomorphism is trivial (see Theorem \ref{fixed} below). We will need the following two lemmas. Recall that a curve is said to be essential if it is not parallel to a boundary component.

\begin{lemme}\label{abel}
Let $\pi_1(S)=\langle a_1,b_1,\ldots,a_g,b_g,c_1,\ldots,c_n \ \vert \ [a_1,b_1]\cdots [a_g,b_g]c_1\cdots c_n=1\rangle$ be a surface group. Let $f:\pi_1(S)\rightarrow \pi_1(S)^{\mathrm{ab}}$ be the abelianisation map. Note that $\pi_1(S)^{\mathrm{ab}}$ is isomorphic to $\mathbb{Z}^{2g+n-1}$, with basis $f(a_1),f(a_2),\ldots,f(a_g),f(b_g),f(c_2),\ldots,f(c_{n})$ if $n\geqslant 2$ and $f(a_1),f(a_2),\ldots,f(a_g),f(b_g)$ if $n\leqslant 1$. If a simple closed curve $c\in \pi_1(S)$ is separating, then $f(c)$ belongs to $\langle f(c_2)\ldots f(c_n)\rangle$ if $n\geqslant 2$ or is trivial if $n\leqslant 1$.
\end{lemme}

\begin{proof}
If $c$ separates $S$ into two surfaces $S_1$ and $S_2$, then the boundary curves of $S_1$ are $c$ and the boundary curves of $S$ that lie in $S_1$. The result follows immediately.
\end{proof}

\begin{lemme}\label{prelim}
Let $G$ be a hyperbolic group. Let $g_0$ denote the cardinality of the ball $B_R$ defined in Lemma \ref{conjugate}. If $g> g_0$ and $\rho : \pi_1(S_{g,n})\rightarrow G$ is a homomorphism whose conjugacy class has finite orbit under the action of $\mathrm{Mod}(S_{g,n})$, then $\rho$ kills an essential non-separating simple closed curve. 
\end{lemme}

\begin{proof}
Write $S$ for $S_{g,n}$. Fix the standard presentation for $\pi_1(S)$: \[\langle a_1,b_1,\ldots,a_g,b_g,c_1,\ldots,c_n \ \vert \ [a_1,b_1]\cdots [a_g,b_g]c_1\cdots c_n=1\rangle.\]

For $1\leqslant i\leqslant g$, define $d_i=a_1\cdots a_i$. Note that $d_i$ and $d_i^{-1}d_j=a_{i+1}a_{i+2}\cdots a_j$ for $i<j$ are simple closed curves (this can be seen by drawing a suitable picture). By Theorem \ref{te1}, $\rho(d_i)$ is of finite order and $\rho(d_i^{-1}d_j)$ is of finite order. By Lemma \ref{conjugate}, after conjugating $\rho$ if necessary, the set $\rho(\lbrace d_1,\ldots,d_g\rbrace)$ is contained in $B_R$. If $g>\vert B_R\vert$, there exist $1\leqslant i<j\leqslant g$ such that $\rho(d_i)=\rho(d_j)$. Hence, $\rho(d_i^{-1}d_j)=1$. Define $c=d_i^{-1}d_j$. Note that, by Lemma \ref{abel}, this curve is separating since its image by the abelianisation map $f:\pi_1(S)\rightarrow \pi_1(S)^{\mathrm{ab}}$ does not belong to the subgroup of $\pi_1(S)^{\mathrm{ab}}$ generated by the images of the boundary elements $c_1,\ldots,c_n$.\end{proof}

\begin{te}\label{fixed}Let $G$ be a hyperbolic group. Let $g_0$ denote the cardinality of the ball $B_R$ defined in Lemma \ref{conjugate}. If $g> g_0$ and $\rho : \pi_1(S_{g,n})\rightarrow G$ is a homomorphism whose conjugacy class is fixed under the action of $\mathrm{Mod}(S_{g,n})$, then $\mathrm{Im}(\rho)$ is trivial.\end{te}

\begin{proof}By Lemma \ref{prelim}, there exists an essential non-separating simple closed curve $c$ such that $\rho(c)=1$. Observe that $\lbrace a_1,b_1,\ldots,a_g,b_g,a_1c_1,\ldots,a_1c_n\rbrace$ is a generating set for $\pi_1(S)$ composed of non-separating simple closed curves (the fact that $a_1c_i$ is simple can be seen by drawing a picture, and the fact that it is non-separating follows from Lemma \ref{abel}). But $\mathrm{Mod}(S)$ acts transitively on the set of non-separating simple closed curves, so for every $x\in\lbrace a_1,b_1,\ldots,a_g,b_g,a_1c_1,\ldots,a_1c_n\rbrace$ there exists $\alpha\in\mathrm{Mod}(S)$ such that $\alpha(c)=x$. Finally, since $[\rho]$ is fixed by $\mathrm{Mod}(S)$, $\rho(\alpha(c))=\rho(x)$ is conjugate to $\rho(c)=1$, hence $\rho(x)=1$. Therefore, $\rho$ kills a generating set, so $\mathrm{Im}(\rho)$ is trivial.
\end{proof}

\subsubsection{The general case}

\begin{de}
Let $S$ be a surface. A \emph{handle} is a subsurface $S'\subset S$ that is homeomorphic to $S_{1,1}$.
\end{de}

The following lemma is well-known. 

\begin{lemme}\label{handle}
Let $S$ be a surface. Let $\alpha,\beta$ be two simple closed curves that intersect exactly once. Then there exists a closed neighborhoud of $\alpha\cup \beta$ that is a handle.
\end{lemme}

\begin{proof}
Take a closed small neighborhoud $N$ of $\alpha\cup \beta$. It is closed orientable surface with exactly one boundary component (draw a picture) that retracts onto $\alpha\cup \beta$, so $\pi_1(N)$ is a free group of rank 2, therefore $N$ is a handle by the classification of surfaces.
\end{proof}

Given $\rho\colon \pi_1(S)\to G$, we can always define a representation of a higher genus surface $S'$, by precomposing $\rho$ with a handle crushing map $\pi_1(S')\to \pi_1(S)$.

\begin{de}
A $h$-stabilisation  of $\rho\colon \pi_1(S)\to G$ is a representation $\rho'\colon \pi_1(S')\to G$, such that $S'$ can be decomposed as connected sum $S' = S\# S_h$ with $\rho' =\rho$ on $\pi_1(S)$ and $\rho'$ trivial on $\pi_1(S_h)$. A stabilisation of $\rho$ is a $h$-stabilisation of $\rho$ for some $h\geqslant 0$.
\end{de}

\begin{rque}
    Two $h$-stabilisations $\rho_1,\rho_2\colon \pi_1(S')\to G$ of $\rho$ are in the same orbit under the action of the mapping class group. In particular, a $h$-stabilisation of $\rho$ is $\mathrm{Mod}$-finite (or equivalently totally elliptic, by Theorem \ref{te1}, provided that the genus is a least two) if and only if all $h$-stabilisations are totally elliptic.
\end{rque}

Corollary \ref{corollaire conjugate} allows us to use an argument of Dunfield and Thurston (see \cite[Proposition 6.16]{DT}) to show that totally elliptic representations $\pi_1 (S_{g,n})\to G$ are stabilisations when $g$ is large enough.
\begin{lemme}\label{lem:stabilisation}
    Let $G$ be a hyperbolic group. Let $C$ denote the cardinality of the ball $B(R)$ from Corollary \ref{corollaire conjugate}. Define $g_0=C+1$. For every $g\geqslant g_0$ and $n\geqslant0$, every totally elliptic $\rho\colon \pi_1(S_{g, n})\to G$ is a $h$-stabilisation of some homomorphism $\pi_1(S_{g_0,n})\to G$, where $h = g - g_0$. 
\end{lemme}
The argument of \cite[Proposition 6.16]{DT} applies almost verbatim. We reproduce it here.
\begin{proof}
    Let $a_1, b_1, \ldots, a_{g}, b_{g}, \delta_1, \ldots, \delta_n$ be a standard generating set for $\pi_1(S_{g, n})$.
    Consider the curves $s_i = a_1 a_2\ldots a_i$ for $1\leqslant i\leqslant g$ and let $X = \{\rho(s_i)\mid 1\leqslant i\leqslant g\}$.
    Since the curves $s_i$ and $s_i^{-1}s_j$ are simple, their images by $\rho$ are of finite order, so $\mathrm{card}(X) < g_0$ by Corollary \ref{corollaire conjugate}. Thus there exists $i < j$ such that $s_i = s_j$.
    The non-separating simple closed curve $c = s_is_j^{-1}$ is in $\ker \rho$.
    Consider $c_1, \ldots, c_{\ell}$ a maximal family of disjoint non-separating simple closed curves in $\ker \rho$. After applying a mapping class, we may assume that they are $b_1, \ldots, b_{\ell}$.
    The set $X = \{\rho(s_i)\mid 1\leqslant i\leqslant g\}$ furnishes again a non-separating simple closed curve $c' = s_i^{-1}s_j$ in $\ker \rho$.
    By maximality of the $c_1, \ldots, c_{\ell}$, the curve $c'$ must intersect $b_m$ for some $1\leqslant m\leqslant \ell$. Moreover, by definition of $c'$, it intersects each $b_k$ at most once. Thus $c'$ intersects $b_m$ exactly once.
    Then $c'$ and $b_m$ form a handle (see Lemma \ref{handle}) on which $\rho$ is trivial.
    We conclude by induction.
\end{proof}

Stabilisation can be used to insert handles that serve as bridges, and remove self-intersections of closed curves.
\begin{lemme}\label{lem:bridges}
    Let $\rho\colon \pi_1(S)\to G$ and $\gamma\in \pi_1 S$.
    There exists a stabilisation $\rho'\colon \pi_1 (S')\to G$ of $\rho$ and $\gamma'\in\pi_1 (S')$ a simple closed curve such that $\rho(\gamma) = \rho'(\gamma')$.
\end{lemme}
\begin{proof}
     Represent $\gamma$ by a closed curve $c\subset S$. If $c$ is simple, take $S'=S$ and $\gamma'=\gamma$. Then, suppose that $c$ is not simple. Without loss of generality, we can suppose that it is in general position, meaning that there are disjoint discs $D_i$ containing each self-intersection of $c$ such that $c$ is, locally in $D_i$, a transverse double point as in Figure \ref{fig:intersection_transverse}.
    \begin{figure}[h]\centering\includegraphics{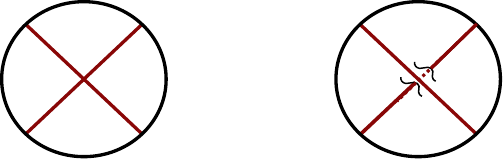}\caption{Bridging handles}\label{fig:intersection_transverse}
    \end{figure}
    Let $S'$ be the surface obtained from $S$ by adding a handle in each of these neighbourhoods, and $\rho'\colon \pi_1(S')\to G$ obtained by precomposing $\rho$ with the map $\varphi\colon \pi_1(S')\to \pi_1(S)$ crushing the new handles. That is, $\varphi$ is induced by $f\colon S'\to S$ that is the identity outside of the $D_i$, and that in each $D_i$ sends a neighbourhood $V_i$ of the new handle to a point.
    Let $c'\subset S'$ be the closed curve obtained from $c$ by removing each of its self-intersection, using the handles we inserted as bridges, as in Figure \ref{fig:intersection_transverse}. Then $c'$ is simple, and $\rho'(c') = \rho(c) = \rho(\gamma)$.
\end{proof}

\begin{co}\label{cor:stab_non_TE}
    Suppose $\rho\colon \pi_1(S)\to G$ has infinite image. There exists $k\geqslant 1$ such that $k$-stabilisations of $\rho$ are not totally elliptic (and thus, for every $\ell\geqslant k$, $\ell$-stabilisations of $\rho$ are not totally elliptic).
\end{co}
\begin{proof}
    Take $\gamma\in \pi_1 (S)$ such that $\rho(\gamma)$ is infinite order. This is always possible since torsion subgroups in hyperbolic groups are finite, see for example \cite[Chapitre 8, Corollaire 36]{GHMG90} (see also Remark \ref{periodic}).
    By Lemma \ref{lem:bridges}, there exists $\rho'\colon \pi_1 (S')\to G$ a $k$-stabilisation of $\rho$ and $\gamma'\in \pi_1(S')$ a non-separating simple closed curve such that $\rho'(\gamma') = \rho(\gamma)$, which concludes the proof since any two $k$-stabilisations are in the same orbit. 
\end{proof}
\begin{rque}
    It follows that $h$-stabilisations of $\rho$ are not totally elliptic for $h\geqslant k$.
\end{rque}

First, we prove Theorem \ref{uniform} without giving an explicit bound. 

\begin{te}\label{the image is finite}
Let $G$ be a hyperbolic group. There exists $g_G \geqslant 2$ such that if $g\geqslant g_G$ and $\rho\colon \pi_1(S_{g,n})\to G$ is totally elliptic, then $\rho$ has finite image.
\end{te}

\begin{proof}
    Let $g_0=C+1
    $ be as in Lemma \ref{lem:stabilisation}.
    Let $\rho_1, \ldots, \rho_k\colon \pi_1(S_{g_0,n})\to G$ be representatives of $TE(S_{g_0, n}, G)/G$, which is finite by Theorem \ref{pinching}.
    If $\rho_i$ has finite image, then set $n_i = 0$.
    Otherwise fix $n_i$ such that the $n_i$-stabilisations of $\rho_i$ are not totally elliptic from Corollary \ref{cor:stab_non_TE}.
    Let $g_G = g_0 + \max_i n_i$.
    If $g\geqslant g_G$, any totally elliptic representation $\rho\colon \pi_1(S_{g,n})\to G$ is a $(g - g_0)$-stabilisation of $\rho_i$, for some $i$. 
    Since $g-g_0\geqslant n_i$, $\rho_i$ cannot have infinite image, otherwise $\rho$ would not be totally elliptic. Therefore $\rho$ has finite image.
\end{proof}

Finally, we prove a quantitative version of the previous theorem (see Theorem \ref{uniform_recalled} below). We will need the following lemma.

\begin{lemme}\label{boundary}
Let $\mathcal{C}$ be a circle. Let $m\geqslant 1$ be an integer. Choose $2m$ distinct points $p_1,\ldots,p_{2m}\in \mathcal{C}$ (not necessarily in cyclic order). There exist a surface homeomorphic to $S_{m-1,1}$ with $\mathcal{C}$ as a boundary component and $m$ pairwise disjoint simple arcs $\alpha_1,\ldots,\alpha_m$ on the surface such that, for every $1\leqslant i\leqslant m$, the endpoints of $\alpha_i$ are $p_{2i-1}$ and $p_{2i}$.
\end{lemme}

\begin{proof}
Let $D$ be a disc with $\partial D=\mathcal{C}$. Let $\alpha_1$ be a simple path joining $p_1$ to $p_2$, with $\alpha_1\cap \mathcal{C}=\lbrace p_1,p_2\rbrace$. For each $3\leqslant i\leqslant 2m$, let $D_i\subset D$ be a closed disc such that $p_i$ belongs to $\partial D_i$ and $D_i\cap D_j=\varnothing$ for $i\neq j$, and $D_i\cap \alpha_1=\varnothing$. For $2\leqslant i\leqslant m$, remove the interiors of $D_{2i-1}$ and $D_{2i}$ from $D$ and glue an annulus $A_i$ joining $\partial D_{2i-1}$ to $\partial D_{2i}$, with the gluing chosen so that the resulting surface is orientable. Finally, for $2\leqslant i\leqslant m$, let $\alpha_i$ be a simple path on $A_i$ joining $p_{2i-1}$ to $p_{2i}$. The resulting surface is of genus $m-1$ and has exactly one boundary component.
\end{proof}

\begin{te}\label{uniform_recalled}
Let $G$ be a hyperbolic group. Let $R$ be the constant given by Lemma \ref{conjugate} and let $C$ be the cardinality of the ball $B_R$. Define $g_G=3C+2$. If $g\geqslant g_G$ and $\rho : \pi_1(S_{g,n})\rightarrow G$ is totally elliptic, then $\rho$ has finite image. 
\end{te}

\begin{proof}
First, we refine Corollary \ref{cor:stab_non_TE}: if the image of $\rho\colon \pi_1(S)\to G$ is infinite, then there exists an integer $k\leqslant 2C+1$ such that $k$-stabilisations of $\rho$ are not totally elliptic. The proof goes as follows: since $\rho$ has infinite image, there exists $\gamma\in \pi_1 (S)$ such that $\rho(\gamma)$ is of infinite order. By Lemma \ref{conjugate2}, there exists such an element $\gamma$ that can be written as a product of $m\leqslant 2C+2$ generators (indeed, otherwise, taking for $F$ the set composed of the images of the standard generators of $\pi_1(S)$, $\rho$ would have finite image by Corollary \ref{conjugate2}). Without loss of generality, we may assume that the standard generators intersect only at the basepoint. Thus we may represent $\gamma$ by a curve with exactly one auto-intersection at the basepoint (if a given generator $s$ appears several times in $\gamma$, viewed as a word in the generators, we translate slightly the curve representing $s$ every time we use it). Then, remove a small open disc $D$ centred at the basepoint. Let $\mathcal{C}$ be the boundary circle of $D$. Note that $\vert \gamma\cap \mathcal{C}\vert =2m$ by our choice of the curve representing $\gamma$. Define $S'$ by identifying the boundary curve of $S_{m-1,1}$ with $\mathcal{C}$. Note that $S'=S\#S_{m-1}$. By Corollary \ref{boundary}, there exists a simple closed curve $\gamma'\in \pi_1(S')$ such that $\gamma$ and $\gamma'$ coincide on $S\setminus\mathrm{int}(D)$. Let $\rho':\pi_1(S')\to G$ be the morphism that coincides with $\rho$ on $S\setminus\mathrm{int}(D)$ and that is trivial on $S_{m-1}$. Note that $\rho'$ is a $(m-1)$-stabilisation of $\rho$ and that $\rho'(\gamma')=\rho(\gamma)$. Hence, $\rho'$ is not totally elliptic.  

Note that the previous paragraph gives the upper bound $n_i\leqslant 2C+1$ in the proof of Theorem \ref{the image is finite}, for every $1\leqslant i\leqslant k$. It follows that $g_0 + \max_i n_i\leqslant (C+1)+(2C+1)=3C+2$. Therefore, we can take $g_G=3C+2$. 
\end{proof}

\section{Example in genus 2}\label{genus2}

In this section, we use results of Deligne, Mostow, Thurston and Veech \cite{DM,Thurston,Veech} and Formanek \cite{F96} to prove the following two theorems. Note that none of these results follows from the other, since there are reducible representations whose image contains $F_2$ and irreducible representations whose image is finite. 

The question of whether the representation appearing in the following theorems is unique arose in a discussion with Julien Marché, whom we thank.

\begin{te}\label{irred}
Up to postcomposition by automorphisms of $\mathrm{PU}(1,4)$, there exists a unique representation $\rho:\pi_1(S_2)\to \mathrm{PU}(1,4)$ whose conjugacy class is fixed by $\mathrm{Mod}(S_2)$ and whose image is irreducible. Moreover, the image of $\rho$ is contained in a cocompact lattice in $\mathrm{PU}(1,4)$, which is hyperbolic in the sense of Gromov, and the image by $\rho$ of every simple closed curve is of order $5$.
\end{te}

\begin{te}\label{unicité}Up to postcomposition by automorphisms of $\mathrm{PU}(1,4)$, there exists a unique representation $\rho:\pi_1(S_2)\to \mathrm{PU}(1,4)$ whose conjugacy class is fixed by $\mathrm{Mod}(S_2)$ and whose image is not virtually nilpotent. This representation is the same as in Theorem \ref{irred}.
\end{te}

\begin{rque}
Note that the automorphism group of $\mathrm{PU}(1,4)$ is generated by the group of inner automorphisms together with complex conjugation.
\end{rque}

\begin{rque}
It is particularly remarkable that this exceptional representation arises in seemingly unrelated contexts:
\begin{enumerate}
    \item as a TQFT representation (see \cite{KS16} and \cite{DMToledo}). 
    \item as a Deligne-Mostow representation (see \cite{DM,Mostow2,Mostow,Veech,Thurston} and the construction in Subsection \ref{sub existence} for further details);
    \item as a Burau representation.
\end{enumerate} 
 See \cite{Dlugie} for a general result showing that Deligne-Mostow representations can be viewed as a particular case of Burau representations. This paper also allows to compute explicitely the cocompact lattice of $\mathrm{PU}(1,4)$ in which the image of $\rho$ is contained, namely the quotient of $\mathrm{Mod}(S_2,\ast)$ by the subgroup normally generated by fifth powers of Dehn twists. 
 \end{rque}

In the course of proving Theorem \ref{unicité}, we establish the following result, which is of independent interest.

\begin{te}\label{non existence}Let $n\leqslant 5$ be an integer. If the conjugacy class of $\rho:\pi_1(S_2)\to \mathrm{GL}_n(\mathbb{C})$ is fixed by $\mathrm{Mod}(S_2)$, then $\mathrm{Im}(\rho)$ is virtually unipotent, hence virtually nilpotent.
\end{te}

We prove the existence of the representation $\rho:\pi_1(S_2)\to \mathrm{PU}(1,4)$ in Subsection \ref{sub existence}, then we prove its unicity in Subsection \ref{sub unicité}.

\subsection{Existence}\label{sub existence}

We briefly summarise a recipe for constructing complex projective linear representations of fundamental groups of punctured spheres, following the works of Deligne-Mostow \cite{DM}, Mostow \cite{Mostow2,Mostow}, Veech \cite{Veech} and Thurston \cite{Thurston}. Then, we will use this construction to find a representation 
$\rho:\pi_1(S_2)\to \mathrm{PU}(1,4)$ that is fixed under the action of $\mathrm{Mod}(S_2)$ and whose image is non-elementary (i.e.\  contains $F_2$) and is contained in a cocompact lattice in $\mathrm{PU}(1,4)$. We also produce a representation $\pi_1(S_2)\to \mathrm{PU}(1,3)$ that is $\mathrm{Mod}$-finite (but not fixed under the action of $\mathrm{Mod}(S_2)$) and whose image is non-elementary and contained in a cocompact lattice in $\mathrm{PU}(1,3)$ (but we do not prove uniqueness in that case).

\subsubsection{The monodromy representation}

We follow the approach from \cite{Veech}. Let $n\geqslant 2$ and let $S=S_{0,n+1}$ denote the sphere with $n+1$ marked points $x_1,\ldots,x_{n+1}$. Let us fix a point $x$ different from $x_1,\ldots,x_{n+1}$, and define $G=\pi_1(S,x)$. This group admits the presentation $\langle s_1,\ldots,s_{n+1} \ \vert \ s_1\cdots s_{n+1} = 1\rangle$. Note that $G$ is a free group of rank $n$. Let $\lambda : G\rightarrow \mathbb{C}^{*}$ be a morphism. Let $\mathcal{Z}^1_{\lambda}$ be the set of $\lambda$-cocycles on $G$, defined as $\mathcal{Z}^1_{\lambda}=\lbrace t:G\rightarrow \mathbb{C} \ \vert \ t(ab)=t(a)+\lambda(a)t(b)\rbrace$. This set is clearly a $\mathbb{C}$-vector space. More precisely, $\mathcal{Z}^1_{\lambda}$ is isomorphic to $\mathbb{C}^n$ since, given any $n$-tuple $\bar{z}=(z_1,\ldots,z_n)\in\mathbb{C}^n$, the map $\lbrace s_1,\ldots,s_n\rbrace\rightarrow\mathbb{C}$ mapping each $s_i$ to $z_i$ extends uniquely to a $\lambda$-cocycle $t_{\bar{z}}$ on $G$. Indeed, clearly $t_{\bar{z}}$ must satisfy $t_{\bar{z}}(e)=0$ (where $e$ denotes the neutral element of $G$), which allows us to define $t_{\bar{z}}(s_i^{-1})=-t_{\bar{z}}(s_i)/\lambda(s_i)$; then, every non-trivial element $g\in G$ can be written uniquely as a reduced word $g=x_1\cdots x_{\ell}$ with $x_i\in \lbrace s_1^{\pm 1},\ldots ,s_{n}^{\pm 1}\rbrace$ and we define $t_{\bar{z}}(g)$ via the formula $t_{\bar{z}}(x_1\cdots x_{\ell})=\sum_{i=1}^{\ell}\lambda(x_0x_1\cdots x_{\ell-1})t(x_i)$ where $x_0=e$. Details of showing that this is a $\lambda$-cocycle is left as an exercise to the reader. 

Note that $\mathrm{Aut}(G)$ acts naturally on $\mathbb{C}^G$ by precomposition. Let $A_{\lambda}\subset \mathrm{Aut}(G)$ denote the stabiliser of $\mathcal{Z}^1_{\lambda}$ for this action. Clearly, the action is compatible with the linear space structure of $\mathcal{Z}^1_{\lambda}$. Observe that the map $t_{\lambda}(\cdot)=1-\lambda(\cdot)$ is a $\lambda$-cocycle, and that it is preserved by $A_{\lambda}$ (this $\lambda$-cocycle and its multiples are called the $\lambda$-coboundaries). Define the $\lambda$-cohomology $H^1_{\lambda}=\mathcal{Z}^1_{\lambda}/\mathbb{C}t_{\lambda}\simeq \mathbb{C}^{n-1}$. This gives a morphism $A_{\lambda}\rightarrow \mathrm{GL}(H^1_{\lambda})$. 

Let $\mathrm{Mod}(S,x)$ denote the pure mapping class group of $S$ with $n+2$ marked points $x,x_1,\ldots,x_{n+1}$, i.e., the set of isotopy classes of orientation-preserving homeomorphims of the sphere that fix the marked points $x,x_1,\ldots,x_{n+1}$ pointwise. There is a natural morphism $f:\mathrm{Mod}(S,x)\rightarrow \mathrm{Aut}(G): [\phi]\mapsto \phi_{\ast}$ where $\phi_{\ast}([\alpha])=[\phi(\alpha)]$ for any $[\alpha]\in G$. It is well known that $\mathrm{Mod}(S,x)$ is generated by Dehn twists, and one easily sees that if $[\phi]$ is a Dehn twist then $\phi_{\ast}(s_i)$ is conjugate to $s_i$ for every $1\leqslant i\leqslant n+1$, and thus $\lambda\circ \phi_{\ast}=\lambda$. Hence, the image of $f$ is contained in $A_{\lambda}$, and therefore we obtain a morphism $\varphi : \mathrm{Mod}(S,x)\rightarrow \mathrm{GL}(H^1_{\lambda})$.

Then, consider the Birman exact sequence $1 \rightarrow G \rightarrow \mathrm{Mod}(S,x)\rightarrow \mathrm{Mod}(S)\rightarrow 1$. Veech claims that $G$ (viewed as a subgroup of $\mathrm{Mod}(S,x)$) acts by scalar multiplication on $H^1_{\lambda}$, i.e., that $\varphi(G)$ is contained in the centre of $\mathrm{GL}(H^1_{\lambda})$. Hence, we obtain a morphism $\mathrm{Mono}_{\lambda} : \mathrm{Mod}(S)\rightarrow \mathrm{PGL}(H^1_{\lambda})$, called the monodromy representation. The image of $\mathrm{Mono}_{\lambda}$ in $\mathrm{PGL}_{n-1}(\mathbb{C})$ will be denoted by $\Gamma_{\lambda}$.

From now on, suppose that the image of $\lambda$ is contained in $\mathbb{U}=\lbrace z\in\mathbb{C} \ \vert \ \vert z\vert =1\rbrace$. For every $1\leqslant i\leqslant n+1$, write $\lambda(s_i)=e^{2i\pi \mu_i}$ with $0\leqslant \mu_i\leqslant 1$. Suppose, moreover, that each $\mu_i$ satisfies $0 < \mu_i <1$ and that $\Sigma\mu_i=2$. Deligne and Mostow proved in \cite{DM} that $\Gamma_{\lambda}$ preserves an Hermitian symmetric form of signature $(n-2,1)$, and thus is contained in a subgroup of $\mathrm{PGL}_{n-1}(\mathbb{C})$ isomorphic to $\mathrm{PU}(n-2,1)$. Extending results from \cite{DM}, Mostow proved in \cite{Mostow} and \cite{Mostow2} that, for $n>5$, $\Gamma_{\lambda}$ is a lattice in $\mathrm{PU}(n-2,1)$ (i.e., a discrete subgroup such that $\mathrm{PU}(n-2,1)/\Gamma_{\lambda}$ has finite Haar measure) if and only if the following condition $(\Sigma\mathrm{INT})$ holds: there is a subset $E\subset \lbrace 1,\ldots,n+1\rbrace$ such that $\mu_i=\mu_j$ for $i,j\in E$ and moreover, for all $i\neq j$ such that $\mu_i+\mu_j<1$, $2(1-(\mu_i+\mu_j))^{-1}$ belongs to $\mathbb{Z}$ if $i,j\in E$ and to $2\mathbb{Z}$ otherwise. This condition generalises condition $(\mathrm{INT})$ introduced in \cite{DM}. Moreover, according to Remarks 2.5 and 2.12 in \cite{Deraux}, the lattice $\Gamma_{\lambda}$ is cocompact in $\mathrm{PU}(n-2,1)$ when $\mu_i+\mu_j$ is never equal to $1$ (for $i\neq j$).

The representations $\mathrm{Mono}_\lambda$ can also be obtained by applying Katz middle convolution, introduced by Katz in \cite{Katz}, to a rank one representation. See \cite[Remark 5.2]{DR00}.
It is also obtained by specialisations of Gassner representations at roots of unity by \cite[Theorem C]{KM01}. See also \cite[Section 3.5.2]{BLFM}.

\subsubsection{Construction of a totally elliptic morphism in genus 2}Recall that $S=S_{0,n+1}$ denotes the sphere with $n+1$ marked points $x_1,\ldots,x_{n+1}$. Consider the morphism $\mathrm{Mod}(S)\rightarrow \mathrm{Mod}(S_{0,n})$ obtained by forgetting the marked point $x_{n+1}$. The kernel of this morphism is the image of $\pi_1(S_{0,n},x_{n+1})$ by the point-pushing morphism $\mathcal{P}$, which is injective. The resulting short exact sequence is called the Birman exact sequence \[1 \rightarrow \pi_1(S_{0,n}) \rightarrow \mathrm{Mod}(S)\rightarrow \mathrm{Mod}(S_{0,n})\rightarrow 1.\]This provides a morphism $\mathrm{Mono}_{\lambda}\circ \mathcal{P} : \pi_1(S_{0,n})=\langle s_1,\ldots,s_{n} \ \vert \ s_1\cdots s_n=1\rangle\rightarrow \mathrm{PGL}(H_{\lambda}^1)\simeq \mathrm{PGL}_{n-1}(\mathbb{C})$. 

From now on, we will focus particularly on $n=6$ and $(\mu_1,\ldots,\mu_{7})=(3,3,3,3,3,3,2)/10$, which is number 50 in the Appendix of \cite{Thurston} (we could also compose $\pi_1(S_{0,6})\to \pi_1(S_{0,5})$, take $n=5$ and $(\mu_1,\ldots,\mu_6)=(3,3,3,3,3,1)/8$, which is number 44 in the Appendix of \cite{Thurston}). Clearly, condition $(\Sigma\mathrm{INT})$ is satisfied for $E=\lbrace 1,\ldots,6\rbrace\subset \lbrace 1,\ldots,7\rbrace$ since $2(1-(3/10+3/10))^{-1}=5$ and $2(1-(2/10+3/10))^{-1}=4$, and thus the lattice $\Gamma_{\lambda}$ is cocompact in $\mathrm{PU}(4,1)$. In particular, $\Gamma_{\lambda}$ is a hyperbolic group (in the sense of Gromov).  

A computer verification shows that the images of $s_1,\ldots,s_6$ in $\Gamma_{\lambda}$ are involutions, and therefore $\mathrm{Mono}_{\lambda}\circ \mathcal{P}$ gives rise to a morphism from $Q_6=\langle q_1,\ldots,q_6 \ \vert \ q_i^2=1, \ q_1\cdots q_6=1\rangle$ to $\Gamma_{\lambda}\subset \mathrm{PU}(4,1)$. Then, define $a_1=q_2q_1$, $b_1=q_2q_3$, $a_2=q_5q_4$, $b_2=q_5q_6$. The subgroup of $Q_6$ generated by $\lbrace a_1,b_1,a_2,b_2\rbrace$ has index 2 and is isomorphic to the fundamental group of the surface $S_2=S_{2,0}$ (indeed, we have $[a_1^{-1},b_1^{-1}][a_2^{-1},b_2^{-1}]=(q_1q_2q_3)^2(q_4q_5q_6)^2=(q_1q_2q_3)^2(q_1q_2q_3)^{-2}=1$). We finally obtain a morphism $\psi : \pi_1(S_2)\rightarrow \mathrm{PU}(4,1)$.

\begin{center}
\begin{tikzpicture}
    \node (G) at (0, 2) {$\pi_1(S_{0,6})$};
    \node (G') at (0,-0.5) {$\cup$};
    \node (G'') at (0,-1) {$\pi_1(S_2)$};
    \node (L1) at (4, 2) {$\Gamma_{\lambda}$};
    \node (L2) at (4.5, 2) {$\subset$};
    \node (L3) at (5.5, 2) {$\mathrm{PU}(4,1)$};
    \node (F) at (0,0) {$Q_6$};

    \draw[->] (G) -- node[above] {$\mathrm{Mono}_{\lambda}\circ \mathcal{P}$} (L1);
    \draw[->] (G) -- node[left] {$p$} (F);          
    \draw[->] (F) -- node[above] {} (L1);
     \draw[->] (G'') -- node[below] {$\psi$} (L1);
\end{tikzpicture}
\end{center}

Let $\zeta=e^{2i\pi/10}$. Explicitly, the following matrices are the images of $a_1,a_2,b_1,b_2$ by $\psi$.

\[
A_1=\left(
\begin{array}{cccccc}
\zeta^2 & 0 & 0 & 0 & 0 \\
\zeta^2 + 1 & -\zeta^2 & \zeta^3 + \zeta - 1 & -\zeta^3 + \zeta^2 + 1 & -\zeta^3 - \zeta \\
\zeta^2 + 1 & -\zeta^2 - 1 & \zeta^3 + \zeta & -\zeta^3 + \zeta^2 + 1 & -\zeta^3 - \zeta \\
\zeta^2 + 1 & -\zeta^2 - 1 & \zeta^3 + \zeta - 1 & -\zeta^3 + \zeta^2 + 2 & -\zeta^3 - \zeta \\
\zeta^2 + 1 & -\zeta^2 - 1 & \zeta^3 + \zeta - 1 & -\zeta^3 + \zeta^2 + 1 & -\zeta^3 - \zeta + 1
\end{array}
\right)
\]

\[
A_2=\left(
\begin{array}{cccccc}
1 & 0 & 0 & 0 & 0  \\
0 & 1 & 0 & 0 & 0  \\
-\zeta^3 - \zeta + 1 & \zeta^3 - \zeta^2 - 1 & \zeta^3 + \zeta^2+ \zeta & -\zeta^3 + 1 & -\zeta^2 - 1 \\
-\zeta^3 - \zeta + 1 & \zeta^3 - \zeta^2 - 1 & \zeta^3 + \zeta & -\zeta^3 + \zeta^2 + 1 & -\zeta^2 - 1 \\
-2\zeta^3 - \zeta + 2 & \zeta^3 - 2\zeta^2 - 2 & 2\zeta^3 + \zeta - 2 & -\zeta^3 + 2\zeta^2 + 2 & -\zeta^3 - \zeta^2 - \zeta
\end{array}
\right)
\]

\[
B_1=\left(
\begin{array}{cccccc}
\zeta^3 - 1 & \zeta^2 + 2 & -\zeta^3 + 1 & -\zeta^2 - 1 & \zeta^3 + \zeta - 1 \\
2\zeta^3 - 1 & -\zeta^3 + \zeta^2 + 2 & -\zeta^3 + 1 & -\zeta^2 - 1 & \zeta^3 + \zeta - 1 \\
2\zeta^3 - \zeta^2 - 2 & \zeta^3 + \zeta^2 + \zeta + 1 & -2\zeta^3 + \zeta^2 + 3 & -\zeta^3 - \zeta^2 - \zeta - 1 & 2\zeta^3 + \zeta - 2 \\
2\zeta^3 - \zeta^2 - 2 & \zeta^3 + \zeta^2 + \zeta + 1 & -2\zeta^3 + \zeta^2 + 2 & -\zeta^3 - \zeta^2 - \zeta  & 2\zeta^3 + \zeta - 2 \\
2\zeta^3 - \zeta^2 - 2 & \zeta^3 + \zeta^2 + \zeta + 1 & -2\zeta^3 + \zeta^2 + 2 & -\zeta^3 - \zeta^2 - \zeta - 1 & 2\zeta^3 + \zeta - 1
\end{array}
\right)
\]

\[
B_2=\left(
\begin{array}{cccccc}
1 & 0 & 0 & 0 & 0  \\
0 & 1 & 0 & 0 & 0  \\
0 & 0 & 1 & 0 &0 \\
\zeta^3 - \zeta^2 - 1 & \zeta^3 +\zeta & -\zeta^3 + 1 & -1 & \zeta^2 + 1 \\
\zeta^3 - \zeta^2 - 1 & \zeta^3 +\zeta & -\zeta^3 + 1 & \zeta^3 -1 & -\zeta^3 + \zeta^2 +1
\end{array}
\right)
\]

\medskip

A computation shows that $[A_1^{-1},B_1^{-1}][A_2^{-1},B_2^{-1}]=-\zeta I_5$, so $[A_1^{-1},B_1^{-1}][A_2^{-1},B_2^{-1}]$ is indeed trivial in $\mathrm{PGL}_5(\mathbb{C})$. As already explained above, the image of $\psi$ is contained in a cocompact lattice $\Gamma_{\lambda}$ of $\mathrm{PU}(4,1)$. This group $\Gamma_{\lambda}$ is hyperbolic in the sense of Gromov. The matrices $B_1$ and $B_2$ have order $5$, and the spectrum of $B_1^{-1}B_2$ contains $1$ and a complex number $\lambda$ such that $\vert \lambda\vert > 1$, so $B_1^{-1}B_2$ has infinite order. It follows that the subgroup $\langle B_1,B_2 \rangle$ is non-elementary (indeed, an infinite subgroup of a hyperbolic group generated by two elements of finite odd order is non-elementary, as it cannot map onto $\mathbb{Z}$ or onto $D_{\infty}$). Note that the element $b_1^{-1}b_2$ is not a simple closed curve.

We will prove that the conjugacy class $[\psi]$ is a fixed point under the action of $\mathrm{Mod}(S_2)$, and that the image of every simple closed curve has finite order. We use the following result: for every $\sigma$ in $\mathrm{Mod}(S_2)$, there exists a $\bar{\sigma}$ in $\mathrm{Mod}(S_2)$ that preserves $\pi_1(S_2)$ and whose restriction to $\pi_1(S_2)$ agrees with $\sigma$ (details are available in my notes if needed), where $\pi_1(S_2)$ is viewed as a subgroup of $Q_6$. Thus, since $\psi : \pi_1(S_2)\rightarrow \Gamma_{\lambda}$ extends to $\bar{\psi} : Q_6\rightarrow \Gamma_{\lambda}$ (by construction, $\psi$ is the restriction of $\bar{\psi}$), every $\psi\circ \sigma$ extends to $\bar{\psi}\circ \bar{\sigma}$. Moreover, there exists $\bar{\bar{\sigma}}\in \mathrm{Mod}(S_{0,6})$ such that $p\circ \bar{\bar{\sigma}}=\bar{\sigma}$ (the obvious automorphism that acts on the $s_i$ as $\bar{\sigma}$ acts on the $q_i$). We can therefore write $(\mathrm{Mono}_{\lambda}\circ \mathcal{P})\circ  \bar{\bar{\sigma}}= \bar{\psi}\circ \bar{\sigma}\circ p$. Now, precomposing the point-pushing map $\mathcal{P}$ with $\bar{\bar{\sigma}}$ amounts to postcomposing $\mathcal{P}$ with an inner automorphism $\mathrm{ad}(g)$ of $\mathrm{Mod}(S_{0,7},x_7)$. Hence, $\mathrm{ad}(\gamma)\circ (\mathrm{Mono}_{\lambda}\circ \mathcal{P})= \bar{\psi}\circ \bar{\sigma}\circ p$ where $\gamma=\mathrm{Mono}_{\lambda}(g)$, which yields $\psi\circ \sigma=\mathrm{ad}(\gamma)\circ \psi$ and therefore $[\psi\circ \sigma]=[\psi]$. Thus, $[\psi]$ is a fixed point under the action of $\mathrm{Mod}(S_2)$.

\subsection{Unicity}\label{sub unicité}

\subsubsection{Proof of Theorem \ref{irred}}

Let us start with a representation $\rho\colon \pi_1(S_2)\to \mathrm{PGL}_5(\C)$, that is irreducible and $\mathrm{Mod}$-fixed. The goal is this subsection will be to show that there are only four possibilities for $\rho$, up to conjugacy. We will moreover prove that there are exactly two conjugacy classes of such representations in $\mathrm{PU}(4,1)$, that are complex-conjugates, and that the two others are in $\mathrm{PU}(5)$. This result is reminiscent of \cite[Theorem A]{BLFM}.

\paragraph{Representation of the $6$-punctured sphere.}\label{sphere}

The hyperelliptic involution induces an injection $\pi_1(S_2)\to \pi_1^\mathrm{orb}(\mathcal{O})$, where $\mathcal{O}$ is an orbifold sphere with six points of order two. The group $\pi_1^\mathrm{orb}(\mathcal{O})$ splits as a semidirect product $\pi_1(S_2)\rtimes \langle i \rangle$ where $i$ is any conical element of order 2 acting on $\mathrm{Mod}(S_2)$ by conjugation. Since $[\rho]$ is fixed, there exists $g\in \mathrm{PGL}_5(\C)$ such that $\rho\circ \mathrm{ad}(i)= \mathrm{ad}(g)\circ \rho$. It follows that $\rho(\gamma)=g^2\rho(\gamma)g^{-2}$ for every $\gamma\in\pi_1(S_2)$. Since $\rho$ is irreducible, the centraliser of $\mathrm{Im}(\rho)$ is trivial by Schur's lemma. Therefore $g$ is an involution, so we may define a representation $\bar{\rho}:\pi_1^\mathrm{orb}(\mathcal{O})\to G$ by $\bar{\rho}_{\pi_1(S_2)}=\rho$ and $\bar{\rho}(i)=g$. Then, let $\tilde \rho\colon \pi_1(S_{0,6})\to \mathrm{PGL}_5(\mathbb C)$ be obtained by precomposing $\bar \rho$ with the natural surjection $\pi_1(S_{0,6})\to \pi_1^{\mathrm{orb}}(\mathcal{O})$.
Every mapping class of $\mathrm{Mod}(S_{0,6})$ lifts to $\mathrm{Mod}(S_2)$, see for example \cite[Section 9.4.2]{FarbMargalit}.
Therefore, $[\tilde \rho]$ is $\mathrm{Mod}(S_{0,6})$-fixed.

\paragraph{Extension to the braid group $B_6$.}\label{extension}

 Recall that the braid group $B_n$ admits the following presentation:\[B_n=\langle \sigma_1,\ldots,\sigma_{n-1} \ \vert \ [\sigma_i,\sigma_j]=1 \text{ if } \vert i-j\vert\geqslant 2, \ \sigma_i\sigma_{i+1}\sigma_i=\sigma_{i+1}\sigma_i\sigma_{i+1} \text{ for } 1\leqslant i\leqslant n-2\rangle.\]The $\sigma_i$ are called the Artin generators of $B_n$. 

Since $[\tilde \rho]$ is fixed by $\mathrm{Mod}(S_{0,6})$ and irreducible, it extends to $\mathrm{Mod}(S_{0,6}, x)\to \mathrm{PGL}_5(\mathbb C)$, where $x\in S_{0,6}$. Recall that $\mathrm{Mod}(S_{0,6},\ast)$ is isomorphic to $B_6/Z(B_6)$, and let us fix an identification $\mathrm{Mod}(S_{0,6}, x)\simeq B_6 / Z(B_6)$, such that the point-pushing map \[\mathrm{Push} : \pi_1(S_{0,6}) = \langle c_1, \ldots, c_6\mid c_1\ldots c_6 = 1\rangle\to B_6 / Z(B_6)\]
is defined by
\begin{align*}
    c_i &\mapsto b_i\left (\sigma_2 \sigma_3 \sigma_4 \sigma_5\right )^5 b_i^{-1},\quad1\leqslant i\leqslant 6\\
\end{align*}
where $b_i = \sigma_{i-1}\sigma_{i-2}\ldots\sigma_1$. This gives a representation $\varphi:B_6 / Z(B_6)\to \mathrm{PGL}_5(\mathbb C)$. Finally, precomposing by $B_6\to B_6 / Z(B_6)$, we obtain a representation $\Psi\colon B_6\to \mathrm{PGL}_5(\mathbb C)$. Note that $\varphi\circ \mathrm{Push}=\tilde{\rho}$. It follows that $\mathrm{Im}(\Psi)$ contains $\mathrm{Im}(\rho)$. Hence, $\Psi$ is irreducible.

\paragraph{Lifting to $\mathrm{GL}_5(\mathbb{C})$.}

In order to use the classification of Formanek, we will need to lift $\Psi$ to $\mathrm{GL}_5(\C)$.
The following lemma shows that it is always possible.
\begin{lemme}\label{lem:lift_braid}
    Every representation $B_6\to \mathrm{PGL}_5(\C)$ admits a lift $B_6\to \mathrm{SL}_5(\C)$.
\end{lemme}
Recall that obstructions to lifting are measured by second cohomology groups.
\begin{lemme}
    Suppose that $H^2(G, \mathbb Z/d\mathbb Z) = 0$, where $G$ is a group.
    Every representation $\rho\colon G\to \mathrm{PGL}_d(\C)$ lifts to $\mathrm{SL}_d(\C)$.
\end{lemme}
\begin{proof}
Consider the following central extensions:
\[
\begin{tikzcd}
1 \arrow[r] &
\mathbb{Z}/d\mathbb{Z} \arrow[r] \arrow[d,equal] &
E_{\rho} \arrow[r] \arrow[d] &
G \arrow[r] \arrow[d,"\rho"] &
1 \\
1 \arrow[r] &
\mathbb{Z} /d \mathbb{Z} \arrow[r] &
\mathrm{SL}_{d}(\mathbb{C}) \arrow[r, "p"] &
\mathrm{PGL}_{d}(\mathbb{C}) \arrow[r] &
1
\end{tikzcd}
\]
where $E_\rho = \{(g, A)\in G\times \mathrm{SL}_d(\C)\mid  \rho(g) = p(A)\}$.
Recall that $H^2(G, \mathbb Z/d\mathbb Z)$ classifies the $\mathbb Z/d\mathbb Z$ central extensions of $G$, and that the extension \[1\to \mathbb Z/d\mathbb Z\to E_\rho\to G\to 1\] vanishes in $H^2(G, \mathbb Z/d\mathbb Z)$ if and only if it splits. See for example \cite[Theorem 3.12]{B76}. The extension $E_\rho$ splits exactly when $\rho$ lifts to $\mathrm{SL}_d(\mathbb C)$.
\end{proof}

We can now prove Lemma \ref{lem:lift_braid}.
\begin{proof}
    It suffices to prove that $H^2(B_6, \mathbb{Z}/5\mathbb{Z}) = 0$.
    It is well known that \[H_1(B_6, \mathbb{Z})\simeq B_6^\mathrm{ab}\simeq \mathbb Z.\]
    Therefore $\mathrm{Ext}^1(H_1(B_6, \mathbb{Z}), \mathbb{Z}/5\mathbb{Z}) = 0$ and the universal coefficient theorem gives \[H^2(B_n, \mathbb{Z}/5\mathbb{Z})\simeq \mathrm{Hom}(H_2(B_n, \mathbb{Z}), \mathbb{Z} / 5\mathbb{Z}).\]
    Moreover, $H_2(B_n, \mathbb{Z})\simeq \mathbb{Z}/2\mathbb{Z}$, see for example \cite{A70, B73}. Therefore \[H^2(B_6, \mathbb{Z} / 5\mathbb{Z}) = 0.\qedhere\]
    
\end{proof}
\paragraph{Formanek's classification.}
In \cite{F96}, Formanek classifies the irreducible representations $B_6\to \mathrm{GL}_5(\mathbb C)$. He shows that there are two families $(\rho_t)_{t\in \C^*}$ and $(\mu_t)_{t\in \C^*}$, that cover all representations. The Burau representations are the $\rho_t$, and the $\mu_t$ are the Hecke algebra representations, defined by explicit matrices in  \cite[Section 7]{F96}. Knowing that all representation $B_6\to \mathrm{PGL}_5(\C)$ lift to $\mathrm{GL}_5(\C)$, we can rephrase \cite[Theorem 21]{F96} as follows.

\begin{te}[Formanek]
    Let $\Phi\colon B_6\to \mathrm{PGL}_5(\mathbb C)$ be an irreducible representation.
    There exists $t\in \mathbb C^*$ such that $\Phi$ is conjugate to $\mu_t$ or $\rho_t$.
\end{te}
Therefore the representation $\Psi$ is either conjugate to $\rho_t$ or to $\mu_t$. The following lemma will exclude the latter case.
\begin{lemme}
    Let $t\in \mathbb C^*$ be such that $\mu_t$ is irreducible.
    The centre of $B_6$ in included in $\ker \mu_t$. The induced representation $\bar \mu_t \colon B_6 / Z(B_6)\to \mathrm{PGL}_5(\C)$
    is trivial when restricted to $\pi_1(S_{0,6})$.
\end{lemme}

\begin{proof}
    Computations show that if $\Delta = \left ( \sigma_1\sigma_2 \sigma_3\sigma_4\sigma_5\right )^6$ and $x = (\sigma_2\sigma_3\sigma_4\sigma_5)^5$, then in $\mathrm{PGL}_5(\mathbb C)$,
    \[\mu_t(\Delta) = \mu_t(x) = 1.\]
    But $Z(B_6) = \langle \Delta \rangle$, and $\pi_1(S_{0,6})$ is the normal subgroup generated by $x$.
\end{proof}

\begin{co}\label{coformanek}
    There exists $t\in \C^*$ such that $\Psi$ is conjugate to $\rho_t$.
\end{co}
\begin{proof}
    The representation $\Psi$ cannot be conjugate to $\mu_t$ since otherwise $\rho$ would be trivial.
\end{proof}

\paragraph{Identifying the Burau parameters.}
We now know that there exists $t\in \C^*$ such that $\Psi$ is conjugate to $\rho_t$.
We also know that $\tilde \rho$ maps the peripheral loops of $\pi_1(S_{0,6})$ to order two elements, since it factorises by $\pi_1(S_{0,6})\to \pi_1^\mathrm{orb}(S)$. This will allow us to identify the $t$ that can appear.
\begin{lemme}\label{burau}
    The representation $\rho_t$ maps $\left (\sigma_2\sigma_3\sigma_4\sigma_5\right )^5$ to an involution in $\mathrm{PGL}_5(\mathbb C)$ if and only if $t = e^{i\theta}$ where 
    \[\theta\in \left \{\pm \frac{\pi}{5}, \pm\frac{3\pi}{5}, \pi\right \}.\]
\end{lemme}

\begin{proof}
    We compute the eigenvalues of $A = \rho_t(\sigma_2\sigma_3\sigma_4\sigma_5)$ to be $1$ and $\xi t$, where $\xi^5 = 1, \xi\neq 1$.
    Suppose that $A^5$ is an involution.
    Then $A^{10} = \lambda I$, and $\lambda = 1$ since $A$ admits $1$ as eigenvalue. 
    Thus $A$ is diagonalisable, and $t^{10} = 1$. We have $t^5 = -1$, because if $t^5 = 1$, then $A^5 = I$.
    Conversely if $t^5 = -1$, then $A$ is diagonalisable and $A^5$ is an involution.
\end{proof}
By \cite[Lemma 6]{F96}, $\rho_t$ is reducible if and only if $\sum_{i=0}^{5} t^i = 0$.
This is the case for $\theta = \pi$ and $t = e^{i\theta}$.
Therefore there are four irreducible $\mathrm{Mod}(S)$-fixed conjugacy classes of $\pi_1(S_2)\to \mathrm{PGL}_5(\C)$. Observe that $\rho_{\bar t} = \bar{\rho_t}$. 

\paragraph{Preserved hermitian form.}
Let us conclude by observing that each of our four representations $\rho_{t}$ preserve a hermitian form.
Indeed, $\rho_t$ are conjugate to the representations  $\mathrm{Mono}_\lambda$ of [Section 8.1.1], with $\lambda\colon \pi_1(S_{0,7})\to \mathbb C^*$ defined by $\lambda(c_i) = t$ for every $1\leqslant i\leqslant 6$. It is shown in \cite{DM} that they preserves a hermitian form of signature $(m, 5-m)$, where $m = \left ( \sum_{i=1}^7 \mu_i \right )- 1$, if $\lambda(c_i) = e^{2i\pi(1-\mu_i)}$, $0 < \mu_i < 1$.
A direct computation shows that $\rho_t$ is thus in $\mathrm{PU}(1,4)$ when $\theta = \pm \frac{3\pi}{5}$, while $\rho_t$ is in $\mathrm{PU}(5)$ when $\theta = \pm \frac \pi 5$.
Note that since $\rho_t$ are irreducible, they preserve at most one hermitian form up to scaling, see for example \cite[Proof of Claim 6.3]{BLFM}. This concludes the proof of Theorem \ref{irred}.

\subsubsection{Proof of Theorem \ref{non existence}}

\paragraph{Scott's lemma.}

Lemma \ref{scott} below was originally proved by Scott in \cite{Scott}, but the following elementary argument is adapted from \cite[Lemma 9.11]{Oshima}. A \emph{pseudo-reflection} in $\mathrm{GL}_n(\mathbb{C})$ is a conjugate of the diagonal matrix $\mathrm{diag}(-1,1,\ldots,1)$.  

\begin{lemme}\label{scott}Let $n\geqslant 2$ be an integer and $M_1,\ldots,M_k$ be matrices of $\mathrm{GL}_n(\mathbb{C})$ that generate an irreducible subgroup and satisfy the relation $M_1\cdots M_k=I$. Then $\sum_{i=1}^k\mathrm{rank}(M_i-I)\geqslant 2n$. In particular, six pseudo-reflections with product $I$ cannot generate an irreducible subgroup in dimension $\geqslant 4$.   
\end{lemme}

\begin{proof}
Define the external direct sum $E=\bigoplus_i\mathrm{Im}(M_i-I)$ and the matrices $P_0=I$ and $P_i=P_{i-1}M_i$ for every $1\leqslant i\leqslant k$. Consider the linear endomorphisms $f: v\in\C^n\mapsto((M_i-I)v)_i\in E$ and $g: (v_i)_i\in E\mapsto\sum_iP_{i-1}v_i\in \C^n$. Note that $\ker (f)$ is preserved by each $M_i$, so irreducibility gives $\ker (f)=\lbrace 0\rbrace$. The relation $M_1\cdots M_k=I$ implies $g\circ f=0$. Let us prove that $\mathrm{Im}(g)=\mathbb{C}^n$. If it is not the case, then there exists a non-trivial linear form $\omega:\mathbb{C}^n\to \C$ that kills $\mathrm{Im}(g)$. It follows that $\omega(P_{i-1}(M_i-I)v)=0$ for every $v\in\C^n$ and $1\leqslant i\leqslant k$, thus by induction $\omega(M_iv)=0$ for every $v\in\C^n$ and $1\leqslant i\leqslant k$. Hence $\ker(\omega)$ is preserved by $M_1,\ldots,M_k$, so irreducibility gives $\ker(\omega)=\lbrace 0\rbrace$ or $\ker(\omega)=\C^n$. The first option is not possible since $n\geqslant 2$, and the second option contradicts the assumption that $\omega$ is non-trivial. Therefore, $\mathrm{Im}(g)=\mathbb{C}^n$. Finally, write $E=\mathrm{Im}(f)\oplus E'$. Since $f$ is injective, $\mathrm{Im}(f)$ is isomorphic to $\C^n$ and since $g\circ f=0$ we have $\mathrm{Im}(g)=g(E')=\C^n$, so $\dim(E')\geqslant n$. Conclusion: $\sum_{i=1}^k\mathrm{rank}(M_i-I)=\dim(E)\geqslant \dim(\ker(f))+\dim(E')\geqslant n+n=2n$.
\end{proof}

\paragraph{Lifting revisited.}

\begin{lemme}\label{no lift}Let $\sigma_1,\ldots,\sigma_{n-1}$ denote the Artin generators of $B_n$. Let $\Psi:B_n\to \mathrm{PGL}_d(\mathbb{C})$ be a homomorphism. There exist $\varepsilon\in\lbrace 1,-1\rbrace$ and lifts $A_1,\ldots,A_{n-1}$ of $\Psi(\sigma_1),\ldots,\Psi(\sigma_{n-1})$ such that $A_iA_{i+1}A_i=A_{i+1}A_iA_{i+1}$ and $A_iA_j=\varepsilon A_jA_i$ for every $i,j$ such that $\vert i-j\vert\geqslant 2$. Note in particular that $\varepsilon^d=1$ (by taking the determinant), so if $d$ is odd then $\varepsilon=1$, therefore $\Psi$ lifts.
\end{lemme}

\begin{proof}Let $A_1,\ldots,A_{n-1}$ be lifts of $\Psi(\sigma_1),\ldots,\Psi(\sigma_{n-1})$. The relation $\sigma_1\sigma_2\sigma_1=\sigma_2\sigma_1\sigma_2$ gives $A_1A_2A_1=\lambda_{1,2}A_2A_1A_2$ for some $\lambda_{1,2}\in\mathbb{C}^*$. Multiplying this relation by $\lambda_{1,2}$ and replacing $A_2$ by $\lambda_{1,2}A_2$ gives the braid relation $A_1A_2A_1=A_2A_1A_2$. By rescaling $A_3,\ldots ,A_{n-1}$, we may assume that the other braid relations are also satisfied. Then, for every $i,j$ such that $\vert i-j\vert\geqslant 2$, write $[A_i,A_j]=\varepsilon_{i,j}I$. By Lemma 2.6 in \cite{LR}, for any $i,j,k,\ell$ such that $\vert i-j\vert\geqslant 2$ and $\vert k-\ell\vert \geqslant 2$, there exists $z\in B_n$ such that $z\sigma_i z^{-1}=\sigma_k$ and $z\sigma_j z^{-1}=\sigma_\ell$. Let $Z$ be a lift of $\Psi(z)$. Then $ZA_iZ^{-1}=\alpha A_k$ and $ZA_jZ^{-1}=\beta A_{\ell}$ for some $\alpha,\beta\in \mathbb{C}^*$. It follows that $\varepsilon_{i,j}I=Z[A_i,A_j]Z^{-1}=[A_k,A_\ell]=\varepsilon_{k,\ell}I$. Thus all the $\varepsilon_{i,j}$ coincide. Let $\varepsilon$ denote their common value. Since $[A_i,A_j]^{-1}=[A_j,A_i]$, we have $\varepsilon_{j,i}=\varepsilon_{i,j}^{-1}$, so $\varepsilon=\varepsilon^{-1}$, therefore $\varepsilon=\pm 1$.\end{proof}

\begin{lemme}\label{dim 4}Every irreducible $\Psi:B_6\to \mathrm{PGL}_4(\mathbb{C})$ lifts to $\mathrm{GL}_4(\mathbb{C})$ or factors through $\mathfrak{S}_6$. In the latter case, $\Psi(\sigma)$ is trivial, where $\sigma=(\sigma_2\sigma_3\sigma_4\sigma_5)^5$.
\end{lemme}

\begin{proof}Suppose that $\Psi$ does not lift. We will prove that $\Psi(\sigma_i^2)=1$ for every $1\leqslant i\leqslant 5$, which implies that the $\Psi(\sigma_i)$ satisfy the relations of the Coxeter presentation of $\mathfrak{S}_6$ (which is obtained from the presentation of $B_6$ by killing the squares of the generators). Let $A_1,\ldots,A_5$ be lifts of $\sigma_1,\ldots,\sigma_5$ given by Lemma \ref{no lift}. Define $B=A_2A_3A_4A_5$ and $C=B^5$. Observe that $BA_iB^{-1}=A_{i+1}$ for $i\in\lbrace 2,3,4\rbrace$. Consequently, $B=\prod_{j=0}^{3}B^jA_2B^{-j}=(A_2B)^4B^{-4}$, so $C=B^5=(A_2B)^4$. Therefore $C$ commutes with both $B$ and $A_2B$, hence with $A_2$ and all its conjugates $A_3,A_4,A_5$. Note that $C$ is a lift of $\Psi(\sigma)$, so $C$ is an involution and $C\neq-I$ (otherwise $\Psi(\sigma)$ would be trivial). This gives a decomposition $\mathbb{C}^4=E_1\oplus E_{-1}$ where $E_1,E_{-1}$ are the eigenspaces of $C$. Let $u_i$ be the linear automorphism of $\mathbb{C}^4$ whose matrix in the canonical basis is $A_i$. Recall that $C$ commutes with $A_i$, therefore $u_i$ preserves $E_1$ and $E_{-1}$. Let $v_i$ denote the restriction of $u_i$ to $E_1$. The relation $v_1\circ v_3=-v_3\circ v_1$ gives $\mathrm{det}(v_1)\mathrm{det}(v_3)=(-1)^{\mathrm{dim}(E_1)}\mathrm{det}(v_1)\mathrm{det}(v_3)$. It follows that $\mathrm{dim}(E_1)=\mathrm{dim}(E_{-1})=2$. The relations $BA_iB^{-1}=A_{i+1}$ for $i\in\lbrace 2,3,4\rbrace$ show that the $v_i$ are pairwise conjugate, so they have the same determinant $\lambda$, and each $v_i$ is conjugate to its inverse, so $\mathrm{Tr}(v_i)=0$. Hence the $v_i$ have the same characteristic polynomial $X^2+\lambda$. Therefore, by the theorem of Cayley-Hamilton, we have $v_1^2=v_2^2=v_3^2=v_4^2$. The same argument with $E_{-1}$ instead of $E_1$ gives $D:=A_2^2=A_3^2=A_4^3=A_5^2$. This matrix commutes with $A_2,A_3,A_4,A_5$ and also with $A_1$ since $A_1A_5=-A_5A_1$. Since $\Psi$ is irreducible by assumption, Schur's lemma tells us that $D$ is scalar and thus trivial in $\mathrm{PGL}_4(\mathbb{C})$, which concludes the proof of the lemma.
\end{proof}

\paragraph{No irreducible representation of dimension $3,4,5$.}

\begin{lemme}\label{do not exist}Fix an integer $ n\in \lbrace 3,4,5\rbrace$. There is no irreducible representation $\rho:\pi_1(S_2)\to \mathrm{GL}_n(\mathbb C)$ whose conjugacy class is fixed by $\mathrm{Mod}(S_2)$.   
\end{lemme}

\begin{proof}
Suppose towards a contradiction that such a representation exists. First, there exists $\bar{\rho}:\pi_1^{\mathrm{orb}}(\mathcal{O})=\pi_1(S_2)\rtimes \langle i\rangle\to \mathrm{GL}_n(\mathbb C)$ that extends $\rho$. Indeed, as in paragraph \ref{sphere}, there exists $g\in \mathrm{GL}_n(\C)$ such that $\rho\circ \mathrm{ad}(i)= \mathrm{ad}(g)\circ \rho$. It follows that $\rho(\gamma)=g^2\rho(\gamma)g^{-2}$ for every $\gamma\in\pi_1(S_2)$. Since $\rho$ is irreducible, $g^2=\lambda I_n$ by Schur's lemma. Take $\mu$ such that $\mu^2=\lambda$ and define $h=\mu^{-1} g$, so that $h^2=I_n$. Note that we still have $\rho\circ \mathrm{ad}(i)= \mathrm{ad}(h)\circ \rho$, so we may define $\bar{\rho}$ by $\bar{\rho}_{\vert \pi_1(S_2)}=\rho$ and $\bar{\rho}(i)=h$. Then, as in paragraph \ref{extension} above, this yields an irreducible representation $\Psi:B_6\to \mathrm{PGL}_n(\mathbb C)$. For $n=3$ or $n=5$, there exists a lift $\tilde{\Psi}:B_6\to \mathrm{GL}_n(\mathbb C)$ by Lemma \ref{no lift} or \ref{lem:lift_braid}. For $n=4$, there also exists a lift by Lemma \ref{dim 4} since $\Psi(\sigma)$ is non-trivial, where $\sigma=(\sigma_2\cdots\sigma_5)^5$ (indeed, recall that the conical generators $s_1,\ldots,s_6$ of $\pi_1^{\mathrm{orb}}(S)$ are such that the image of $\bar{\rho}(s_i)$ in $\mathrm{PGL}_n(\mathbb C)$ is conjugate to $\Psi(\sigma)$ (see \ref{extension} for details); in particular, $\Psi(\sigma)$ is non-trivial, otherwise the image of $\mathrm{Im}(\bar{\rho})$ in $\mathrm{PGL}_n(\mathbb C)$ would be trivial). Note that $\tilde{\Psi}$ is still irreducible. 

By \cite{F96}, there is no irreducible representation $B_6\to \mathrm{GL}_3(\mathbb C)$ (see the beginning of Section 7, where the author writes that this is an immediate consequence of Corollary 18), which excludes the case $n=3$. 

Then, suppose that $n=4$. Define $H=\langle \sigma_2,\sigma_3,\sigma_4,\sigma_5\rangle\simeq B_5$. One can verify that, by Formanek's classification of irreducible representations $B_6\to \mathrm{GL}_4(\mathbb{C})$ in \cite{F96}, the restriction $\tilde{\Psi}_{\vert H}$ is still irreducible. Computations show that $\sigma$ belongs to the center of $H$, thus $\tilde{\Psi}(\sigma)$ is a multiple of $I_4$ by Schur's lemma, so $\Psi(\sigma)$ is trivial, contradiction. 

Finally, suppose that $n=5$. Recall that $\tilde{\Psi}$ is conjugate to the Burau representation $\rho_t$ by Corollary \ref{coformanek}. It follows from the proof of Lemma \ref{burau} that the eigenvalues of $\rho_t(\sigma)$ are $1$ with multiplicity $1$, and $(\zeta t)^5=-1$ with multiplicity $4$. But the projectivisation of $\bar{\rho}(s_i)$ is conjugate to $\Psi(\sigma)$ (as explained above). Hence, each $\bar{\rho}(s_i)$ is a pseudo-reflection, i.e. is of order 2 and satisfies $\mathrm{rank}(\bar{\rho}(s_i)-I)=1$, which contradicts Lemma \ref{scott}. \end{proof}

\paragraph{Proof of Theorem \ref{non existence}.}

\begin{proof}[Proof of Theorem \ref{non existence}]
There exists a flag $\lbrace 0\rbrace=V_0\subset V_1\subset\cdots\subset V_\ell=\mathbb C^n$ that is $\rho$-invariant and such that each quotient representation $\rho_i:\pi_1(S_2)\longrightarrow \mathrm{GL}(V_i/V_{i-1})$ induced by $\rho$ is irreducible. We proceed by induction. Suppose that $V_i\subset V$ has been constructed, and suppose that $V_i\neq V$. Consider the quotient representation $\pi_1(S_2)\to \mathrm{GL}(V/V_i)$ induced by $\rho$. Let $W$ be a non-zero subspace of $V/V_i$ that is invariant by this representation and that is of smallest dimension among such subspaces (possibly $W=V/V_i$). Then $W$ is irreducible since a non-zero proper invariant subspace of $W$ would have smaller dimension. Define $V_{i+1}\subset V$ as the preimage of $W$ by the quotient map $V\to V/V_i$. This subspace is preserved by $\mathrm{Im}(\rho)$ and strictly contains $V_i$, and $V_{i+1}/V_i\simeq W$ is irreducible.  Define $d_i=\mathrm{dim}(V_i/V_{i-1})$.

By the Jordan–Hölder theorem for modules (applied to representations viewed as \(\mathbb{C}[\pi_1(S_2)]\)-modules), the flag is unique in the following sense: if $\lbrace 0\rbrace=V'_0\subset V'_1\subset\cdots\subset V'_{\ell'}=\mathbb C^n$ is another such flag, then $\ell'=\ell$ and there exists a permutation $
\sigma\in \mathfrak{S}_{\ell}$ such that $V_i/V_{i-1}$ and $ V'_{\sigma(i)}/V'_{\sigma(i)-1}$ are isomorphic as $\pi_1(S_2)$-representations.

Uniqueness implies that, for every $\alpha\in\mathrm{Mod}(S_2)$, we have $\lbrace[\rho_1\circ\alpha],\ldots,[\rho_{\ell}\circ\alpha]\rbrace=\lbrace [\rho_1],\ldots,[\rho_{\ell}]\rbrace$. Thus the mapping class group of $S_2$ acts on the set $\lbrace [\rho_1],\ldots,[\rho_{\ell}]\rbrace$ by permutation. Therefore, each $[\rho_i]$ has finite orbit. Note that since $\mathrm{dim}(V)\leqslant 5$, there is at most one $i$ such that $d_i\geqslant 3$. If it exists, then $[\rho_i]$ is fixed, which contradicts Lemma \ref{do not exist}. So we have $d_i\in\lbrace 1,2\rbrace$ for every $i$. 

If $d_i=1$ then $\mathrm{Im}(\rho_i)$ is finite by Lemma 3.2 in \cite{BGMW}. The argument is easy so we reproduce it here: if $a_1,b_1,a_2,b_2$ denote the standard generators of $\pi_1(S_2)$, by considering the effect of Dehn twist along the curve underlying $a_1$ on the curve underlying $b_1$, we conclude that $\rho_i(a_1)$ must be torsion, and the same argument applies to $b_1,a_2,b_2$.

If $d_i=2$ then $\mathrm{Im}(\rho_i)$ is finite by Theorem A in \cite{BGMW}. More precisely, their theorem is stated when the target group is $\mathrm{SL}_2(\mathbb{C})$ but remains valid with $\mathrm{GL}_2(\mathbb{C})$. Indeed, take $\chi:\mathrm{GL}_2(\mathbb{C})\to \mathbb{C}^*$ such that $\chi^{-2}=\mathrm{det}$, then define $\theta_i:\pi_1(S_2)\to \mathrm{SL}_2(\mathbb{C})$ by $\theta_i(g)=\chi(\rho_i(g))\rho_i(g)$, so that $\mathrm{det}(\theta_i(g))=\chi(\rho_i(g))^2\mathrm{det}(\rho_i(g))=1$. The orbit of $[\theta_i]$ is still finite, so $\mathrm{Im}(\theta_i)$ is finite by \cite{BGMW}, so $\mathrm{Im}(\rho_i)$ is finite.

Now, define $N=\bigcap_i\ker(\rho_i)$. By definition, it means that for every $\gamma\in N$ and $v\in V_i$, there exists $w\in V_{i-1}$ such that $\rho(\gamma)v=v+w$. Therefore, in a basis adapted to the flag, every element of $\rho(N)$ is a block upper triangular matrix with 1 on the diagonal. Thus $\rho(N)$ is nilpotent. Finally, note that $N$ has finite index in $\mathrm{Im}(\rho)$ since each $\rho_i$ has finite image, hence $\mathrm{Im}(\rho)$ is virtually nilpotent.
\end{proof}

\subsubsection{Proof of Theorem \ref{unicité}}

\begin{proof}[Proof of Theorem \ref{unicité}]
Suppose that $\mathrm{Im}(\rho)$ is not virtually nilpotent, and let us prove that $\rho$ is then necessarily the representation that appears in Theorem \ref{irred}. 

Recall that $\mathrm{Isom}^+(\mathbb{H}_{\mathbb{C}}^n)\simeq \mathrm{PU}(1,n)$. We say that a subgroup $G$ of $\mathrm{PU}(1,n)$ is elementary if it preserves a finite set in $H_{\mathbb C}^{n}\cup \partial H_{\mathbb C}^{n}$. Equivalently, $G$ is elementary if and only if at least one of the following holds: $G$ fixes a point in $H_{\mathbb C}^{n}$ or fixes a point in $\partial H_{\mathbb C}^{n}$ or preserves a pair $P\subset \partial H_{\mathbb C}^{n}$ (possibly interchanging its two points).

\smallskip

\textbf{Case 1:} suppose that $\mathrm{Im}(\rho)$ is non-elementary. By (the proof of) Proposition 4.3 in \cite{BIM}, there exists a unique minimal $\mathrm{Im}(\rho)$-invariant subspace $X$ of $H_{\mathbb C}^{n}$ isometric to $H_{\mathbb C}^{r}$ for some $1\leqslant r \leqslant n$. Restriction to $X$ gives $\rho_X:\pi_1(S_2)\longrightarrow G:=\mathrm{PU}(1,r)$. Its image is still non-elementary since a finite invariant subset of $X\cup\partial X$ would also be a finite invariant subset of $H_{\mathbb C}^{n}\cup \partial H_{\mathbb C}^{n}$, and one can check that it is irreducible by minimality of $X$. Moreover, $[\rho_X]$ is fixed by $\mathrm{Mod}(S_2)$. Indeed, for every $\alpha\in \mathrm{Mod}(S_2)$, there exists $g_{\alpha}\in\mathrm{PU}(1,4)$ such that $\rho\circ \alpha
=\mathrm{ad}(g_{\alpha})\circ \rho$. Therefore $g_{\alpha}$ normalises $\mathrm{Im}(\rho)$. By unicity of $X$, we obtain $g_{\alpha}(X)=X$, so the restriction $h_{\alpha}$ of $g_{\alpha}$ to $X$ is an element of $\mathrm{PU}(1,r)$ satisfying $\rho_X\circ \alpha
=\mathrm{ad}(h_{\alpha})\circ \rho_X$.

Then, note that the centraliser of $H=\mathrm{Im}(\rho_X)$ in $\mathrm{PU}(1,r)$ is trivial. Indeed, let $g\in C_{G}(H)$. If $g$ is parabolic of hyperbolic, its set of boundary fixed points is $H$-invariant, contradicting non-elementarity of $H$. If $g$ is elliptic, $Y=\mathrm{Fix}_X(g)$ is a nonempty $H$-invariant subspace of $X$, so $Y=X$ by minimality of $X$, so $g=1$. 

Since $C_G(H)$ is trivial and $[\rho_X]$ is fixed, there exists an extension $\bar{\rho}_X:\pi_1^{\mathrm{orb}}(\mathcal{O})\to \mathrm{PU}(1,r)$ (see paragraph \ref{sphere} for a similar argument). Then, we define a representation $\Psi: B_6\to \mathrm{PU}(1,r)$ as in paragraph \ref{extension}. Note that $\mathrm{Im}(\Psi)$ is still irreducible and non-elementary. If $r=2$ or $r=3$, we find a contradiction as in the proof of Lemma \ref{do not exist}. If $r=4$, the representation $\rho$ is irreducible and we conclude by means of Theorem \ref{irred}. Finally, suppose that $r=1$. It is well known that $\mathrm{PU}(1,1)$ is isomorphic to $\mathrm{PSL}_2(\mathrm{R})$. Define $g_i=\Psi(\sigma_i)$, where $\sigma_1,\ldots,\sigma_5$ are the Artin generators of $B_6$. If one of the $g_i$ is trivial then $\mathrm{Im}(\Psi)$ is trivial since the $\sigma_i$ are conjugate, contradiction. If $g_1\neq 1$ then one can verify that the centraliser of $g_1$ is abelian, so $g_3,g_4$, which commute with $g_1$, pairwise commute. But $g_3g_4g_3=g_4g_3g_4$, so $g_3=g_4$, and the same argument gives $g_1=g_2=g_3=g_4=g_5$, so  $\mathrm{Im}(\Psi)\simeq\mathbb{Z}$, which contradicts non-elementarity.

\smallskip

\textbf{Case 2:} suppose that $\mathrm{Im}(\rho)$ is elementary. By Lemma \ref{lift} below, there exists an injective homomorphism $s:\mathrm{Im}(\rho)\to \mathrm U(1,4)\subset \mathrm{GL}_5(\mathbb C)$ such that, for every $g\in N_{\mathrm{PU}(1,4)}(\mathrm{Im}(\rho))$, there is a lift $\widehat g\in \mathrm{U}(1,4)$ such that $s\circ \mathrm{ad}(g)=\mathrm{ad}(\widehat g)\circ s$. This is sufficient to conclude. Indeed, for every $\alpha\in\mathrm{Mod}(S_2)$, there exists $g_{\alpha}\in\mathrm{PU}(1,4)$ such that $\rho\circ \alpha=\mathrm{ad}(g_{\alpha})\circ \rho$. This element $g_{\alpha}$ normalises $\mathrm{Im}(\rho)$, so there exists $\widehat g_{\alpha}\in\mathrm{U}(1,4)$ such that $s\circ \mathrm{ad}(g_{\alpha})=\mathrm{ad}(\widehat g_{\alpha})\circ s$, so $(s\circ \rho)\circ\alpha=s\circ \mathrm{ad}(g_{\alpha})\circ \rho=\mathrm{ad}(\widehat g_{\alpha})\circ (s\circ \rho)$, showing that $[s\circ \rho]$ is fixed. By Theorem \ref{non existence}, the image of $s\circ \rho$ is virtually nilpotent. Since $s$ is injective, $\mathrm{Im}(\rho)$ is virtually nilpotent as well, contradicting the hypothesis that $\mathrm{Im}(\rho)$ is not virtually nilpotent.
\end{proof}

\begin{lemme}\label{lift}
Let $n\geqslant 1$ be an integer and $p:\mathrm U(1,n)\longrightarrow\mathrm{PU}(1,n)$ be the projectivization map. There exists a map $s:\mathrm{PU}(1,n)\to\mathrm U(1,n)$ with the following properties:
\begin{enumerate}
    \item $p\circ s=\mathrm{id}$,
    \item for every elementary subgroup $H\subset \mathrm{PU}(1,n)$, $s_{\vert H}$ is an injective homomorphism,
    \item for every $g\in\mathrm{PU}(1,n)$ and every lift $\widehat g\in\mathrm U(1,n)$, $s_{\vert gHg^{-1}}\circ \mathrm{ad}(g)
   =\mathrm{ad}(\widehat g)\circ s_{\vert H}$.
   \end{enumerate}
In particular, for every elementary subgroup $H$, every $g\in N_{\mathrm{PU}(1,n)}(H)$ and every lift $\widehat g$ of $g$, the following holds: \[s_{\vert H}\circ \mathrm{ad}(g) =\mathrm{ad}(\widehat g)\circ s_{\vert H}.\]
\end{lemme}

\begin{proof}
We use the Hermitian $\langle v,v\rangle=-|v_0|^2+|v_1|^2+\cdots+|v_n|^2$. Recall that, in the projective model of $\mathbb{H}_{\mathbb{C}}^n$, a point is a complex line $[v]=\mathbb Cv$ with $v\neq 0$, an interior point corresponds to a line with $\langle v,v\rangle<0$ and a boundary point corresponds to a line with $\langle v,v\rangle=0$. 

By Brouwer fixed-point theorem, every $h\in\mathrm{PU}(1,n)$ fixes a point in $h$ fixes a point $x=[v]$ (with $v\neq 0$) in the closed complex hyperbolic ball $\mathbb{H}_{\mathbb{C}}^n\cup \partial\mathbb{H}_{\mathbb{C}}^n$. For any lift $A\in \mathrm{U}(1,n)$ of $h$, we have $[Av]=[v]$, so $Av=\lambda v$ for some $\lambda\in\mathbb C^*$. Write $\lambda=re^{i\theta}$ with $r>0$, $\theta\in\mathbb{R}$. Define $s(h)=e^{-i\theta}A$, so that $s(h)v=rv$. We claim that $s(h)$ is the unique lift of $h$ in $\mathrm{U}(1,n)$ that satisfies $s(h)v=rv$ for some $v\neq 0$ such that $\langle v,v\rangle\leqslant 0$ and $r>0$. 

Indeed, if $A$ is a lift of $h$ with this property, there exist $w\neq 0$ and $t>0$ such that $Aw=tw$ and $\langle w,w\rangle\leqslant 0$. Since $A$ and $s(h)$ are two lifts of $h$ in $\mathrm{U}(1,n)$, there exists $u\in\mathbb C^*$ such that $s(h)=uA$ and $|u|=1$. It follows that $Av=ru^{-1}v$. Note that $\langle v,w\rangle=\langle Av,Aw\rangle=ru^{-1}\bar{t}\langle v,w\rangle$. If $\langle v,w\rangle\neq 0$ then $ru^{-1}\bar{t}=1$. But $t$ is a real number, so this equality can be rewritten as $rt=u$. Since $rt>0$, it follows that $u=1$, so $s(h)=A$. If $\langle v,w\rangle=0$ then, since $\langle v,v\rangle\leqslant 0$ and $\langle w,w\rangle\leqslant 0$, the equality case of Cauchy-Schwarz inequality tells us that $v$ and $w$ are colinear, so $Av=tv$ and $s(h)v=tv=utv$, so $u=1$, therefore $s(h)=A$. 

Now, let $H$ be an elementary subgroup. Let us verify that $s_{\vert H}$ is a homomorphism: if $H$ fixes a point $[v]$ in the closed ball, with $\langle v,v\rangle\leqslant 0$, we have $s(h)v=r_hv$ for some $r_h>0$. Consequently $s(h)s(k)v=r_hr_kv$, so uniqueness gives $s(h)s(k)=s(hk)$. A similar argument using complex geometry works in the case where $H$ fixes a pair of points in the boundary. Note that the restriction of $p\circ s$ to $H$ is the identity of $H$, so $s$ is injective on $H$. Finally, the condition defining $s(h)$ is invariant under conjugation by a matrix in $U(1,n)$, which gives the third condition.\end{proof}

\section{Examples in genuses 1 and 0}\label{examples}

\subsection{Genus 1}\label{examplegenus1}

There are several sources of examples. We describe below two constructions.

\subsubsection{Construction 1}\label{dehn}

Let $\Gamma$ be a group. Suppose that $\Gamma$ is hyperbolic relative to a subgroup $P$. We shall use the following terminology: a subgroup of $\Gamma$ is \emph{parabolic} if it is contained in a conjugate of $P$, an element $\gamma$ is \emph{parabolic} if $\langle \gamma\rangle$ is parabolic, and \emph{loxodromic} if it is of infinite order and non parabolic. Every loxodromic element $\gamma\in\Gamma$ is contained in a maximal virtually cyclic subgroup $E_{\Gamma}(\gamma)$ of $\Gamma$ (see for instance \cite[Lemma 5.5]{OsinPeriph}), and two loxodromic elements $\gamma_1,\gamma_2$ are \emph{independent} if $E_{\Gamma}(\gamma_1)\cap E_{\Gamma}(\gamma_2)$ is finite. We will need the following well-known lemma.

\begin{lemme}\label{independent}Let $\Gamma$ be a group. Suppose that $\Gamma$ is hyperbolic relative to a subgroup $P$. Let $H$ be a subgroup of $\Gamma$. Suppose that $H$ contains an element $h$ of infinite order, and that $H$ is not parabolic nor virtually cyclic. Then $H$ contains two independent loxodromic elements.\end{lemme}

\begin{proof}
First, suppose that $h$ is parabolic. After conjugating if necessary, we can assume that $h$ belongs to $P$. Since $H$ is not contained in $P$, there exists $h'\in H$ that does not belong to $P$, and there exists an integer $n\geqslant 1$ such that $h^nh'$ is loxodromic by \cite[Lemma 3.4]{MO}. Hence, $H$ contains a loxodromic element $h_1$. Since $H$ is not virtually cyclic, there is an element $h''\in H$ that does not belong to $E_{\Gamma}(h_1)$. The element $h_2=h''h h''^{-1}$ is loxodromic, and one easily sees that $E_{\Gamma}(h_1)\cap E_{\Gamma}(h_2)$ is finite (otherwise, $h''$ would belong to $E_{\Gamma}(h_1)$).\end{proof}

The following lemma will be proved by means of group theoretic Dehn filling of $\Gamma$.

\begin{lemme}\label{Dehn_filling}
Let $\Gamma$ be a group. Suppose that $\Gamma$ is hyperbolic relative to a subgroup $P$, and that $P$ is residually finite. Let $H$ be a subgroup of $\Gamma$. Suppose that $H$ is not parabolic nor virtually cyclic. Then there exists a quotient map $\Gamma\overset{\pi}{\rightarrow} G$ onto a non-elementary hyperbolic group $G$ such that $\pi(H)$ is non-elementary. 
\end{lemme}

\begin{rque}
Moreover, given an element $h\in H$ of infinite order, we can ensure that $\pi(h)$ has infinite order in $\pi(H)$ provided that one of the following two conditions hold: $h$ is loxodromic, or $h$ belongs to (a conjugate of) $P$ and $P$ has a virtually cyclic infinite quotient in which the image of $h$ has infinite order.
\end{rque}

\begin{proof}
Set $P_0=P$. By Lemma \ref{independent}, $H$ contains two independent loxodromic elements $h_1$ and $h_2$. Each $h_i$ is contained in a unique maximal elementary subgroup $P_i=E_{\Gamma}(\gamma_i)$ of $\Gamma$, and $\Gamma$ is hyperbolic relative to $\lbrace P_0,P_1,P_2\rbrace$ by Lemma 5.5 in \cite{OsinPeriph}. By Theorem 1.1 in \cite{OsinPeriph}, there exists a finite subset $\mathcal{F}\subset \Gamma\setminus \lbrace 1\rbrace$ such that, for every collection $\lbrace N_0,N_1,N_2\rbrace$ where $N_i$ is a normal subgroup of $P_i$ such that $N_i\cap \mathcal{F}=\varnothing$, the natural morphism $P_i/N_i\rightarrow G=\Gamma/\langle\langle N_1\cup N_2 \cup N_2\rangle\rangle$ is injective (where $\langle\langle N_1\cup N_2 \cup N_2\rangle\rangle$ denotes the normal closure of $N_0\cup N_1\cup N_2$ in $\Gamma$) and $G$ is hyperbolic relative to $\lbrace P_0/N_0,P_1/N_1,P_2/N_2\rbrace$. Set $N_1=N_2=\lbrace 1\rbrace$ and take for $N_0$ a normal subgroup of $P_0$ of finite index such that $N_0\cap \mathcal{F}=\varnothing$ (such a subgroup exists since, by assumption, $P$ is residually finite). 

The group $G$ is hyperbolic relative to hyperbolic subgroups (since each $P_i/N_i$ is virtually cyclic (finite or infinite)), therefore $G$ is itself hyperbolic (see Corollary 1.2 in \cite{OsinPeriph}). Moreover, by Lemma 5.7 in \cite{OsinPeriph}, the images $g_1,g_2$ of $h_1,h_2$ in $G$ generate a non-elementary subgroup of $G$.

Last, let us explain how to prove the result stated in the remark:
\begin{itemize}
    \item if $h$ is loxodromic, one can simply take $h_1=h$ in the above proof;
    \item if $h$ is parabolic, one can assume that $h$ belongs to $P_0$ and take for $N_0$ a subgroup of $P_0$ such that $P_0/N_0$ is virtually cyclic infinite and such that the image of $h$ in $P_0/N_0$ has infinite order (such a subgroup $N_0$ exists by assumption).
\end{itemize}
Note that the image of $h$ in $G$ has infinite order by construction.
\end{proof}

\begin{te}\label{exemple en genre 1}
There exist a non-elementary hyperbolic group $G$ and a morphism $\varphi : \pi_1(S_{1,1})\rightarrow G$ such that the following three properties hold:
\begin{enumerate}
    \item $\mathrm{Im}(\varphi)$ is non-elementary (i.e., contains a subgroup isomorphic to a non-abelian free group);
    \item the conjugacy class of $\psi$ is a fixed point under the action of the modular group $\mathrm{Mod}(S_{1,1})$ by precomposition;
    \item for every simple closed curve $\gamma$, including the boundary curve, $\varphi(\gamma)$ has finite order.
\end{enumerate}
\end{te}

\begin{rque}\label{Rhyp}
In the proof below, the homomorphism $\psi$ is obtained as the composition of a homomorphism $\varphi:\pi_1(S_{1,1})\rightarrow \Gamma$, where $\Gamma$ is relatively hyperbolic, with an epimorphism $\pi:\Gamma\rightarrow G$. The homomorphism $\varphi$ satisfies the three conditions above, except that the image of the boundary curve has infinite order (which is not possible when the target group is hyperbolic, by Theorem \ref{TE_implique_FTE}).
\end{rque}

\begin{proof}
Set $w=e^{2i\pi/3}$ and consider the following matrices in $\mathrm{GL}_3(\mathbb{C})$ (found using Fock and Goncharov's coordinates):

\[
A=\left(
\begin{array}{ccc}
0 & 0 & w   \\
0 & -1 & 0   \\
\bar{w} & 0 & 2w+1 
\end{array}
\right) \ \  \text{ and } \ \ B=\left(
\begin{array}{ccc}
1 & \bar{w} & \bar{w}   \\
-w & 0 & w   \\
w & -\bar{w} & 1 
\end{array}
\right).
\]

\smallskip

These matrices have the following property: the pair $(A,B)$ is conjugate to $(AB,B)$ and to $(A,w^2BA)$. Therefore, when $A,B$ are viewed as matrices of $\mathrm{PGL}_3(\mathbb{C})$, the pair $(A,B)$ is conjugate to $(AB,B)$ and to $(A,BA)$. Moreover, $A$ and $B$ have order 6. Let us define a morphism $\psi : F_2=\langle a,b\rangle\rightarrow \mathrm{PGL}_3(\mathbb{C})$ by $\psi(a)=A$ and $\psi(b)=B$. The free group $F_2$ can be viewed as the fundamental group of the torus with one boundary component, $S_{1,1}$. The modular group $\mathrm{Mod}(S_{1,1})$ being generated by the Dehn twists $\tau_a:a,b\mapsto a,ba$ and $\tau_b:a,b\mapsto ab,b$, the conjugacy class of $\psi$ is a fixed point for the action of $\mathrm{Mod}(S_{1,1})$ by precomposition. Moreover, every simple closed curve $\gamma$ that is not parallel to the boundary curve $[a,b]$ is in the orbit of $a$ under $\mathrm{Mod}(S_{1,1})$, and thus $\psi(\gamma)$ is conjugate to $A$ (and hence has order 6). However, a calculation shows that the image $[A,B]$ of the boundary curve is of infinite order:

\[
ABA^{-1}B^{-1}=\left(
\begin{array}{ccc}
\bar{w} & 0 & 0  \\
0 & \bar{w} & 0   \\
2i\sqrt{3} & 0 & \bar{w} 
\end{array}
\right).
\]

\smallskip

We need to understand the image $H$ of this morphism $\psi$. Alex Casella proved in his PhD thesis \cite{CasellaThesis,Casella} that $H$ is conjugate to a subgroup of the Eisenstein-Picard modular group $\Gamma= \mathrm{PU}(2,1,\mathbb{Z}[w])$ (that is, the subgroup of $\mathrm{PU}(2,1)$ with entries in $\mathbb{Z}[w]$), see Lemma 15 in \cite{CasellaThesis}. This group $\Gamma$ is a non-uniform lattice in $\mathrm{PU}(2,1)$, and thus is hyperbolic relative to its cusp subgroups. In fact, the quotient $\mathbb{H}_{\mathbb{C}}^2/\Gamma$ is a one-cusped complex hyperbolic 2-orbifold (of finite volume), and thus $\Gamma$ is hyperbolic relative to its unique cusp subgroup $P$, which is virtually $\mathbb{Z}^3$. More precisely, Falbel and Parker proved that $P$ fits into a short exact sequence \[1\rightarrow \mathbb{Z}\rightarrow P\overset{f}{\rightarrow} \Delta(2,3,6)\rightarrow 1\]where $\Delta(2,3,6)$ denotes a triangle group (see Proposition 3.1 in \cite{FP}), and that it admits a presentation of the form $\langle x,y \ \vert \ x^3=y^2, \ (xy^{-1})^6=1\rangle$ (see Proposition 3.4), where $x^3$ is central of infinite order (indeed, $x^3y^{-1}=y$, so $yx^3y^{-1}=y^2=x^3$). Equation (9) in the proof of Proposition 3.2 in \cite{FP} shows that $x^3$ is conjugate to $ABA^{-1}B^{-1}$ (indeed, denoting by $(e_1,e_2,e_3)$ the canonical basis of $\mathbb{C}^3$, the matrix of $ABA^{-1}B^{-1}$ in the basis $(2we_3,e_2,e_1)$ is equal to $\bar{w}$ times the matrix appearing in equation (9) in \cite{FP}, and thus the matrices coincide in $\mathrm{PGL}_3(\mathbb{C})$). It is important to note that the image of $x$ in any virtually cyclic quotient of $P$ must be of finite order (indeed, for any morphism $\psi : P\rightarrow Z$ with $Z\simeq \mathbb{Z}$ or $Z\simeq D_{\infty}$, the relation $(xy^{-1})^6=1$ forces $\psi(x)=\psi(y)$, and the relation $x^3=y^2$ implies $\psi(x)=\psi(y)=1$).

Let us verify that $H$ is not parabolic nor virtually cyclic. First, let us prove that $H$ is not parabolic in $\Gamma$. Suppose towards a contradiction that $H$ is contained in a conjugate of $P$. Recall that $A,B\in H$ have order 6 and that $AB$ has order 6 as well, thus the elements $f(A)$ and $f(B)$ have order 6 in the triangle group $\Delta(2,3,6)$, and so they generate the same cyclic subgroup of order 6. It follows that either $f(A)=f(B)$ or $f(A)=f(B)^{-1}$, and in each case, this contradicts the fact that $f(AB)$ has order 6. Hence, $H$ is not parabolic. Then, note that $H$ is not virtually cyclic: indeed, it cannot map onto $\mathbb{Z}$ since it is generated by $A,B$, which have finite order, and it cannot map onto $D_{\infty}$ since, moreover, $AB$ has finite order. 

By Lemmas \ref{independent} and \ref{Dehn_filling}, there exists a quotient map $\Gamma\overset{\pi}{\rightarrow} G$ onto a non-elementary hyperbolic group $G$ such that $\pi(H)$ is non-elementary. Note that $\pi([A,B])$ has finite order since, as observed above, $[A,B]$ belongs to the parabolic subgroup and has finite order in any virtually cyclic quotient of $P$ (and thus the remark following Lemma \ref{Dehn_filling} cannot be applied to $h=[A,B]$). Hence, the morphism $\varphi=\pi\circ \psi$ has the desired properties.\end{proof}

\begin{rque}
Recall that Zelmanov has conjectured that, for $n\geqslant 3$, the image of any totally elliptic homomorphism $\rho : F_n\rightarrow \mathrm{GL}_r(\mathbb{C})$ is virtually solvable. The construction above shows that the result cannot be true in $F_2$, as primitive elements of $F_2$ correspond to simple closed curves when $F_2$ is viewed as the fundamental group of $S_{1,1}$.
\end{rque}

\subsubsection{Construction 2}\label{residually}

Consider the point pushing $\mathcal{P}$ from $\pi_1(S_{1,1})$ to $\mathrm{Mod}(S_{1,2})$. Let $H$ denote the image of $\mathcal{P}$. This group contains two independent pseudo Anosov $f_1,f_2$ (see for instance Theorem 1.1 in \cite{Dowdall}). By \cite{Fujiwara1,Fujiwara2}, sufficiently high
powers of $h_1,h_2$ generated a convex-cocompact subgroup $Q$ of $\mathrm{Mod}(S_{1,2})$, and Proposition 5.12 in \cite{DHS} tells us that the quotient map $\psi_K:\mathrm{Mod}(S_{1,2})\rightarrow \mathrm{Mod}(S_{1,2})/DT_K$ (where $DT_K$ denotes the normal subgroup generated by all $K$th powers of Dehn twists) is injective on $Q$ for $K$ large enough, and by Theorem 5.8 in \cite{DHS} the quotient $\mathrm{Mod}(S_{1,2})/DT_K$ is non-elementary hyperbolic. Since every simple closed curve on $S_{1,1}$ is mapped by $\mathcal{P}$ to a product of commuting Dehn twists, the morphism $\psi_K\circ \mathcal{P}$ maps any simple closed curve to an element of finite order, but its image is non-elementary. Note that \cite{DHS} only applies to $\mathrm{Mod}(S_{g,n})$ with $3g-3+n\leqslant 2$, and thus to $\pi(S_{g,n})$ with $3g-3+n\leqslant 1$. 

By \cite{BHMS}, such a construction would still work if we knew that sufficiently many hyperbolic groups are residually finite.

It should also be noted that it is proved in \cite{CoulonSistoWilton} that the quotient $Q$ of $\pi_1(S_g)$ by the subgroup normally generated by the $N$th powers of the simple closed curves, for suitable sufficiently large $N$, is acylindrically hyperbolic and contains $F_2$ (see also \cite{AF19}). However, the authors also prove that this group is not hyperbolic. The next question would be to determine whether $Q$ has a non-elementary hyperbolic quotient.

\subsection{Genus 0}\label{genus 0}

\subsubsection{A totally elliptic homomorphism}

In \cite{DTho}, the authors introduce a special kind of representations of the punctured sphere that take values in $\mathrm{PSL}_2(\mathbb{R})$. These representations are called DT-representations. Lemma 3.5 in \cite{DTho} (see also paragraph 2.2 and Lemma 2.8 in \cite{BM}) shows that these representations send every simple closed curve, including every boundary curve, to an elliptic element. Every such representation has image containing $F_2$. Some, but not all, have a discrete image, in which case every simple closed curve is sent to an element of finite order. Explicit examples appear in \cite{BM}. For example, Lemma 4.7 in \cite{BM} with $\alpha=\left(\frac{4\pi}{3},\frac{4\pi}{3},
\frac{12\pi}{7},\frac{12\pi}{7}\right)$ gives the following result.

\begin{lemme}
There exists a totally elliptic epimorphism $\rho:\pi_1(S_{0,4})\rightarrow D(2,3,7)
=\langle x,y\mid x^2=y^3=(xy)^7=1\rangle$. 
\end{lemme}

\begin{rque}
Note that, by Section \ref{1}, $\rho$ is $\mathrm{Mod}$-finite.
\end{rque}

\subsubsection{A $\mathrm{Mod}$-finite but non totally elliptic homomorphism}

Then, consider the homomorphism $\rho_{\theta}:\pi_1(S_{0,4})=\langle c_1,c_2,c_3,c_4 \ \vert \ c_1c_2c_3c_4=1\rangle\rightarrow \mathrm{SL}_2(\mathbb{R})$ defined in paragrah 3.7 in \cite{BM}. A rapid computation shows that \[
\rho_\theta(c_2c_3)=
\begin{pmatrix}1&4\\0&1\end{pmatrix}.
\]Hence, $\rho_\theta(c_2c_3)$ has infinite order, but $c_2c_3$ is not boundary parallel, so $\rho_{\theta}$ is not totally elliptic. By Lemma 3.18, for $\theta\in (0,2\pi)$, $\rho_{\theta}$ is $\mathrm{Mod}$-finite if and only if $\theta$ belongs to $\mathbb{Q}\pi$. For $\theta=2\pi/3$, the image of $\rho_{\theta}$ is the subgroup of $\mathrm{SL}_2(\mathbb{R})$ generated by the following four matrices, with $C_i=\rho(c_i)$:
\[C_1=\begin{pmatrix}1&-1\\0&1\end{pmatrix}, \  C_2=\begin{pmatrix}2&-1\\1&0\end{pmatrix}, \ C_3=\begin{pmatrix}0&1\\-1&-2\end{pmatrix}, \ C_4=\begin{pmatrix}1&-3\\0&1\end{pmatrix}.\]
As well known, $\mathrm{SL}_2(\mathbb{Z})$ is generated by the following two matrices:\[A=\begin{pmatrix}1&1\\0&1\end{pmatrix} \ \text{ and } \ B=\begin{pmatrix}0&-1\\1&0\end{pmatrix}.\]
Note that $A=C_1^{-1}$, $B=C_1^{2}C_2$ and $C_4=A^{-3}$. Since $c_1,c_2,c_4$ generate $\pi_1(S_{0,4})$, it follows that $\mathrm{Im}(\rho)=\mathrm{SL}_2(\mathbb{Z})$, which is virtually free (it has subgroup of index 12 isomorphic to $F_2$), hence hyperbolic. This proves the following result.

\begin{lemme}\label{2pisurtrois}
The epimorphism $\rho_{2\pi/3}:\pi_1(S_{0,4})\rightarrow \mathrm{SL}_2(\mathbb{Z})$ is $\mathrm{Mod}$-finite but not totally elliptic. 
\end{lemme}

Another example of such a homomorphism can be deduced from \cite{LeFils}. Embed $\pi_1(S_2)=\langle a_1,b_1,a_2,b_2 \ \vert \ [a_1,b_1][a_2,b_2]=1\rangle$ into the orbifold group $G=\langle c_1,...,c_6 \ \vert \ c_1\cdots c_6=1, \ c_i^2=1\rangle$ by mapping $a_1$ to $c_1c_2$, $b_1$ to $c_3c_2$, $a_2$ to $c_4c_5$ and $b_2$ to $c_6c_5$. Embed $\pi_1(S_{0,4})=\langle a,b,c,d \ \vert \ abcd=1\rangle$ in $\pi_1(S_2)$ via $(a,b,c,d)\mapsto (c_1c_2, c_3(c_1c_2)c_3,c_4(c_5c_6)c_4,c_5c_6)$. Consider the quotient $Q_i$ of $G$ obtained by killing $c_i$, and let $\rho:\pi_1(S_{0,4})\rightarrow Q_i$. Then $[\rho_i]$ is $\mathrm{Mod}$-finite if and only if $i\in\lbrace 3,4\rbrace$ (in which case the orbit under $\mathrm{Mod}$ is of size 2). Note that for $i\in\lbrace 3,4\rbrace$, we have $\rho(ab)=(c_1c_2)^2$ or $\rho(cd)=(c_5c_6)^2$, so $\rho_i$ is not totally elliptic. Hence, the following result holds.

\begin{lemme}\label{rho_i}
For $i\in\lbrace 3,4\rbrace$, the homomorphism $\rho_{i}:\pi_1(S_{0,4})\rightarrow Q_i$ is $\mathrm{Mod}$-finite but not totally elliptic. 
\end{lemme}

\renewcommand{\refname}{Bibliography}
\bibliographystyle{alpha}
\bibliography{biblio}

@article{BIM,
 author = {Burger, M. and Iozzi, A. and Monod, N.},
 title = {Equivariant embeddings of trees into hyperbolic spaces},
 fjournal = {IMRN. International Mathematics Research Notices},
 journal = {Int. Math. Res. Not.},
 issn = {1073-7928},
 volume = {2005},
 number = {22},
 pages = {1331--1369},
 year = {2005},
 language = {English},
 doi = {10.1155/IMRN.2005.1331},
 zbMATH = {2211574},
 Zbl = {1077.22005}
}

@article{Scott,
 author = {Scott, L.},
 title = {Matrices and cohomology},
 fjournal = {Annals of Mathematics. Second Series},
 journal = {Ann. Math. (2)},
 issn = {0003-486X},
 volume = {105},
 pages = {473--492},
 year = {1977},
 language = {English},
 doi = {10.2307/1970920},
 zbMATH = {3620154},
 Zbl = {0399.20047}
}

@article{LR,
 author = {Larsen, M. and Rowell, E.},
 title = {Unitary braid representations with finite image.},
 fjournal = {Algebraic \& Geometric Topology},
 journal = {Algebr. Geom. Topol.},
 issn = {1472-2747},
 volume = {8},
 number = {4},
 pages = {2063--2079},
 year = {2008},
 language = {English},
 doi = {10.2140/agt.2008.8.2063},
 zbMATH = {5530555},
 Zbl = {1187.20047}
}

@book{Oshima,
 author = {Oshima, T.},
 title = {Fractional calculus of {Weyl} algebra and {Fuchsian} differential equations},
 fseries = {MSJ Memoirs},
 series = {MSJ Mem.},
 issn = {2189-1494},
 volume = {28},
 isbn = {978-4-86497-016-7},
 year = {2012},
 publisher = {Tokyo: Mathematical Society of Japan},
 language = {English},
 doi = {10.2969/msjmemoirs/028010000},
 url = {projecteuclid.org/euclid.msjm/1413220558},
 zbMATH = {6114692},
 Zbl = {1269.34003}
}

@article{Veech,
  author  = {Veech, W.},
  title   = {Flat surfaces},
  journal = {American Journal of Mathematics},
  year    = {1993},
  volume  = {115},
  number  = {3},
  pages   = {589--689},
  doi     = {10.2307/2375075},
  url     = {https://doi.org/10.2307/2375075}
}

@article{DM,
  author  = {Deligne, P. and Mostow, G.},
  title   = {Monodromy of hypergeometric functions and non-lattice integral monodromy},
  journal = {Publications Math{\'e}matiques de l'IH{\'E}S},
  year    = {1986},
  volume  = {63},
  pages   = {5--89},
  doi     = {10.1007/BF02831622},
  url     = {https://doi.org/10.1007/BF02831622}
}

@article{Mostow,
  author  = {Mostow, G.},
  title   = {On discontinuous action of monodromy groups on the complex {$n$}-ball},
  journal = {Journal of the American Mathematical Society},
  year    = {1988},
  volume  = {1},
  number  = {3},
  pages   = {555--586},
  doi     = {10.1090/S0894-0347-1988-0932662-7},
  url     = {https://doi.org/10.1090/S0894-0347-1988-0932662-7}
}

@article{Deraux,
  author  = {Deraux, M.},
  title   = {Forgetful maps between {Deligne--Mostow} ball quotients},
  journal = {Geometriae Dedicata},
  year    = {2011},
  volume  = {150},
  pages   = {377--389},
  doi     = {10.1007/s10711-010-9511-x},
  url     = {https://doi.org/10.1007/s10711-010-9511-x}
}

@article{MO,
  author  = {Minasyan, A. and Osin, D.},
  title   = {Normal automorphisms of relatively hyperbolic groups},
  journal = {Transactions of the American Mathematical Society},
  year    = {2010},
  volume  = {362},
  number  = {11},
  pages   = {6079--6103},
  doi     = {10.1090/S0002-9947-2010-05067-6},
  url     = {https://doi.org/10.1090/S0002-9947-2010-05067-6}
}

@article{Mar,
 author = {Margalit, D. and McCammond, J.},
 title = {Geometric presentations for the pure braid group.},
 fjournal = {Journal of Knot Theory and its Ramifications},
 journal = {J. Knot Theory Ramifications},
 issn = {0218-2165},
 volume = {18},
 number = {1},
 pages = {1--20},
 year = {2009},
 language = {English},
 doi = {10.1142/S0218216509006859},
 zbMATH = {5523695},
 Zbl = {1187.20048}
}

@article{OsinPeriph,
  author  = {Osin, D.},
  title   = {Peripheral fillings of relatively hyperbolic groups},
  journal = {Inventiones Mathematicae},
  year    = {2007},
  volume  = {167},
  number  = {2},
  pages   = {295--326},
  doi     = {10.1007/s00222-006-0012-3},
  url     = {https://doi.org/10.1007/s00222-006-0012-3}
}

@phdthesis{CasellaThesis,
  author = {Casella, A.},
  title  = {Branched {CR} structures on once-punctured torus bundles},
  school = {The University of Sydney},
  year   = {2018},
  url    = {https://hdl.handle.net/2123/18727}
}

@article{Casella,
  author  = {Casella, A.},
  title   = {Branched {Cauchy--Riemann} structures on once-punctured torus bundles},
  journal = {Asian Journal of Mathematics},
  year    = {2022},
  volume  = {26},
  number  = {6},
  pages   = {777--808},
  doi     = {10.4310/AJM.2022.v26.n6.a2},
  url     = {https://doi.org/10.4310/AJM.2022.v26.n6.a2}
}

@article{FP,
  author  = {Falbel, E. and Parker, J.},
  title   = {The geometry of the {Eisenstein--Picard} modular group},
  journal = {Duke Mathematical Journal},
  year    = {2006},
  volume  = {131},
  number  = {2},
  pages   = {249--289},
  doi     = {10.1215/S0012-7094-06-13123-X},
  url     = {https://doi.org/10.1215/S0012-7094-06-13123-X}
}

@incollection{Fujiwara1,
  author    = {Fujiwara, K.},
  title     = {Subgroups generated by two pseudo-{Anosov} elements in a mapping class group. {I}. {Uniform} exponential growth},
  booktitle = {Groups of Diffeomorphisms: In honor of {Shigeyuki Morita} on the occasion of his 60th birthday},
  series    = {Advanced Studies in Pure Mathematics},
  volume    = {52},
  publisher = {Mathematical Society of Japan},
  address   = {Tokyo},
  year      = {2008},
  pages     = {283--296},
  doi       = {10.2969/aspm/05210283},
  url       = {https://doi.org/10.2969/aspm/05210283}
}

@misc{LLL,
 author = {Y. Lam and A. Landesman and D. Litt},
 title = {Finite braid group orbits on {$\mathrm{SL}_2$}-character varieties},
 year = {2023},
 howpublished = {Preprint, {arXiv}:2308.01376},
 url = {https://arxiv.org/abs/2308.01376},
 arXiv = {arXiv:2308.01376}
}

@article{Fujiwara2,
  author  = {Fujiwara, K.},
  title   = {Subgroups generated by two pseudo-{Anosov} elements in a mapping class group. {II}. {Uniform} bound on exponents},
  journal = {Transactions of the American Mathematical Society},
  year    = {2015},
  volume  = {367},
  number  = {6},
  pages   = {4377--4405},
  doi     = {10.1090/S0002-9947-2014-06292-2},
  url     = {https://doi.org/10.1090/S0002-9947-2014-06292-2}
}

@article{Dowdall,
  author  = {Dowdall, S.},
  title   = {Dilatation versus self-intersection number for point-pushing pseudo-{Anosov} homeomorphisms},
  journal = {Journal of Topology},
  year    = {2011},
  volume  = {4},
  number  = {4},
  pages   = {942--984},
  doi     = {10.1112/jtopol/jtr023},
  url     = {https://doi.org/10.1112/jtopol/jtr023}
}

@misc{DMToledo,
  author        = {Deroin, B. and March{\'e}, J.},
  title         = {{Toledo} invariants of {Topological Quantum Field Theories}},
  year          = {2022},
  eprint        = {2207.09952},
  archivePrefix = {arXiv},
  primaryClass  = {math.GT},
  note          = {Preprint},
  doi           = {10.48550/arXiv.2207.09952},
  url           = {https://arxiv.org/abs/2207.09952}
}

@misc{CoulonSistoWilton,
  author        = {Coulon, R. and Sisto, A. and Wilton, H.},
  title         = {Power quotients of surface groups and mapping class groups},
  year          = {2025},
  eprint        = {2507.13701},
  archivePrefix = {arXiv},
  primaryClass  = {math.GR},
  note          = {Preprint},
  doi           = {10.48550/arXiv.2507.13701},
  url           = {https://arxiv.org/abs/2507.13701}
}

@article{BHMS,
  author  = {Behrstock, J. and Hagen, M. and Martin, A. and Sisto, A.},
  title   = {A combinatorial take on hierarchical hyperbolicity and applications to quotients of mapping class groups},
  journal = {Journal of Topology},
  year    = {2024},
  volume  = {17},
  number  = {3},
  pages   = {e12351},
  doi     = {10.1112/topo.12351},
  url     = {https://doi.org/10.1112/topo.12351}
}

@article{DHS,
  author  = {Dahmani, F. and Hagen, M. and Sisto, A.},
  title   = {{Dehn} filling {Dehn} twists},
  journal = {Proceedings of the Royal Society of Edinburgh Section A: Mathematics},
  year    = {2021},
  volume  = {151},
  number  = {1},
  pages   = {28--51},
  doi     = {10.1017/prm.2020.1},
  url     = {https://doi.org/10.1017/prm.2020.1}
}

@article{LeFils,
  author  = {Le Fils, T.},
  title   = {Pentagon representations and complex projective structures on closed surfaces},
  journal = {Annales de l'Institut Fourier},
  year    = {2023},
  volume  = {73},
  number  = {1},
  pages   = {423--445},
  doi     = {10.5802/aif.3528},
  url     = {https://doi.org/10.5802/aif.3528}
}

@article{BKMS,
 author = {Biswas, I. and Koberda, T. and Mj, M. and Santharoubane, R.},
 title = {Representations of surface groups with finite mapping class group orbits},
 fjournal = {The New York Journal of Mathematics},
 journal = {New York J. Math.},
 issn = {1076-9803},
 volume = {24},
 pages = {241--250},
 year = {2018},
 language = {English},
 url = {nyjm.albany.edu/j/2018/24-13.html},
 zbMATH = {6860061},
 Zbl = {1394.57013}
}

@incollection{Zelmanov,
 author = {Zelmanov, E.},
 title = {On some open problems related to the restricted {Burnside} problem},
 booktitle = {Recent progress in algebra. Proceedings of an international conference, KAIST, Taejon, South Korea, August 11--15, 1997},
 isbn = {0-8218-0972-5},
 pages = {237--243},
 year = {1999},
 publisher = {Providence, RI: American Mathematical Society},
 language = {English},
 zbMATH = {1254208},
 Zbl = {0936.20035}
}

@article{DT,
 author = {Dunfield, N. and Thurston, W.},
 title = {Finite covers of random 3-manifolds},
 fjournal = {Inventiones Mathematicae},
 journal = {Invent. Math.},
 issn = {0020-9910},
 volume = {166},
 number = {3},
 pages = {457--521},
 year = {2006},
 language = {English},
 doi = {10.1007/s00222-006-0001-6},
 zbMATH = {5118874},
 Zbl = {1111.57013}
}

@article{Mir,
 author = {Mirzakhani, M.},
 title = {Growth of the number of simple closed geodesics on hyperbolic surfaces},
 fjournal = {Annals of Mathematics. Second Series},
 journal = {Ann. Math. (2)},
 issn = {0003-486X},
 volume = {168},
 number = {1},
 pages = {97--125},
 year = {2008},
 language = {English},
 doi = {10.4007/annals.2008.168.97},
 url = {annals.math.princeton.edu/annals/2008/168-1/p03.xhtml},
 zbMATH = {5578717},
 Zbl = {1177.37036}
}

@article{Riv,
 author = {Rivin, I.},
 title = {Simple curves on surfaces},
 fjournal = {Geometriae Dedicata},
 journal = {Geom. Dedicata},
 issn = {0046-5755},
 volume = {87},
 number = {1-3},
 pages = {345--360},
 year = {2001},
 language = {English},
 doi = {10.1023/A:1012010721583},
 zbMATH = {1703294},
 Zbl = {1002.53027}
}

@article{Dlugie,
 author = {Dlugie, E.},
 title = {The {Burau} representation and shapes of polyhedra},
 fjournal = {Algebraic \& Geometric Topology},
 journal = {Algebr. Geom. Topol.},
 issn = {1472-2747},
 volume = {24},
 number = {5},
 pages = {2787--2805},
 year = {2024},
 language = {English},
 doi = {10.2140/agt.2024.24.2787},
 zbMATH = {7922370},
 Zbl = {1552.20171}
}

@article{BGMW,
 author = {Biswas, I. and Gupta, S. and Mj, M. and Whang, J.},
 title = {Surface group representations in {{\(\mathrm{SL}_2(\mathbb{C})\)}} with finite mapping class orbits},
 fjournal = {Geometry \& Topology},
 journal = {Geom. Topol.},
 issn = {1465-3060},
 volume = {26},
 number = {2},
 pages = {679--719},
 year = {2022},
 language = {English},
 doi = {10.2140/gt.2022.26.679},
 zbMATH = {7566082},
 Zbl = {1500.57020}
}

@article{LT,
 author = {Lisovyy, O. and Tykhyy, Y.},
 title = {Algebraic solutions of the sixth {Painlev{\'e}} equation},
 fjournal = {Journal of Geometry and Physics},
 journal = {J. Geom. Phys.},
 issn = {0393-0440},
 volume = {85},
 pages = {124--163},
 year = {2014},
 language = {English},
 doi = {10.1016/j.geomphys.2014.05.010},
 zbMATH = {6342413},
 Zbl = {1307.34135}
}

@misc{AG,
      title={Cosets with constant characteristic polynomial}, 
      author={N. Avni and T. Gelander},
      year={2026},
      eprint={2609.27204},
      archivePrefix={arXiv},
      primaryClass={math.GR},
      url={https://arxiv.org/abs/2609.27204}, 
}

@misc{CDM,
      title={Rigidity of the dynamics of ${{\rm Aut}}({\mathsf{F}}_n)$ on representations into a compact group}, 
      author={S. Cantat and C. Dupont and F. Martin-Baillon},
      year={2026},
      eprint={2603.09456},
      archivePrefix={arXiv},
      primaryClass={math.DS},
      url={https://arxiv.org/abs/2603.09456}, 
}

@article{Kapo,
 author = {Kapovich, M.},
 title = {Representations of polygons of finite groups.},
 fjournal = {Geometry \& Topology},
 journal = {Geom. Topol.},
 issn = {1465-3060},
 volume = {9},
 pages = {1915--1951},
 year = {2005},
 language = {English},
 doi = {10.2140/gt.2005.9.1915},
 url = {https://eudml.org/doc/129996},
 zbMATH = {5002573},
 Zbl = {1163.20029}
}

@article{OpenAI2026,
  author  = {{OpenAI}},
  title   = {A torsion-free hyperbolic group that is not residually finite},
  year    = {2026},
  month   = sep,
  note    = {Preprint},
}

@article{TT23,
 author = {Tholozan, N. and Tsouvalas, K.},
 title = {Linearity and indiscreteness of amalgamated products of hyperbolic groups},
 fjournal = {IMRN. International Mathematics Research Notices},
 journal = {Int. Math. Res. Not.},
 issn = {1073-7928},
 volume = {2023},
 number = {24},
 pages = {21290--21319},
 year = {2023},
 language = {English},
 doi = {10.1093/imrn/rnac302},
 zbMATH = {7805883},
 Zbl = {1535.20230}
}

@article{Tsou,
 author = {Canary, R. and Stover, M. and Tsouvalas, K.},
 title = {New nonlinear hyperbolic groups},
 fjournal = {Bulletin of the London Mathematical Society},
 journal = {Bull. Lond. Math. Soc.},
 issn = {0024-6093},
 volume = {51},
 number = {3},
 pages = {547--553},
 year = {2019},
 language = {English},
 doi = {10.1112/blms.12248},
 zbMATH = {7080253},
 Zbl = {1512.20149}
}

@article{BF,
 author = {Breuillard, E. and Fujiwara, K.},
 title = {On the joint spectral radius for isometries of non-positively curved spaces and uniform growth},
 fjournal = {Annales de l'Institut Fourier},
 journal = {Ann. Inst. Fourier},
 issn = {0373-0956},
 volume = {71},
 number = {1},
 pages = {317--391},
 year = {2021},
 language = {English},
 doi = {10.5802/aif.3374},
 zbMATH = {7362105},
 Zbl = {1539.20020}
}

@article{CS,
 author = {Cavallucci, N. and Sambusetti, A.},
 title = {Discrete groups of packed, non-positively curved, {Gromov} hyperbolic metric spaces},
 fjournal = {Geometriae Dedicata},
 journal = {Geom. Dedicata},
 issn = {0046-5755},
 volume = {218},
 number = {2},
 pages = {52},
 note = {Id/No 36},
 year = {2024},
 language = {English},
 doi = {10.1007/s10711-023-00874-z},
 url = {infoscience.epfl.ch/handle/20.500.14299/205404},
 zbMATH = {7807793},
 Zbl = {1542.53048}
}

@article{Cou14,
   title={On the geometry of {B}urnside quotients of torsion free hyperbolic groups},
   volume={24},
   ISSN={1793-6500},
   url={http://dx.doi.org/10.1142/S0218196714500143},
   DOI={10.1142/s0218196714500143},
   number={03},
   journal={International Journal of Algebra and Computation},
   publisher={World Scientific Pub Co Pte Ltd},
   author={Coulon, R.},
   year={2014},
   month=May, pages={251–345} }

@article{Conder22,
  title={Discrete and free groups acting on locally finite trees},
  author={Conder, M.},
  journal={J. Algebra},
  volume={597},
  pages={162--189},
  year={2022},
  publisher={Elsevier}
}

@article{Maret,
  title={Totally elliptic surface group representations},
  author={Maret, A.},
  journal={Bulletin of the London Mathematical Society},
  volume={58},
  number={8},
  pages={e70455},
  year={2026},
  publisher={Wiley Online Library}
}

@article{Conder20,
  title={Discrete and free two-generated subgroups of $\mathrm{SL}_2$ over non-archimedean local fields},
  author={Conder, M.},
  journal={J. Algebra},
  volume={553},
  pages={248--267},
  year={2020},
  publisher={Elsevier}
}

@article{Mostow2,
 author = {Mostow, G.},
 title = {Generalized {Picard} lattices arising from half-integral conditions},
 fjournal = {Publications Math{\'e}matiques},
 journal = {Publ. Math., Inst. Hautes {\'E}tud. Sci.},
 issn = {0073-8301},
 volume = {63},
 pages = {91--106},
 year = {1986},
 language = {English},
 doi = {10.1007/BF02831623},
 url = {https://eudml.org/doc/104013},
 zbMATH = {3996011},
 Zbl = {0615.22009}
}

@incollection{Thurston,
 author = {Thurston, W.},
 title = {Shapes of polyhedra and triangulations of the sphere},
 booktitle = {The Epstein Birthday Schrift dedicated to David Epstein on the occasion of his 60th birthday},
 pages = {511--549},
 year = {1998},
 publisher = {Warwick: University of Warwick, Institute of Mathematics},
 language = {English},
 zbMATH = {1260617},
 Zbl = {0931.57010}
}

@incollection{Bridson,
 author = {Bridson, M.},
 title = {Semisimple actions of mapping class groups on {CAT}(0) spaces},
 booktitle = {Geometry of Riemann surfaces. Proceedings of the Anogia conference to celebrate the 65th birthday of William J. Harvey, Anogia, Crete, Greece, June--July 2007},
 isbn = {978-0-521-73307-6},
 pages = {1--14},
 year = {2010},
 publisher = {Cambridge: Cambridge University Press},
 language = {English},
 zbMATH = {5722580},
 Zbl = {1204.30030}
}

@book{FarbMargalit,
 author = {Farb, B. and Margalit, D.},
 title = {A primer on mapping class groups},
 fseries = {Princeton Mathematical Series},
 series = {Princeton Math. Ser.},
 volume = {49},
 isbn = {978-0-691-14794-9; 978-1-400-83904-9},
 year = {2011},
 publisher = {Princeton, NJ: Princeton University Press},
 language = {English},
 zbMATH = {5960418},
 Zbl = {1245.57002}
}

@incollection {B73,
    AUTHOR = {Brieskorn, E.},
     TITLE = {Sur les groupes de tresses [d'apr\`es {V}. {I}. {A}rnol\cprime
              d]},
 BOOKTITLE = {S\'eminaire {B}ourbaki, 24\`eme ann\'ee (1971/1972)},
    SERIES = {Lecture Notes in Math.},
    VOLUME = {Vol. 317},
     PAGES = {Exp. No. 401, pp. 21--44},
 PUBLISHER = {Springer, Berlin-New York},
      YEAR = {1973},
   MRCLASS = {32C40 (57C45)},
  MRNUMBER = {422674},
MRREVIEWER = {Alan\ H.\ Durfee},
}

@article {A70,
    AUTHOR = {Arnol\cprime d, V. I.},
     TITLE = {Certain topological invariants of algebraic functions},
   JOURNAL = {Tr. Mosk. Mat. Obs.},
    VOLUME = {21},
      YEAR = {1970},
     PAGES = {27--46},
      ISSN = {0134-8663},
   MRCLASS = {14.55},
  MRNUMBER = {274462},
MRREVIEWER = {D.-M.\ Popescu},
}

@incollection {B76,
    AUTHOR = {Brown, K. S.},
     TITLE = {Cohomology of groups},
 BOOKTITLE = {Algebraic {$K$}-theory ({P}roc. {C}onf., {N}orthwestern
              {U}niv., {E}vanston, {I}ll., 1976)},
    SERIES = {Lecture Notes in Math.},
    VOLUME = {Vol. 551},
     PAGES = {249--259},
      NOTE = {Contributions by R. C. Alperin, L. Evens, Z. Fiedorowicz, C.
              Soul\'e, J. B. Wagoner and the author},
 PUBLISHER = {Springer, Berlin-New York},
      YEAR = {1976},
   MRCLASS = {18H10 (22E40 57F10)},
  MRNUMBER = {574102},
MRREVIEWER = {J.\ S.\ Joel},
}

@article{Serre,
  title={Arbres, {A}malgames, {SL}2.},
  author={Serre, J.-P.},
  year={1977}
}

@book {GHMG90,
     TITLE = {Sur les groupes hyperboliques d'apr\`es {M}ikhael {G}romov},
    SERIES = {Progress in Mathematics},
    VOLUME = {83},
    EDITOR = {Ghys, \'E. and de la Harpe, P.},
      NOTE = {Papers from the Swiss Seminar on Hyperbolic Groups held in
              Bern, 1988},
 PUBLISHER = {Birkh\"auser Boston, Inc., Boston, MA},
      YEAR = {1990},
     PAGES = {xii+285},
      ISBN = {0-8176-3508-4},
   MRCLASS = {53C23 (20F32 57M05 57S30)},
  MRNUMBER = {1086648},
MRREVIEWER = {Viktor\ Schroeder},
       DOI = {10.1007/978-1-4684-9167-8},
       URL = {https://doi.org/10.1007/978-1-4684-9167-8},
}

@phdthesis{Per08,
  TITLE = {{Elementary embeddings in torsion-free hyperbolic groups}},
  AUTHOR = {Perin, C.},
  URL = {https://tel.archives-ouvertes.fr/tel-00460330},
  NOTE = {Th{\`e}se r{\'e}dig{\'e}e en anglais, avec une introduction d{\'e}taill{\'e}e en fran{\c c}ais.},
  SCHOOL = {{Universit{\'e} de Caen}},
  YEAR = {2008},
  MONTH = Oct,
  TYPE = {Theses},
  HAL_ID = {tel-00460330},
  HAL_VERSION = {v1},
}

@book{GLS,
 author = {Guirardel, V. and Levitt, G. and Sklinos, R.},
 title = {Towers and the first-order theories of hyperbolic groups},
 fseries = {Memoirs of the American Mathematical Society},
 series = {Mem. Am. Math. Soc.},
 issn = {0065-9266},
 volume = {1477},
 isbn = {978-1-4704-6910-8; 978-1-4704-7814-8},
 year = {2024},
 publisher = {Providence, RI: American Mathematical Society (AMS)},
 language = {English},
 doi = {10.1090/memo/1477},
 zbMATH = {7853544},
 Zbl = {1583.20001}
}

@article{And18,
Author = {S. Andr\'e},
Title = {Hyperbolicity and cubulability are preserved under elementary equivalence},
JOURNAL = {Geom. Topol.},
FJOURNAL = {Geom. Topol.},
VOLUME = {24},
YEAR = {2020},
NUMBER = {3},
PAGES = {1075--1147},
DOI = {10.2140/gt.2020.24.1075},
}

@article{LL,
 author = {Landesman, A. and Litt, D.},
 title = {Canonical representations of surface groups},
 fjournal = {Annals of Mathematics. Second Series},
 journal = {Ann. Math. (2)},
 issn = {0003-486X},
 volume = {199},
 number = {2},
 pages = {823--897},
 year = {2024},
 language = {English},
 doi = {10.4007/annals.2024.199.2.6},
 zbMATH = {7836052},
 Zbl = {1555.14108}
}

@article{gelander,
 author = {Gelander, T.},
 title = {{{\(\mathrm{Aut}(F_n)\)}} actions on representation spaces},
 fjournal = {Journal of Algebra},
 journal = {J. Algebra},
 issn = {0021-8693},
 volume = {656},
 pages = {206--225},
 year = {2024},
 language = {English},
 doi = {10.1016/j.jalgebra.2024.04.005},
 zbMATH = {7877993},
 Zbl = {1552.22021}
}

@article{KM01,
 author = {Kapovich, M. and Millson, J.},
 title = {Quantization of bending deformations of polygons in {{\(\mathbb{E}^3\)}}, hypergeometric integrals and the {Gassner} representation},
 fjournal = {Canadian Mathematical Bulletin},
 journal = {Can. Math. Bull.},
 issn = {0008-4395},
 volume = {44},
 number = {1},
 pages = {36--60},
 year = {2001},
 language = {English},
 doi = {10.4153/CMB-2001-006-3},
 zbMATH = {1643712},
 Zbl = {1008.53073}
}

@article{AF19,
 author = {Aramayona, J. and Funar, L.},
 title = {Quotients of the mapping class group by power subgroups},
 fjournal = {Bulletin of the London Mathematical Society},
 journal = {Bull. Lond. Math. Soc.},
 issn = {0024-6093},
 volume = {51},
 number = {3},
 pages = {385--398},
 year = {2019},
 language = {English},
 doi = {10.1112/blms.12236},
 zbMATH = {7080239},
 Zbl = {1512.57037}
}

@article{Koubi,
 author = {Koubi, M.},
 title = {Uniform growth in hyperbolic groups},
 fjournal = {Annales de l'Institut Fourier},
 journal = {Ann. Inst. Fourier},
 issn = {0373-0956},
 volume = {48},
 number = {5},
 pages = {1441--1453},
 year = {1998},
 language = {French},
 doi = {10.5802/aif.1661},
 url = {https://eudml.org/doc/75325},
 zbMATH = {1227217},
 Zbl = {0914.20033}
}

@book{Katz,
 author = {Katz, N.},
 title = {Rigid local systems},
 fseries = {Annals of Mathematics Studies},
 series = {Ann. Math. Stud.},
 volume = {139},
 isbn = {0-691-01118-4; 0-691-01119-2},
 year = {1996},
 publisher = {Princeton, NJ: Princeton Univ. Press},
 language = {English},
 doi = {10.1515/9781400882595},
 zbMATH = {844891},
 Zbl = {0864.14013}
}

@article{DR00,
 author = {Dettweiler, M. and Reiter, S.},
 title = {An algorithm of {Katz} and its application to the inverse {Galois} problem.},
 fjournal = {Journal of Symbolic Computation},
 journal = {J. Symb. Comput.},
 issn = {0747-7171},
 volume = {30},
 number = {6},
 pages = {761--798},
 year = {2000},
 language = {English},
 doi = {10.1006/jsco.2000.0382},
 zbMATH = {1579166},
 Zbl = {1049.12005}
}

@incollection {Boalch10,
    AUTHOR = {Boalch, P.},
     TITLE = {Towards a non-linear {S}chwarz's list},
 BOOKTITLE = {The many facets of geometry},
     PAGES = {210--236},
 PUBLISHER = {Oxford Univ. Press, Oxford},
      YEAR = {2010},
      ISBN = {978-0-19-953492-0},
   MRCLASS = {33E17 (33C05 34M15 34M35 34M56)},
  MRNUMBER = {2681697},
MRREVIEWER = {Andrei\ A.\ Kapaev},
       DOI = {10.1093/acprof:oso/9780199534920.003.0011},
       URL = {https://doi.org/10.1093/acprof:oso/9780199534920.003.0011},
}

@misc{BLFM,
 author = {S. Bronstein and T. Le Fils and A. Maret},
 title = {Pure mapping class group fixed points in {$\mathrm{PU}(2,1)$}},
 year = {2026},
 howpublished = {Preprint, {arXiv}:2611.09874 (2026)},
 url = {https://arxiv.org/abs/2611.09874},
 arXiv = {arXiv:2611.09874}
}

@misc{BM,
      title={Tykhyy's Conjecture on finite mapping class group orbits}, 
      author={S. Bronstein and A. Maret},
      year={2024},
      eprint={2409.04379},
      archivePrefix={arXiv},
      primaryClass={math.DS},
      url={https://arxiv.org/abs/2409.04379}, 
}

@book {CDP90,
    AUTHOR = {Coornaert, M. and Delzant, T. and Papadopoulos, A.},
     TITLE = {G\'eom\'etrie et th\'eorie des groupes},
    SERIES = {Lecture Notes in Mathematics},
    VOLUME = {1441},
      NOTE = {Les groupes hyperboliques de Gromov.},
 PUBLISHER = {Springer-Verlag, Berlin},
      YEAR = {1990},
     PAGES = {x+165},
      ISBN = {3-540-52977-2},
   MRCLASS = {57M07 (20F32)},
  MRNUMBER = {1075994},
MRREVIEWER = {John Meier},
}

@article {Bau62,
    AUTHOR = {Baumslag, G.},
     TITLE = {On generalised free products},
   JOURNAL = {Math. Z.},
  FJOURNAL = {Mathematische Zeitschrift},
    VOLUME = {78},
      YEAR = {1962},
     PAGES = {423--438},
      ISSN = {0025-5874},
   MRCLASS = {20.10},
  MRNUMBER = {0140562},
MRREVIEWER = {Hanna Neumann},
       DOI = {10.1007/BF01195185},
       URL = {http://dx.doi.org/10.1007/BF01195185},
}

@article{DTho,
 author = {Deroin, B. and Tholozan, N.},
 title = {Supra-maximal representations from fundamental groups of punctured spheres to {PSL} {{\((2,\mathbb{R})\)}}.},
 fjournal = {Annales Scientifiques de l'{\'E}cole Normale Sup{\'e}rieure. Quatri{\`e}me S{\'e}rie},
 journal = {Ann. Sci. {\'E}c. Norm. Sup{\'e}r. (4)},
 issn = {0012-9593},
 volume = {52},
 number = {5},
 pages = {1305--1329},
 year = {2019},
 language = {English},
 doi = {10.24033/asens.2410},
 zbMATH = {7201729},
 Zbl = {1473.57045}
}

@misc{Cou13,
Author = {R. Coulon},
Title = {Small cancellation theory and {B}urnside problem},
Year = {2013},
howpublished = {arXiv:1302.6933},
Doi = {10.1142/S0218196714500143},
}

@article {Sel09,
    AUTHOR = {Sela, Z.},
     TITLE = {{D}iophantine {G}eometry over {G}roups. {VII}. {T}he elementary
              theory of a hyperbolic group},
   JOURNAL = {Proc. Lond. Math. Soc. (3)},
  FJOURNAL = {Proc. Lond. Math. Soc. (3)},
    VOLUME = {99},
      YEAR = {2009},
    NUMBER = {1},
     PAGES = {217--273},
      ISSN = {0024-6115},
   MRCLASS = {20F67 (03C10 20F70)},
  MRNUMBER = {2520356},
MRREVIEWER = {Daniel P. Groves},
       DOI = {10.1112/plms/pdn052},
       URL = {http://dx.doi.org/10.1112/plms/pdn052},
}

@article {Sel06,
    AUTHOR = {Sela, Z.},
     TITLE = {{D}iophantine {G}eometry over {G}roups. {VI}. {T}he elementary
              theory of a free group},
   JOURNAL = {Geom. Funct. Anal.},
  FJOURNAL = {Geom. Funct. Anal.},
    VOLUME = {16},
      YEAR = {2006},
    NUMBER = {3},
     PAGES = {707--730},
      ISSN = {1016-443X},
     CODEN = {GFANFB},
   MRCLASS = {20F65 (03C07 03C10 03C65 20E05 20F10)},
  MRNUMBER = {2238945},
MRREVIEWER = {Daniel P. Groves},
       DOI = {10.1007/s00039-006-0565-8},
       URL = {http://dx.doi.org/10.1007/s00039-006-0565-8},
}

@article {F96,
    AUTHOR = {Formanek, E.},
     TITLE = {Braid group representations of low degree},
   JOURNAL = {Proc. London Math. Soc. (3)},
  FJOURNAL = {Proceedings of the London Mathematical Society. Third Series},
    VOLUME = {73},
      YEAR = {1996},
    NUMBER = {2},
     PAGES = {279--322},
      ISSN = {0024-6115,1460-244X},
   MRCLASS = {20F36 (20C15 57M07)},
  MRNUMBER = {1397691},
MRREVIEWER = {J.\ S.\ Birman},
       DOI = {10.1112/plms/s3-73.2.279},
       URL = {https://doi.org/10.1112/plms/s3-73.2.279},
}

@article {Sel01,
    AUTHOR = {Sela, Z.},
     TITLE = {{D}iophantine {G}eometry over {G}roups. {I}. {M}akanin-{R}azborov
              diagrams},
   JOURNAL = {Publ. Math. Inst. Hautes \'Etudes Sci.},
  FJOURNAL = {Publications Math\'ematiques. Institut de Hautes \'Etudes
              Scientifiques},
    NUMBER = {93},
      YEAR = {2001},
     PAGES = {31--105},
      ISSN = {0073-8301},
   MRCLASS = {20F65 (20E05 20E18 20E26)},
  MRNUMBER = {1863735},
MRREVIEWER = {Jos{\'e} Burillo},
       DOI = {10.1007/s10240-001-8188-y},
       URL = {http://dx.doi.org/10.1007/s10240-001-8188-y},
}

@preamble{
   "\def\cprime{$'$} "
}

@incollection {Pau91,
    AUTHOR = {Paulin, F.},
     TITLE = {Outer automorphisms of hyperbolic groups and small actions on
              {${\bf R}$}-trees},
 BOOKTITLE = {Arboreal group theory ({B}erkeley, {CA}, 1988)},
    SERIES = {Math. Sci. Res. Inst. Publ.},
    VOLUME = {19},
     PAGES = {331--343},
 PUBLISHER = {Springer, New York},
      YEAR = {1991},
   MRCLASS = {57M07 (20E08 20F28)},
  MRNUMBER = {1105339},
MRREVIEWER = {Alain Valette},
       DOI = {10.1007/978-1-4612-3142-4_12},
       URL = {http://dx.doi.org/10.1007/978-1-4612-3142-4_12},
}

@article{KS16,
  title={Quotients of surface groups and homology of finite covers via quantum representations},
  author={Koberda, T. and Santharoubane, R.},
  journal={Invent. Math.},
  volume={206},
  number={2},
  pages={269--292},
  year={2016},
  publisher={Springer}
}

@article{RW14,
  title={Makanin-{R}azborov diagrams for hyperbolic groups},
  author={Reinfeldt, C. and Weidmann, R.},
  journal={Ann. Math. Blaise Pascal},
  volume={26},
  number={2},
  pages={119--208},
  year={2019}
}

@article {Pau88,
    AUTHOR = {Paulin, F.},
     TITLE = {Topologie de {G}romov \'{e}quivariante, structures hyperboliques
              et arbres r\'{e}els},
   JOURNAL = {Invent. Math.},
  FJOURNAL = {Invent. Math.},
    VOLUME = {94},
      YEAR = {1988},
    NUMBER = {1},
     PAGES = {53--80},
      ISSN = {0020-9910},
   MRCLASS = {57M99 (20H10 53C35 54D35 54E35)},
  MRNUMBER = {958589},
MRREVIEWER = {Christopher W. Stark},
       DOI = {10.1007/BF01394344},
       URL = {https://doi.org/10F.1007/BF01394344},
}

@article {Bau67,
    AUTHOR = {Baumslag, B.},
     TITLE = {Residually free groups},
   JOURNAL = {Proc. London Math. Soc. (3)},
  FJOURNAL = {Proc. London Math. Soc. (3)},
    VOLUME = {17},
      YEAR = {1967},
     PAGES = {402--418},
      ISSN = {0024-6115},
   MRCLASS = {20.10},
  MRNUMBER = {0215903},
MRREVIEWER = {P. J. Higgins},
}

@article{Iwasaki08,
 author = {Iwasaki, K.},
 title = {Finite branch solutions to {Painlev{\'e}} {VI} around a fixed singular point},
 fjournal = {Advances in Mathematics},
 journal = {Adv. Math.},
 issn = {0001-8708},
 volume = {217},
 number = {5},
 pages = {1889--1934},
 year = {2008},
 language = {English},
 doi = {10.1016/j.aim.2007.07.011},
 zbMATH = {5242982},
 Zbl = {1163.34061}
}

@Article{MP,
 Author = {Malestein, J. and Putman, A.},
 Title = {Simple closed curves, finite covers of surfaces, and power subgroups of {{\(\mathrm{Out}(F_n)\)}}},
 FJournal = {Duke Mathematical Journal},
 Journal = {Duke Math. J.},
 ISSN = {0012-7094},
 Volume = {168},
 Number = {14},
 Pages = {2701--2726},
 Year = {2019},
 Language = {English},
 DOI = {10.1215/00127094-2019-0022},
 zbMATH = {7131297},
 Zbl = {1432.57041}
}

@article {Ol93,
    AUTHOR = {Ol\cprime shanski\u\i , A.},
     TITLE = {On residualing homomorphisms and {$G$}-subgroups of hyperbolic
              groups},
   JOURNAL = {Internat. J. Algebra Comput.},
  FJOURNAL = {Internat. J. Algebra Comput.},
    VOLUME = {3},
      YEAR = {1993},
    NUMBER = {4},
     PAGES = {365--409},
      ISSN = {0218-1967},
   MRCLASS = {20F32 (20F05 20F06 57M07)},
  MRNUMBER = {1250244},
MRREVIEWER = {Michel Coornaert},
       DOI = {10.1142/S0218196793000251},
       URL = {http://dx.doi.org/10.1142/S0218196793000251},
}
\address{Simon Andr\'e, IMJ-PRG, Sorbonne Université, Paris, France}
\email{simon.andre@imj-prg.fr}

\address{Thomas Le Fils, IRMAR, Universit\'e de Rennes, Rennes, France}
\email{thomas.le-fils@cnrs.fr}

\end{document}